\documentclass[aap,preprint]{imsart}

\RequirePackage{amsthm,amsmath,amsfonts,amssymb}
\RequirePackage[numbers]{natbib}
\RequirePackage[colorlinks,citecolor=blue,urlcolor=blue]{hyperref}
\RequirePackage{graphicx}%% uncomment this for including figures
\RequirePackage[capitalize]{cleveref}

\startlocaldefs
\numberwithin{equation}{section}
\theoremstyle{plain}
\newtheorem{theorem}{Theorem}[section]
\newtheorem{proposition}[theorem]{Proposition}
\newtheorem{lemma}[theorem]{Lemma}
\newtheorem{corollary}[theorem]{Corollary}
\theoremstyle{definition}
\newtheorem{definition}[theorem]{Definition}
\newtheorem{remark}[theorem]{Remark}
\newtheorem{example}[theorem]{Example}
\RequirePackage{etoolbox}
\AtBeginEnvironment{proposition}{\crefalias{theorem}{proposition}}
\AtBeginEnvironment{lemma}{\crefalias{theorem}{lemma}}
\AtBeginEnvironment{corollary}{\crefalias{theorem}{corollary}}
\AtBeginEnvironment{definition}{\crefalias{theorem}{definition}}
\AtBeginEnvironment{remark}{\crefalias{theorem}{remark}}
\AtBeginEnvironment{example}{\crefalias{theorem}{example}}
\DeclareMathOperator{\Var}{Var}
\DeclareMathOperator{\arctanh}{arctanh}
\DeclareMathOperator{\arcsinh}{arcsinh}
\newcommand{\E}{\mathbb{E}}

\newcommand{\cF}{\mathcal{F}}
\newcommand{\bPhi}{\Phi^c}

\endlocaldefs

\begin{document}

\begin{frontmatter}
\title{A novel transport divergence with applications to strong coupling inequalities and efficient concentration inequalities}
\runtitle{A novel transport divergence}

\begin{aug}
%%%%%%%%%%%%%%%%%%%%%%%%%%%%%%%%%%%%%%%%%%%%%%%
%% Only one address is permitted per author. %%
%% Only division, organization and e-mail is %%
%% included in the address.                  %%
%% Additional information such as            %%
%% identifying the corresponding author must %%
%% be included in in the Acknowledgments     %%
%% section if necessary.                     %%
\author[A]{\fnms{Somak}~\snm{Laha}\ead[label=e1]{somaklaha@fas.harvard.edu}}
\author[A]{\fnms{Morgane}~\snm{Austern}\ead[label=e2]{maustern@fas.harvard.edu}}
% \author[B]{\fnms{???}~\snm{???}\ead[label=e3]{???@???}}
%%%%%%%%%%%%%%%%%%%%%%%%%%%%%%%%%%%%%%%%%%%%%%
%% Addresses                                %%
%%%%%%%%%%%%%%%%%%%%%%%%%%%%%%%%%%%%%%%%%%%%%%
\address[A]{Department of Statistics, Harvard University\printead[presep={,\ }]{e1,e2}}

% \address[B]{Department of Statistics, Harvard University\printead[presep={,\ }]{e2}}
\end{aug}

\begin{abstract}Strong coupling inequalities are central to applied probability and theoretical statistics. However, existing bounds depend on unknown, or overly large, constants; and they hold only in limited settings beyond linear statistics. This greatly limits their applicability. To solve these limitations, we introduce a novel transport divergence that we call the \emph{excess Wasserstein divergence}. This new divergence measures the transport cost only when it exceeds a certain threshold. We develop score bounds for this divergence and use it to obtain sharp, computable strong coupling inequalities for statistics with either bounded differences, or sub-Gaussian Stein kernels. For statistics with vanishing third moments admitting a second-order Stein kernel, we obtain the nearly optimal coupling rate $\log(n)/n$.  A related and important problem in statistics is to establish efficient concentration inequalities, meaning bounds that are valid in finite samples but asymptotically tight. Using this newly proposed transport divergence, we significantly extend such bounds beyond the linear setting, in which they have been developed, to statistics that have bounded differences. Finally, we propose an empirical version of these inequalities that are computable knowing only deterministic bounds on the differences of the statistics.
\end{abstract}

% \begin{keyword}[class=MSC]
% \kwdgroup[type=primary]{\kwd{60F05}
% \kwd{60E15}}
% \kwdgroup[type=secondary]{\kwd{62E17}}
% \end{keyword}

% \begin{keyword}
% \kwd{Strong coupling}
% \kwd{Stein's method}
% \kwd{concentration inequalities}
% \kwd{bounded differences}
% \end{keyword}

\end{frontmatter}
%%%%%%%%%%%%%%%%%%%%%%%%%%%%%%%%%%%%%%%%%%%%%%
%% Please use \tableofcontents for articles %%
%% with 50 pages and more                   %%
%%%%%%%%%%%%%%%%%%%%%%%%%%%%%%%%%%%%%%%%%%%%%%
%\tableofcontents

%%%%%%%%%%%%%%%%%%%%%%%%%%%%%%%%%%%%%%%%%%%%%%
%%%% Main text entry area:

\section{Introduction}\label{sec:intro}
\label{sec:heuristics}\label{sec:setting}\label{sec:wasserstein_stein}

Let \(\mathbf{X}:=(X_1,\ldots,X_n)\) be a vector of independent random variables taking values in a Polish space \(\mathcal{X}\). We study centered, unit-variance statistics \(S_n=f_n(\mathbf{X})\), where \(f_n:\mathcal{X}^n\to\mathbb{R}\) is measurable, and focus on settings in which \(S_n\) is asymptotically normal. 
In this paper, we aim to address two important and related problems:
\begin{enumerate}
    \item[(i)] Obtaining strong coupling inequalities for $S_n$: bounds on the tail probabilities $\mathbb{P}(S_n-G\ge t)$ under a suitable coupling of $S_n$ with a standard Gaussian random variable $G$. 
    \item[(ii)] Deriving efficient concentration inequalities for $S_n$: bounds that are valid in finite samples and asymptotically tight.
\end{enumerate}Coupling inequalities are key ingredients in strong approximation \cite{KMT1975}, moderate deviation bounds \cite{fang2023p}, and sequential analysis, queuing theory, among other applications \cite{BibautKallusLindon2022,WaudbySmithEtAl2024,nussbaum1996asymptotic,frick2014multiscale,chen2022inference,portnoy1978probability}. Efficient concentration inequalities have many  applications in statistics and machine learning, notably in reinforcement learning and uncertainty quantification \cite{audibert2009exploration,bates2021distribution,zhou2018non,yemini2021characterizing}. Although they appear distinct, those two problems are related, as when one obtains a good strong coupling inequality, it can be turned into an efficient concentration inequality using a simple union bound argument \cite{AusternMackey2022}. 

Despite their theoretical importance, existing strong coupling bounds often involve unspecified constants, making them impractical \cite{ye2025computable,busani2020bounds,waudby2025nonasymptotic}. To address this limitation, several works \cite{AusternMackey2022,fang2023p,Chatterjee2012,BhattacharjeeGoldstein2016} have used Stein's method to derive explicit bounds. These approaches combine Markov's inequality with bounds on the Wasserstein-$p$ distance \cite{AusternMackey2022,fang2023p} or on exponential moments of the coupling error \cite{Chatterjee2012,BhattacharjeeGoldstein2016}. The resulting constants, however, often remain prohibitively large, substantially limiting the practical usefulness of these bounds. 
In addition, those bounds suffer from two other main limitations: (i) they apply mostly to linear statistics and a few other limited cases; and (ii) the coupling bounds generally retain an $n^{-1/2}$ rate even in settings where faster convergence is possible, such as when the third moment vanishes. Our results improve on all three aspects. 

Our main innovation is to introduce a novel geometric divergence over the space of probability distributions over the real line. For $x\in \mathbb R$ and distributions $\mu,\nu$ on $\mathbb{R}$ with finite second moments, we call the following quantity the \emph{excess Wasserstein divergence}:
\[
\widetilde W_x(\mu,\nu)
:={}
\inf_{\pi\in \gamma(\mu,\nu)}\mathbb{E}_{(U,V)\sim \pi}\big((U-V-x)^2_+\big)^{1/2},
\]
where $\gamma(\mu,\nu)$ is the set of all couplings of $\mu$ and $\nu$. For real-valued random variables $X,Y$, we write, by abuse of notation, $\widetilde W_x(X,Y)$ for $\widetilde W_x(\mathcal{L}(X),\mathcal{L}(Y))$, where $\mathcal{L}(X)$ and $\mathcal{L}(Y)$ denote the distributions of $X$ and $Y$.
We note that this is a divergence rather than a distance, as it is not symmetric and does not satisfy the triangle inequality. To gain insight into how controlling this new divergence can give us strong coupling bounds, we first remark that for all $t > 0$ and all random variables $X,Y$ we have  
\begin{align}\label{mg}
\mathbb{P}(X-Y\ge t)
\le
\underbrace{
\inf_{x<t}\frac{\mathbb{E}[(X-Y-x)_+^2]}{(t-x)^2}
}_{\text{(a)}}
\le
\underbrace{
\min\Big\{
\inf_{p\ge2}\frac{\mathbb{E}[|X-Y|^p]}{t^p},
\inf_{\lambda>0}\mathbb{E}\big[e^{\lambda(X-Y)-\lambda t}\big]
\Big\}
}_{\text{(b)}}.
\end{align}
Moreover, (b) can be significantly larger than (a), so using (b) instead of (a) as an upper bound can be very conservative.
 This is the observation behind the inequalities proposed in \citet{Talagrand1995,Pinelis1998,Bentkus2004} which notably were able to recover the ``missing $1/t$ factor'' in classical concentration inequalities and led to the development of optimal, up to multiplicative constant, concentration inequalities.

Applying this observation to $S_n-G$, where $G$ is defined in \cref{def:quantile_coupling}, yields, for $t>0$,
\[
\begin{aligned}
\mathbb{P}(S_n-G\ge t)
&\le \inf_{x<t}
\frac{\widetilde W_x(S_n,\mathcal{N}(0,1))^2}{(t-x)^2}\\
&\le \min\Big\{
\inf_{p\ge 2}\frac{W_p(S_n,\mathcal{N}(0,1))^p}{t^p},
\inf_{\lambda>0}\mathbb{E}\big[e^{\lambda(S_n-G)-\lambda t}\big]
\Big\}.
\end{aligned}
\]
The quantities $\inf_{p\ge 2} \frac{ W_p(S_n,\,\mathcal{N}(0,1))^p}{t^p}$ and  $\inf_{\lambda>0}\mathbb{E}(e^{\lambda(S_n-G)-\lambda t})$ are exactly the quantities controlled in \cite{AusternMackey2022, fang2023p} and \cite{Chatterjee2012,BhattacharjeeGoldstein2016}, respectively, where $W_p$ denotes the Wasserstein-$p$ distance. We instead propose to control $\widetilde W_x(S_n,\mathcal{N}(0,1))$ directly, which yields substantially sharper strong coupling bounds.

Similarly, controlling $\widetilde W_x(S_n,\mathcal{N}(0,1))$ leads to efficient tail and quantile bounds. To see this, let $X\in L^2$ be a random variable, and denote its cumulative distribution function by $F_X$. For every $\alpha\in(0,1)$ and $x\ge0$, monotonicity of the quantile function gives
\begin{align*}
\widetilde W_x(X,\mathcal{N}(0,1))^2
&=\int_0^1
\Big(
F_X^{-1}(u)-\Phi^{-1}(u)-x
\Big)_+^2\,du\\
&\ge \int_0^\alpha
\Big(
F_X^{-1}(1-\alpha)-\Phi^{-1}(1-u)-x
\Big)_+^2\,du.
\end{align*}
The right-hand side can be numerically inverted to obtain an upper bound on $F_X^{-1}(1-\alpha)$. In particular, for fixed $\alpha$, a small value of $\widetilde W_x(X,\mathcal{N}(0,1))$ ensures that $F_X^{-1}(1-\alpha)$ cannot substantially exceed $\Phi^{-1}(1-\alpha)+x$. Optimizing over $x$ gives the desired result.  

Hence, sharp control of $\widetilde W_x(S_n,\mathcal{N}(0,1))$ can yield both tight strong-coupling bounds and  efficient concentration inequality. The main challenge is developing tools to control \(\widetilde W_x\). Because this divergence does not satisfy the usual triangle inequality, classical arguments such as \cite[Lemma 2]{OttoVillani2000} cannot be applied directly. We overcome this difficulty by interpolating jointly \(x\) and the distribution of \(S_n\), obtaining novel score bounds that control \(\widetilde W_x\). We then combine this with Stein’s method to obtain the desired results. We do this in three settings.

In our first setting, we consider functions $f_n$ with bounded differences, each of which depends only weakly on the other coordinates. For these statistics, we obtain computable strong coupling bounds whose convergence rates depend explicitly on the first and mixed second differences; see \cref{sec:bounded_differences}. In \cref{sec:efficient}, we also derive computable efficient tail and quantile bounds. We further propose empirical versions of these bounds that do not require prior knowledge of the variance; see \cref{sec:unknown_variance}. A key step in the proof is to control the score along the interpolation path. For this, we develop a new exchangeable-pair method, inspired by \citet{bonis2020stein}, which may be of independent interest.

Our second setting assumes that \(S_n\) admits a first-order Stein kernel with sub-Gaussian increments. Examples of those statistics include averages of random variables with strongly log-concave distributions, and  more complex statistics such as linear statistics of the eigenvalues of a large class of random matrices. In this setting, we obtain simpler strong coupling inequalities than the ones derived in \cref{sec:bounded_differences}; see \cref{sec:first_order}.

In the third and final setting, \(S_n\) has vanishing third moment, \(\mathbb{E}[S_n^3]=0\), and admits first- and second-order Stein kernels with sub-Gaussian increments. Under these assumptions, we obtain a strong coupling bound with the nearly optimal convergence rate \((\log n)/n\) (see \cref{sec:second_order}). 

\paragraph*{\textbf{Setting and definitions}}
Unless stated otherwise, we always assume in this paper that $S_n$ is
centered and has unit variance:
\begin{align}
    \label{assumption} \mathbb{E}(S_n)=0, \qquad \Var(S_n)=1.\tag{Assumption 1}
\end{align}Throughout we will take $G$ to be the quantile-coupled Gaussian random variable, as formally defined below. We write $\Phi$ and $\varphi$ for the standard
Gaussian distribution function and density,
respectively, and $\Phi^c=1-\Phi$.
\begin{definition}[Quantile coupling]\label{def:quantile_coupling}
Let \(F_n\) be the distribution function of \(S_n\), 
let \(U\sim\operatorname{Unif}(0,1)\) be independent of \(S_n\), 
and define
\[
G:=\Phi^{-1}\left(F_n(S_n-)+U\bigl(F_n(S_n)-F_n(S_n-)\bigr)\right),
\]
where $F_n(s-)=\mathbb P(S_n<s)$.

\end{definition}
We call \((S_n,G)\) the quantile 
coupling of \(S_n\) with the standard Gaussian distribution. When \(F_n\) is continuous, this reduces to
\[
G=\Phi^{-1}(F_n(S_n)).
\]

This coupling attains the infimum defining
$\widetilde W_x(S_n,\mathcal N(0,1))$ for every $x\in \mathbb R$.
It also attains the Wasserstein-$p$ distance whenever
$p\ge1$ and $S_n\in L^p$; see \cref{lem:tail_reduction}.

\section{Strong coupling inequalities}
\label{sec:strong_coupling_ineq}

In this section, we will establish strong coupling inequalities for $S_n$. More precisely, we aim to  upper bound $\mathbb{P}(\alpha_n^{-1}(S_n-G)\ge t)$ for appropriately chosen $\alpha_n$.

\subsection{Statistics with bounded differences}\label{sec:bounded_differences}

We first consider functions $f_n$ with bounded
 differences. Let $\widetilde{\mathbf X}=(\widetilde X_1,\dots,\widetilde X_n)$ be an
independent copy of $\mathbf X$. For $\mathbf x\in\mathcal X^n, i\in\{1,\dots,n\}$ and $y\in\mathcal X$, we write $\mathbf x^{i\leftarrow y}$
to denote $\mathbf x$ with its $i$-th coordinate replaced by $y$, and accordingly define the notations
\[
\mathbf X^{(i)}:=\mathbf X^{i\leftarrow\widetilde X_i},
\qquad
\mathbf X^{(i,j)}:=\bigl(\mathbf X^{(i)}\bigr)^{j\leftarrow\widetilde X_j},
\]
where $i\neq j$.  
We consider the change in $f_n$ when a single observation
is replaced:
$$\Delta_i :=f_n(\mathbf X)-f_n(\mathbf X^{(i)}).$$ 
We call $(\Delta_i)$ first differences and say that $f_n$ has bounded (first) differences if $\|\Delta_i\|_\infty<\infty$ for every $i$. Traditional concentration inequalities like Azuma depend on the size of those first differences \cite{BoucheronLugosiMassart2013}. We will also consider how much these differences are dependent on any other single coordinate $j$ by writing 
$$\Delta_{i,j}:=f_n(\mathbf X)-f_n(\mathbf X^{(i)})-f_n(\mathbf X^{(j)})
+f_n(\mathbf X^{(i,j)}).$$ 
We call $(\Delta_{i,j})$ \emph{second differences}.  
We write 
\[
\Lambda_1:=\sqrt n\,\max_{1\le i\le n}\|\Delta_i\|_\infty,
\qquad
\Lambda_2:=(n-1)\max_{i\ne j}\|\Delta_{i,j}\|_\infty,
\]
where $\|\cdot\|_\infty$ is the $L^\infty$-norm. According to \cite{chatterjee2008new}, we know that $S_n$ is asymptotically normal if $\Lambda_1=O(1)$ and $\Lambda_2=o(1)$. We establish strong coupling inequalities for $S_n$.

\begin{theorem}\label{thm:bounded_differences}
Let $G$ be the Gaussian variable in the quantile coupling
with $S_n$, and suppose that $\Lambda_1,\Lambda_2$
are finite. Write
\[
\rho_n:=\frac{\Lambda_1^2}{\sqrt n}+\Lambda_1\Lambda_2,
\]
and assume that $0<\rho_n\le1/2$.
Then, for every $1/2\le t\le1/(2\rho_n^2)$,
\[
\mathbb P\left(S_n-G\ge8\rho_n(t+1)\right)
\le\frac{e^{-t}}{\sqrt{\pi t}}.
\]
\end{theorem}
We note that the rate at which $S_n-G$ converges
to zero depends on the function $f_n$ through the
quantity $\frac{\Lambda_1^2}{\sqrt{n}}+\Lambda_1\Lambda_2$.
When $\Lambda_1=O(1)$ and
$\Lambda_2=O(n^{-1/2})$, we get back the expected rate of $n^{-1/2}$.  This is notably the case for
empirical averages and nondegenerate U-statistics with bounded kernels. In general, however, the rate of convergence can be arbitrarily slower and depends on $\Lambda_2$.
This dependence on the difference bounds also
appears in Wasserstein normal approximation.
For bounded $\Lambda_1$, specializing
\cite[Theorem~2.2]{chatterjee2008new} to our
difference bounds gives a Wasserstein-$1$ bound
of order $n^{-1/2}+\Lambda_2$.

\begin{remark}
The definitions of $\Lambda_1$ and $\Lambda_2$ impose
a uniform control on all first differences and second differences, respectively.
Our bounds can be generalized to allow for heterogeneous bounds on these differences
\[
\|\Delta_i f_n\|_\infty
\le\frac{\Lambda_{1,i}}{\sqrt n},
\qquad
\|\Delta_{i,j}f_n\|_\infty
\le\frac{\Lambda_{2,i,j}}{n-1},
\qquad i\ne j.
\]

\end{remark}

We illustrate the definition of $\Lambda_1,\Lambda_2$ with three simple examples. 

\begin{example}[U-statistics with bounded kernels]
\label{ex:ustat_bounded}
Let $X_1,\dots,X_n$ be i.i.d., and let $h(\cdot,\cdot)$ be
a symmetric measurable kernel satisfying
$\|h(X_1,X_2)\|_\infty\le R$ and
$\E h(X_1,X_2)=0$. For the U-statistic $S_n=\frac{1}{\sqrt{n}(n-1)}\sum_{i\ne j}h(X_i,X_j)$, we have 
\[
\Lambda_1 \leq 4R,\qquad \Lambda_2 \leq \frac{8R}{\sqrt{n}}.
\]
\begin{proof}
    For all $i\le n$ we have  $$\sqrt{n}\big|f_n(\mathbf{X})-f_n(\mathbf{X}^{(i)})\big|\le \frac{2}{n-1}\left|\sum_{j\ne i}h(X_i,X_j)-h(\tilde X_i,X_j)\right|\le 4R.$$ Similarly, for $j\ne i$,
we have \begin{align*}&
   (n-1)\big|f_n(\mathbf X)-f_n(\mathbf X^{(i)})-f_n(\mathbf X^{(j)})
+f_n(\mathbf X^{(i,j)})\big|\\&=\frac{2}{\sqrt{n}}\Big|h(X_i,X_j)-h(\tilde X_i,X_j)-[h(X_i,\tilde X_j)-h(\tilde X_i,\tilde X_j)]\Big|
\\&\le 8R/\sqrt{n}. 
\end{align*}
\end{proof}
\end{example}

{
\begin{example}[Leave-one-out softmax]\label{ex:softmax}

Let \(X_1,\ldots,X_n\) be i.i.d.\ random vectors
taking values in \([0,1]^k\), with fixed \(k\ge2\),
and fix \(r\in[k]\). For a deterministic
\(1\le\lambda_n\le\sqrt{n-1}\), define the
leave-one-out softmax weights, for \(j\ne r\), by
\[
p_{ij}
=\frac{\exp(-\lambda_n\bar X_j^{(-i)})}
{\sum_{\ell\ne r}\exp(-\lambda_n\bar X_\ell^{(-i)})},
\qquad
\bar X_j^{(-i)}
:=\frac1{n-1}\sum_{\ell\ne i}X_{\ell j}.
\]
Writing $\mu_j=\E X_{1j}$, these weights are used
to test whether $\mu_r\le\min_{j\ne r}\mu_j$,
with applications to model selection.
In \cite{zhang2024winners,lei2025modern},
the statistic of interest is
\[
W_n=\frac1{\sqrt n}\sum_{i=1}^n
\left(X_{ir}-\sum_{j\ne r}p_{ij}X_{ij}\right),
\qquad
S_n=W_n-\E W_n.
\]
For this choice of $S_n$ we have 
\[
\Lambda_1\le4(1+\log(k-1)),
\qquad
\Lambda_2\le
\frac{20\lambda_n(1+\log(k-1))}{\sqrt n}.
\]
The difference bounds are proved in \cref{app:softmax_bounds}.
\end{example}

\begin{example}[Free energy of the Curie--Weiss model]\label{ex:curie_weiss}
Let $H_1,\ldots,H_n$ be i.i.d.\ symmetric random variables with
$|H_1|\le R$. Fix $\beta\in(0,1)$ and set
\[
F_n
=
\frac{1}{\sqrt{n}}\log\sum_{s\in\{-1,1\}^n}
\exp\left\{
\frac{\beta}{2n}\left(\sum_{i=1}^n s_i\right)^2
+\sum_{i=1}^n H_i s_i
\right\},
\]
Set
$S_n=F_n-\mathbb EF_n$. It satisfies
\[
\Lambda_1\le2R, 
\qquad
\Lambda_2
\le
\frac{4R^2\beta}
     {(1-\beta)\sqrt n}.
\]
The difference bounds are proved in \cref{app:curie_weiss_bounds}.

\end{example}

Other important examples include cross-validated risk on parametric M-estimators \cite{austern2025asymptotics}, message passing on dense graphs or consensus over distributed systems \cite{yemini2021characterizing}.

}

\subsection{\texorpdfstring{{Stein kernels}}{Stein kernels}}
\label{sec:first_order}

In this section, we consider instead statistics admitting a Stein kernel. A Stein kernel of \(S_n\) is an integrable random variable \(\tau_n\) satisfying
\begin{equation}\label{eq:stein_kernel}
\mathbb E[S_nf(S_n)]
=\mathbb E[\tau_nf'(S_n)],
\end{equation}
for every continuously differentiable \(f\) with bounded derivative. For a standard Gaussian variable, \(\tau_n\equiv1\) is a Stein kernel, while our normalization \(\mathbb E S_n^2=1\) implies \(\mathbb E\tau_n=1\) for any random variable $S_n$ admitting a Stein kernel $\tau_n$. When \(S_n\) has a density \(p\) supported on an interval, a Stein kernel is given by
\[
\tau(x)=\frac{1}{p(x)}\int_x^\infty yp(y)\,dy,
\qquad p(x)>0;
\]
see \cite[Section~2]{Saumard2019} for further discussion. In general, however, a Stein kernel need not exist.

Our bounds depend on the fluctuations of \(\tau_n\) around \(1\). We will designate by $(\mathcal{F}_i)$ a filtration with \(\mathcal F_0\) trivial such that \(S_n\) and \(\tau_n\) are \(\mathcal F_n\)-measurable, and define the martingale differences 
\[
D_i
=
\mathbb E[\tau_n\mid\mathcal F_i]
-
\mathbb E[\tau_n\mid\mathcal F_{i-1}],
\qquad i=1,\ldots,n.
\]
We will require that the martingale increments $(D_i)$ are either bounded or conditionally sub-Gaussian.

\begin{theorem}\label{thm:first_order_tail}
{Let $G$ be the Gaussian variable in the quantile-coupling with $S_n$.} Assuming that \ref{assumption}
 holds, we have \begin{enumerate}
\item[(A)] Suppose there are deterministic
$\sigma_1,\ldots,\sigma_n>0$ such that, for every
$i=1,\ldots,n$ and $\lambda\in\mathbb R$,
\[
\mathbb E\left[e^{\lambda D_i}\mid\mathcal F_{i-1}\right]
\le
\exp\left(\frac{\lambda^2\sigma_i^2}{2n^2}\right)
\qquad\text{a.s.}
\]
Then, for every $t>0$,
\[
\mathbb P\left(
\sqrt n(S_n-G)\ge \left(\frac1n\sum_{i=1}^n\sigma_i^2\right)^{1/2} t
\right)
\le
\frac{e^{5/2}}{\sqrt\pi}\,
\frac{e^{-t}}{\sqrt t}.
\]
\item[(B)] If $|D_i|\le R_i/n$ a.s.\ for deterministic
$ R_1,\dots, R_n>0$, then
\[
\mathbb P\Bigl(\sqrt{n}\left(S_n-G\right)\ge t\Bigl(\frac{1}{n}\sum_{i=1}^n R_i^2\Bigr)^{1/2}\Bigr)
\le\frac{e^4}{16}\,\frac{e^{-t}}{\sqrt t},\qquad t>0.
\]
If, in addition, $\E(D_i^2\mid\cF_{i-1})\le v_i^2/n^2$ a.s.\ for deterministic
$0<v_i\le R_i$, the same bound holds with $R_i$ replaced by
\[
L_i:=\frac{R_ip_i}{\varphi\bigl(\Phi^{-1}(1-p_i)\bigr)},
\qquad
p_i:=\frac{v_i^2}{R_i^2+v_i^2}.
\]
\end{enumerate}
\end{theorem}

For normalized sums of independent random variables, the bound can be expressed directly in terms of a Stein kernel of the summands.

\begin{corollary}\label{cor:normalized_sums}
Let $S_n=n^{-1/2}\sum_{i=1}^nX_i$, where
$X_1,\ldots,X_n$ are i.i.d.\ centered and
unit-variance random variables, and suppose that
$X_1$ admits a Stein kernel $\tau_X$ satisfying
\[
|\tau_X(X_1)-1|\le r\qquad\text{a.s.}
\]
for some \(r>0\). Let \(G\) denote the Gaussian variable in the quantile-coupling with \(S_n\). Then, for every \(t>0\),
\[
\mathbb P\left(\sqrt n(S_n-G)\ge rt\right)
\le
\frac{e^4}{16}\frac{e^{-t}}{\sqrt t}.
\]
\end{corollary}

\cref{cor:normalized_sums} follows from \cref{thm:first_order_tail}(B) with $\mathcal F_i=\sigma(X_1,\dots,X_i)$ and the Stein kernel $\tau_n=n^{-1}\mathbb{E}\big(\sum_{i=1}^n\tau_X(X_i)|S_n\big)$, for which $D_i=(\tau_X(X_i)-1)/n$ and hence $R_i=r$.

\begin{remark}\citet{Chatterjee2012} obtained strong coupling bounds under the conditions of \cref{cor:normalized_sums}. Using \citet[Theorem~1.2]{Chatterjee2012}, we obtain \[
{
\mathbb P\!\left(\sqrt n(\,S_n-G)\ge r t\right)
\le2 \sqrt2\,\exp\!\left(-\frac{t}{2\sqrt2}\right),
\qquad t\ge0.
}
\]
The ratio of our bound to this one is \[\frac{e^4}{32\sqrt{2}}\frac{e^{t\frac{1-2\sqrt{2}}{2\sqrt{2}}}}{\sqrt{t}}\le 1.21\frac{e^{-0.64t}}{\sqrt{t}},\] 
so our bound is tighter than the one proposed in \cite{Chatterjee2012} for all $t\ge 0.65$.
\end{remark}

\begin{remark}\label{rem:bounded_stein_kernels}
The hypothesis of \cref{cor:normalized_sums} holds in the following cases among many others,
with $X_1$ standardized as above.
\begin{enumerate}
\item[(i)] $X_1$ has a $c$-strongly log-concave
density $p(x)=e^{-V(x)}$, meaning that
$V''(x)\ge c>0$ on $\mathbb R$. Then
$\|\tau_X\|_\infty\le c^{-1}$
\cite[Section~2]{Saumard2019}, so one may take
\[
r=\max\{1,c^{-1}-1\}.
\]
For standard Gaussian summands, $\tau_X\equiv1$
and $S_n=G$ almost surely under the quantile coupling.

\item[(ii)] $X_1$ is a standardized
$\mathrm{Beta}(\alpha,\beta)$ variable, with
$\alpha,\beta>0$. The Stein kernel of
$\mathrm{Beta}(\alpha,\beta)$ on $(0,1)$ is
$x(1-x)/(\alpha+\beta)$
\cite[Section~3.1]{Saumard2019}, so
\[
\|\tau_X\|_\infty
=\frac{(\alpha+\beta)(\alpha+\beta+1)}{4\alpha\beta},
\qquad
r=\max\Bigl\{1,\
\frac{(\alpha+\beta)(\alpha+\beta+1)}{4\alpha\beta}-1
\Bigr\}.
\]
In particular, for $\alpha=\beta\ge\frac12$,
one may take $r=1$.
These densities are not log-concave when $\alpha<1$ or
$\beta<1$, so they are not covered by (i).

\item[(iii)] The density of $X_1$ is
$p(x)=\rho(x)p_0(x)$, where $p_0$ is a centered
density with connected support and a bounded
Stein kernel $\tau_0$, and
$M^{-1}\le\rho(x)\le M$ on that support for some
$M\ge1$. Then
\[
\|\tau_X\|_\infty\le M^2\|\tau_0\|_\infty;
\]
see \cite[Section~3.4]{Saumard2019}.
The densities in (i) and (ii) provide examples
of such $p_0$.
\end{enumerate}
\end{remark}

Whereas \cref{cor:normalized_sums} concerns sums
of independent random variables, the following
example involves a nonlinear function of
independent matrix entries.
\begin{example}[Linear eigenvalue statistics]
\label{ex:wigner_first_order}

Let $X$ be a real symmetric $n\times n$ matrix,
$n\ge2$, whose entries $X_{ij}$, $i\le j$, are
i.i.d., centered and of unit variance.
Suppose their common density is
\[
p(x) \propto e^{-V(x)},
\qquad
V\in C^3(\mathbb R),\quad
V''\ge c,\quad
\|V'''\|_\infty\le B,
\]
for constants $c>0$ and $B\ge0$.
Thus the entry distribution $p$ is strongly
log-concave, and the third derivative of
its log-density is bounded.

Write $\lambda_1,\dots,\lambda_n$ for the
eigenvalues of $n^{-1/2}X$.
Let $f:\mathbb R\to\mathbb R$ be twice
continuously differentiable, with $f'$ and $f''$
bounded, and suppose that
\[
\sigma_{f,n}^2
:=\Var\Bigl(\sum_{j=1}^n f(\lambda_j)\Bigr)>0.
\]
Set
\[
W:=\frac1{\sigma_{f,n}}
\Bigl(\sum_{j=1}^n f(\lambda_j)
-\E\sum_{j=1}^n f(\lambda_j)\Bigr),
\]
and define
\[
\ell_n:=
\frac{\sqrt2}{\sigma_{f,n}^{2}}
\left(
\frac{3\|f'\|_\infty\|f''\|_\infty}
     {c^{3/2}n}
+
\frac{B\|f'\|_\infty^2}
     {c^{5/2}\sqrt n}
\right).
\]
Let $G$ be the standard Gaussian variable in the quantile
coupling with $W$. If $\ell_n>0$, then
\[
\mathbb P(W-G\ge\ell_n t)
\le
\frac{e^{5/2}}{\sqrt\pi}\frac{e^{-t}}{\sqrt t},
\qquad t>0.
\]
For standard Gaussian entries, one may take
$c=1$ and $B=0$, so the second term vanishes
and the coupling scale is $n^{-1}$ whenever
$\inf_n\sigma_{f,n}>0$.
If $\ell_n=0$, then $W=G$ almost surely.
The proof is given in \cref{app:matrix_examples}.
\end{example}

\subsection{Second-order Stein kernels and the case
\texorpdfstring{$\E S_n^3=0$}{vanishing third moment}}\label{sec:second_order}

We now consider the case \(\mathbb E S_n^3=0\), using the notion of second-order Stein kernels introduced by \citet{Fathi2021}. A second-order Stein kernel of \(S_n\) is an integrable random variable \(\Theta_n\) satisfying
\begin{equation}\label{eq:second_order_kernel}
\mathbb E[\Theta_nf''(S_n)]
=\mathbb E[S_nf(S_n)-f'(S_n)],
\end{equation}
for every twice continuously differentiable \(f\) with bounded second derivative. When $S_n$ has a density $p$ with connected support and \(\E|S_n|^3<\infty\), a second-order Stein kernel 
is obtained from the Stein kernel $\tau$ above by the iterated formula of
\cite[Proposition~2.2]{Fathi2021},
\[
\Theta_n(x)=\frac1{p(x)}\int_x^\infty\bigl(\tau(y)-1\bigr)p(y)\,dy,
\]
where $p(x)>0$.
More generally, we assume throughout this section that $S_n$ admits both
a Stein kernel $\tau_n$ and a second-order Stein
kernel $\Theta_n$. Taking $f(s)=s^2/2$ in \cref{eq:second_order_kernel} gives
\[
\mathbb E\Theta_n=\frac12\mathbb E S_n^3=0.
\]
With \(\mathcal F_i\) as in \Cref{sec:first_order}, and assuming in addition that \(\Theta_n\) is \(\mathcal F_n\)-measurable, we define the martingale differences
\[
\Delta_i
:=
\mathbb E[\Theta_n\mid\mathcal F_i]
-
\mathbb E[\Theta_n\mid\mathcal F_{i-1}],
\qquad i=1,\ldots,n,
\]
so that \(\Theta_n=\sum_{i=1}^n\Delta_i\). Mirroring the assumptions of \Cref{sec:first_order}, we state the following theorem assuming either boundedness or conditional sub-Gaussianity of the martingale increments $(D_i)$ and $(\Delta_i)$.

\begin{theorem}\label{thm:second_order_tail}
{
Let $G$ be the Gaussian variable in the quantile coupling with $S_n$. Assume that \ref{assumption} holds and $\E S_n^3=0$.}
\begin{enumerate}
\item[(A)] Suppose there are deterministic $\sigma_{1,i},\sigma_{2,i}>0$ such
that, for every $i=1,\ldots,n$ and $\lambda\in\mathbb R$,
\[
\mathbb E\left[e^{\lambda D_i}\mid\mathcal F_{i-1}\right]
\le
\exp\left(\frac{\lambda^2\sigma_{1,i}^2}{2n^2}\right)
\quad\text{and}\quad
\mathbb E\left[e^{\lambda\Delta_i}\mid\mathcal F_{i-1}\right]
\le
\exp\left(\frac{\lambda^2\sigma_{2,i}^2}{2n^3}\right)
\qquad\text{a.s.}
\]
Then, writing $\sigma_j:=(\frac1n\sum_{i=1}^n\sigma_{j,i}^2)^{1/2}$ for $j=1,2$, we have, for every $t>0$,
\[
\mathbb P\Bigl(n(S_n-G)\ge\sigma_2\arcsinh\Bigl(\frac{\sqrt n\,\sigma_1}{\sigma_2}\Bigr)t\Bigr)
\le4\,\frac{\exp\bigl(-3\cdot2^{-5/3}t^{2/3}\bigr)}{t^{1/3}}.
\]
\item[(B)] If $|D_i|\le R_{1,i}/n$ and $|\Delta_i|\le R_{2,i}/n^{3/2}$ a.s.\
for deterministic $R_{1,i},R_{2,i}>0$, then, for every
$t>0$,
\[
\mathbb P\Bigl(n(S_n-G)\ge\Tilde R_2\arcsinh\Bigl(\frac{\sqrt n\,\Tilde R_1}{\Tilde R_2}\Bigr)t\Bigr)
\le5\,\frac{\exp\bigl(-3\cdot2^{-5/3}t^{2/3}\bigr)}{t^{1/3}},
\]
where $\Tilde R_j:=(\frac1n\sum_{i=1}^nR_{j,i}^2)^{1/2}$ for $j=1,2$.

In addition, for either or both of $j=1,2$, suppose there are deterministic
$0<v_{j,i}\le R_{j,i}$ such that, a.s.\ for every $i$,
\[
\begin{aligned}
\E(D_i^2\mid\cF_{i-1})&\le\frac{v_{1,i}^2}{n^2}
&&\text{if }j=1,\\
\E(\Delta_i^2\mid\cF_{i-1})&\le\frac{v_{2,i}^2}{n^3}
&&\text{if }j=2.
\end{aligned}
\]
Then the same bound holds with $R_{j,i}$ replaced,
for each such $j$, by $L_{j,i}$, defined as $L_i$ in
\cref{thm:first_order_tail}(B) with $(R_{j,i},v_{j,i})$
in place of $(R_i,v_i)$.
\end{enumerate}
\end{theorem}

\begin{remark}

When $\sigma_1,\sigma_2$ in part (A) or
$\widetilde R_1,\widetilde R_2$ in part (B) of
\cref{thm:second_order_tail} can be chosen as fixed
positive constants, as for normalized sums of i.i.d.\
random variables with bounded first- and second-order
Stein kernels,
\[
\arcsinh\left(\frac{\sqrt n\,\sigma_1}{\sigma_2}\right)
=\frac12\log n+O(1),
\]
giving a coupling scale of order $(\log n)/n$.
This rate also appears in
\cite[Corollary~4.4]{Fathi2021} for Gaussian
approximation of normalized sums in
Wasserstein-$2$ distance.

For comparison,
\citet[Theorem~2.1]{BhattacharjeeGoldstein2016}
build on \citet{Chatterjee2012} and obtain an
exponential-moment bound at the $n^{-1/2}$ scale for normalized sums of bounded i.i.d.\ variables
with vanishing third moment.
Their result also covers lattice distributions
and does not require the summands to admit
Stein kernels.
The faster scale obtained here relies on our
additional first- and second-order Stein-kernel
assumptions.

The scale of our bound is however asymptotically suboptimal by a $\log(n)$ factor. 
Indeed, for i.i.d.\ summands with vanishing third moment,
finite fourth moment and satisfying Cram\'er's condition,
one has  $S_n-G=O_p(n^{-1})$ 
\cite[Theorem~2.4 and Section~2.6]{Hall1992}.
\end{remark}

\section{ Efficient concentration inequalities}\label{sec:efficient}
In many settings, it is important to obtain sharp tail and quantile bounds for $S_n$ that are valid in finite samples (e.g., \cite{bartlett2002rademacher,zhou2018non,audibert2009exploration,MaurerPontil2009,mnih2008empirical,yemini2021characterizing}). Classical concentration inequalities, such as McDiarmid's inequality and Bernstein-type bounds, are valid at every sample size but remain conservative even asymptotically: they do not recover the Gaussian tails and quantiles predicted by the central limit theorem. Conversely, the central limit theorem provides asymptotic approximations but is not valid in finite samples.  We call a concentration inequality \emph{efficient}
if it is both valid in finite samples and asymptotically tight, in the sense that it converges to the Gaussian limit.

For empirical averages, \cite{AusternMackey2022}
obtained efficient concentration inequalities by
applying the union bound: for any $\rho\in[0,1]$
and $G$ as in \cref{def:quantile_coupling},
\[
\mathbb P(S_n\ge t)
\le \mathbb P(G\ge \rho t)
+\mathbb P\bigl(S_n-G\ge(1-\rho)t\bigr).
\]
They bounded the second term, which corresponds to a strong coupling inequality, using
Wasserstein-$p$ distances.
Several recent works proposed other methods for obtaining efficient concentration inequalities \cite{MartinezTaboadaRamdas2026,ramdas2026variance,ming2026gaffke,AusternMackey2024, wang2026tail}. However, these are proven to be efficient only for empirical averages.

In this section, we derive efficient concentration inequalities and
quantile bounds for statistics that need not be linear,
by controlling the excess Wasserstein divergence instead.
As it did for strong coupling inequalities, this yields substantially tighter bounds. We obtain a further improvement by avoiding the union-bound step used in \cite{AusternMackey2022}.

Throughout this section, $Z$ denotes a standard Gaussian variable independent of $S_n$ and for all $T\ge 0$ we write the interpolated random variable
\[
X_T:=e^{-T}S_n+\sqrt{1-e^{-2T}}\,Z.
\]

We first show how one can obtain efficient quantile bounds. 
To this end, define the upper quantile of a random variable $U$ by
\[
\overline F_U^{-1}(p):=
\sup\{t\in\mathbb R:\mathbb P(U\ge t)\ge p\},
\qquad p\in(0,1).
\]

\begin{theorem}\label{thm:smoothed_quantile}Suppose that $S_n\in L^2$. 
For all $\alpha\in(0,1)$, $T>0$ and $x\ge0$,
we have
\begin{align*}
\overline F_{S_n}^{-1}(\alpha)
\le\inf\Bigl\{t\in\mathbb R:\
&u_{T,x}(t,\alpha)
>\widetilde W_x(X_T,\mathcal N(0,1))^2\Bigr\},
\end{align*}where we define \[
u_{T,x}(t,\alpha):=
\int_0^\alpha
\Bigl(
e^{-T}t+\sqrt{1-e^{-2T}}\,
\Phi^{-1}\Bigl(1-\frac u\alpha\Bigr)
-\Phi^{-1}(1-u)-x
\Bigr)_+^2\,du,
\]
for $t\in\mathbb R$, $\alpha\in(0,1)$. 
\end{theorem}

\begin{proof}  Let $t\in \mathbb R$ be such that $u_{T,x}(t,\alpha)>\widetilde W_x(X_T,\mathcal{N}(0,1))^2$. We will prove by contradiction that $\mathbb{P}(S_n\ge t)< \alpha$.

Suppose that $\mathbb P(S_n\ge t)\ge\alpha$. Fix $u\in (0,\alpha)$. We first prove that
\[
\overline F_{X_T}^{-1}(u)
\ge e^{-T}t
+\sqrt{1-e^{-2T}}\Phi^{-1}\Bigl(1-\frac{u}{\alpha}\Bigr).
\] Indeed, set \[y=e^{-T}t+\sqrt{1-e^{-2T}}\Phi^{-1}\Bigl(1-\frac{u}{\alpha}\Bigr).\] We note that when $S_n\ge t$ and $Z\ge\frac{y-e^{-T}t}{\sqrt{1-e^{-2T}}}$ we have $X_T\ge y$. Hence we obtain
that 
\begin{align*}
\mathbb P(X_T\ge y)
&\ge \mathbb P\left(
S_n\ge t,\,
Z\ge\frac{y-e^{-T}t}{\sqrt{1-e^{-2T}}}
\right)
\\&\overset{(a)}{=} \mathbb P\left(
S_n\ge t\right)\mathbb P\left(
Z\ge\frac{y-e^{-T}t}{\sqrt{1-e^{-2T}}}
\right) \\
&\ge \alpha\left[
1-\Phi\left(
\frac{y-e^{-T}t}{\sqrt{1-e^{-2T}}}
\right)\right]\\&\overset{(b)}{=}u,
\end{align*}where to obtain $(a)$ we exploit the independence of $S_n$ and $Z$ and where (b) is a consequence of the definition of $y$. This proves the claimed lower bound on $\overline F_{X_T}^{-1}(u)$.

Now, by \cref{qt_representation},
\begin{align*}
\widetilde W_{x}(X_T,\mathcal N(0,1))^2
&=\int_0^1
\Big(
\overline F_{X_T}^{-1}(u)-\Phi^{-1}(1-u)-x
\Big)_+^2\,du\\
&\ge\int_0^\alpha
\Bigg(
e^{-T}t
+\sqrt{1-e^{-2T}}\Phi^{-1}\Bigl(1-\frac{u}{\alpha}\Bigr)
-\Phi^{-1}(1-u)-x
\Bigg)_+^2\,du
\\&=u_{T,x}(t,\alpha).
\end{align*}There is hence a contradiction, which implies that
$\mathbb P(S_n\ge t)<\alpha$, and therefore
$\overline F_{S_n}^{-1}(\alpha)\le t$.
\end{proof}

\Cref{thm:smoothed_quantile} bounds the upper quantile of \(S_n\) for a given level \(\alpha\). For a tail inequality, we instead fix a threshold \(t\) and seek to bound \(\mathbb P(S_n\ge t)\). The same inequality answers this question by solving for \(\alpha\) rather than \(t\).

\begin{theorem}\label{thm:smoothed_tail}
Under the conditions of \cref{thm:smoothed_quantile}, for all $t\in\mathbb R$, $T>0$ and
$x\ge0$, we have
\begin{align*}
\mathbb P(S_n\ge t)
\le\inf\Bigl\{\alpha\in(0,1):u_{T,x}(t,\alpha)
>\widetilde W_x(X_T,\mathcal N(0,1))^2\Bigr\},
\end{align*}
where the right-hand side is defined as $1$ if the set is empty and we set \[
u_{T,x}(t,\alpha):=
\int_0^\alpha
\Bigl(
e^{-T}t+\sqrt{1-e^{-2T}}\,
\Phi^{-1}\Bigl(1-\frac u\alpha\Bigr)
-\Phi^{-1}(1-u)-x
\Bigr)_+^2\,du.
\]
 
\end{theorem}

\cref{thm:smoothed_quantile,thm:smoothed_tail} hold for any random variable $S_n$ that admits two moments. We apply them to functions $f_n$ that have bounded differences. Let $\Lambda_1,\Lambda_2$ be as defined in \cref{sec:bounded_differences}. We prove that if $\Lambda_1=O(1)$ and $\Lambda_2=o(1)$, the tail (resp. quantile) bounds derived in \cref{thm:smoothed_tail} (resp. \cref{thm:smoothed_quantile}) are efficient. Moreover we propose a tail and quantile bound, computable knowing only 
$n$, $\Lambda_1$, $\Lambda_2$ and the tail level $\alpha$.

\begin{corollary}\label{cor:computable_concentration}
Suppose that $S_n=f_n(\mathbf X)$ is centered with
variance one and finite scaled difference bounds
$\Lambda_1,\Lambda_2$ as in
\cref{sec:bounded_differences}.
Fix $\kappa>0$ and $x\ge0$, and set
$T=\frac12\log(1+\Lambda_1^2/(n\kappa^2))$.
Then, for every $t\in\mathbb R$,
\[
\mathbb P(S_n\ge t)
\le
\inf\left\{
\alpha\in(0,1):
u_{T,x}(t,\alpha)>
\bigl[\omega^T_{\Lambda_1,\Lambda_2}(n,x)\bigr]^2
\right\},
\]
where the right-hand side is defined as $1$ if the set is empty. For every $\alpha\in(0,1)$, we also have
\[
\overline F_{S_n}^{-1}(\alpha)
\le
\inf\left\{
t\in \mathbb R:
u_{T,x}(t,\alpha)>
\bigl[\omega^T_{\Lambda_1,\Lambda_2}(n,x)\bigr]^2
\right\},
\]
where $\omega^T_{\Lambda_1,\Lambda_2}(n,x)$ is a computable bound defined in \cref{lem:bd_smoothed} that depends only on $\Lambda_1,\Lambda_2$.

Moreover, if $0<\rho_n<1$, then, for every $t\ge0$,
\begin{align}
\mathbb P(S_n\ge t)
&\le
\Phi^c\left(
\frac{
t-\frac{2\,\Lambda_1}{\sqrt n}
\log\left(\frac{2}{\rho_n\varphi(t)}\right)
}{
\sqrt{
1+\frac{2\Lambda_1^2}{n}
\log\left(\frac{2}{\rho_n\varphi(t)}\right)
}
}
-\rho_n\left(
4\log\frac{2}{\rho_n\varphi(t)}+6
\right)
\right)
+\rho_n\varphi(t).
\label{eq:computable-tail-main}
\end{align}

If $\Lambda_1=O(1)$ and $\Lambda_2=o(1)$ as
$n\to\infty$, then $\rho_n\to0$ and the right-hand
side converges to $\Phi^c(t)$ for every fixed $t\ge0$. Thus the bound is asymptotically sharp.
\end{corollary}The proof is in \cref{lkast}.

\subsection{Numerical comparison}\label{sec:numerical_known_variance}

We compare the upper quantile bounds obtained
 in
\cref{cor:computable_concentration}, minimizing
numerically over $\kappa$ and $x$.
Throughout the comparison, $S_n$ is centered with variance
one, and its first and second differences are bounded by
$\Lambda_1/\sqrt n$ and $\Lambda_2/(n-1)$, respectively.
Thus all the bounds are evaluated using only
$n$, $\Lambda_1$, $\Lambda_2$ and the probability
level $\alpha$.

We compare with the following upper quantile bounds,
whose precise formulas are recorded in
\cref{app:numerical_comparators}:
\begin{itemize}
\item the Bernstein-type bound for functions of bounded
interaction \cite[Theorem~3]{Maurer2019}, specialized
as in \cref{eq:comparator_maurer};
\item  a projection--Cantelli bound that we construct
by combining the Bentkus inequality for the first-order
projection with Cantelli's inequality for the remainder;
see \cref{eq:comparator_projection}.
\end{itemize}

We consider different values for $\Lambda_2$
\[
\Lambda_2=\frac{2\Lambda_1}{\sqrt n},\qquad
\Lambda_2=\frac{4\Lambda_1}{\sqrt n},\qquad
\Lambda_2=\frac{\Lambda_1}{n^{1/3}}.
\]

The first scale reflects the relative size of the
difference bounds for bounded-kernel U-statistics
in \cref{ex:ustat_bounded}.

\begin{figure}[tbp]
\centering
\includegraphics[width=\textwidth]
{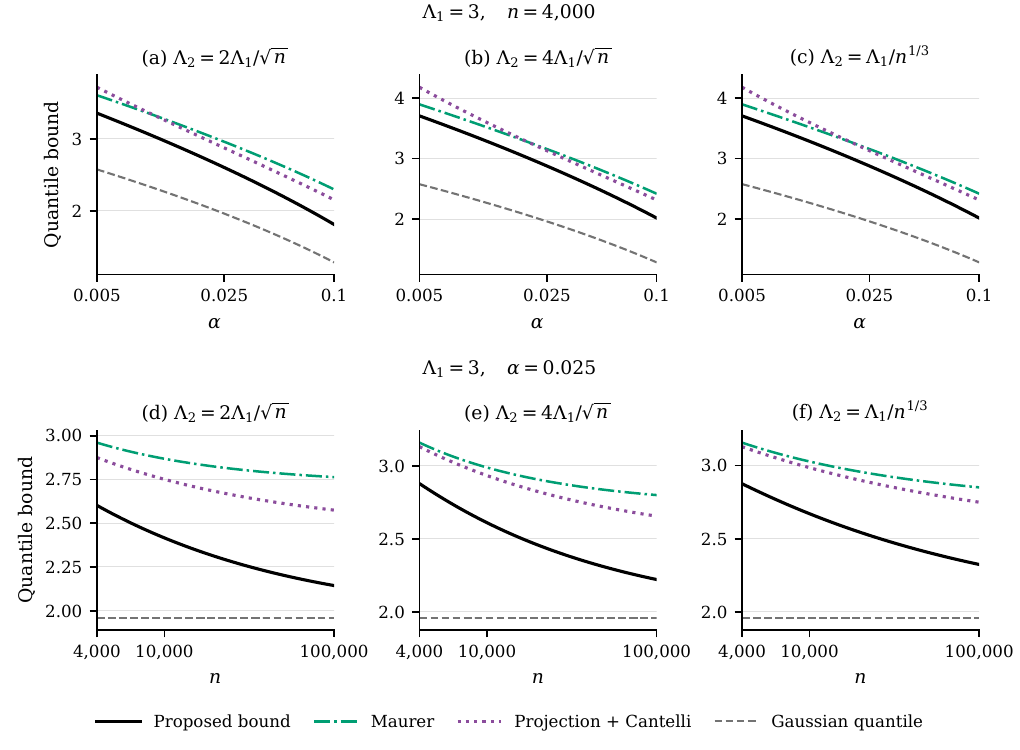}
\caption{Upper quantile bounds for $\Lambda_1=3$.
Top row: $0.005\le\alpha\le0.1$ at $n=4{,}000$.
Bottom row: $4{,}000\le n\le10^5$ at $\alpha=0.025$.
Columns correspond, from left to right, to the three
displayed interaction scales. The comparison bounds are
\cref{eq:comparator_maurer,eq:comparator_projection}.
The dashed grey curve is the standard Gaussian quantile,
included as a reference rather than an upper bound.}
\label{fig:quantile_comparison}
\end{figure}

Figure~\ref{fig:quantile_comparison} compares the bounds
at $\Lambda_1=3$, varying $\alpha$ at $n=4{,}000$
and varying $n$ at $\alpha=0.025$.
The proposed bound is smaller than both comparison bounds
throughout the displayed range for all three interaction
scales. The Gaussian quantile $\Phi^{-1}(1-\alpha)$
is included as a reference. Further comparisons for other values of $\Lambda_1$
are given in \cref{app:further_numerics}.

\subsection{Unknown variance: Empirical bounds}
\label{sec:unknown_variance}

In applications, we observe $h_n(\mathbf X)$ but may
know neither its mean nor its variance. To obtain
confidence bounds for $\E h_n(\mathbf X)$, write
$S_n=f_n(\mathbf X)=h_n(\mathbf X)-\E h_n(\mathbf X)$
and $\sigma^2=\Var(S_n)>0$. A tail bound
$\mathbb P(|S_n|>b_\alpha)\le\alpha$
then gives the confidence interval
$h_n(\mathbf X) \mp b_\alpha$
for $\E h_n(\mathbf X)$,
with coverage at least $1-\alpha$.

Here $\Lambda_1,\Lambda_2$ bound the differences
before variance normalization: for every input
vector $\mathbf x$ and replacement values $u,v$,
\begin{equation}\label{eq:unnormalized_difference_bounds}
\begin{aligned}
\left|h_n(\mathbf x)
-h_n(\mathbf x^{i\leftarrow u})\right|
&\le\frac{\Lambda_1}{\sqrt n},\\
\left|h_n(\mathbf x)
-h_n(\mathbf x^{i\leftarrow u})
-h_n(\mathbf x^{j\leftarrow v})
+h_n(\mathbf x^{i\leftarrow u,j\leftarrow v})\right|
&\le\frac{\Lambda_2}{n-1},
\qquad i\ne j.
\end{aligned}
\end{equation}
Centering leaves these differences unchanged.
If $\sigma$ were known, we could apply
\cref{cor:computable_concentration} to $S_n/\sigma$,
whose difference bounds are
$\Lambda_1/\sigma,\Lambda_2/\sigma$. The difficulty is that $\sigma$ is unknown:
it must be estimated from the observations, and
the resulting uncertainty must be accounted for
to preserve the coverage guarantee.

\begin{proposition}\label{prop:estimated_variance}
For fixed $n$ and $\alpha\in(0,1)$, define
\[
q_\alpha(\Lambda_1,\Lambda_2)
:=
\inf_{\kappa>0,\ x\ge0}
\inf\left\{
t\ge0:
u_{T,x}(t,\alpha)>
\bigl[\omega^T_{\Lambda_1,\Lambda_2}(n,x)\bigr]^2
\right\},
\quad
T=\frac12\log\left(1+\frac{\Lambda_1^2}{n\kappa^2}\right),
\]
where $u_{T,x}$ and $\omega^T_{\Lambda_1,\Lambda_2}$
are as in \cref{cor:computable_concentration}.

In the setting above, suppose that, for some
$0<\delta<\alpha<1$, nonnegative endpoints
$\widehat\sigma_L\le\widehat\sigma_U$ computed from
$X_1,\dots,X_n$ satisfy
\[
\mathbb P(
\widehat\sigma_L\le\sigma\le\widehat\sigma_U
)\ge1-\delta.
\]

Then
\[
\mathbb P\left(
S_n>
\sup_{\substack{\widehat\sigma_L\le s\le\widehat\sigma_U\\s>0}}
s\,q_{\alpha-\delta}\left(
\frac{\Lambda_1}{s},\frac{\Lambda_2}{s}
\right)
\right)\le\alpha.
\]
\end{proposition}

For i.i.d.\ inputs and symmetric $h_n$, meaning
that $h_n$ is invariant under permutations of
its arguments, \cref{lem:score_interval} constructs
a confidence interval for $\sigma$ from
$X_1,\dots,X_n$.
Assume that $0$ belongs to the input space and define
\[
d_i:=h_n(\mathbf X)-h_n(\mathbf X^{i\leftarrow0}),
\qquad
\bar d:=\frac1n\sum_{i=1}^n d_i,
\qquad
\widehat v:=\sum_{i=1}^n(d_i-\bar d)^2.
\]
The interval has explicit endpoints in terms of
$\widehat v,\Lambda_1,\Lambda_2$.
\Cref{lem:optimized_variance_upper} gives an upper
confidence bound $\widehat\sigma_U$ satisfying
$\mathbb P(\sigma>\widehat\sigma_U)\le\delta$,
which we use in the numerical comparison below.

Other confidence intervals for $\sigma$ can also
be used in \cref{prop:estimated_variance}. 
For means of bounded i.i.d.\
observations, \citet[Theorem~10]{MaurerPontil2009}
give confidence bounds for the standard deviation,
and
\citet[Corollaries~4.3 and~4.4]{MartinezTaboadaRamdasVariance2026}
give variance confidence sequences.
For functions of i.i.d.\ inputs with bounded first
and second differences,
\citet[Corollary~3]{MaurerPontil2018} give a variance
interval based on $n+1$ observations.

\paragraph*{Numerical comparison}
We use the upper confidence bound $\widehat\sigma_U$
of \cref{lem:optimized_variance_upper}, and take
$\widehat\sigma_L=0$.
Following the allocation suggested in
\cite[Remark~3]{AusternMackey2022}, we set
\[
\delta=\frac{\alpha}{\sqrt n}\Phi^{-1}(1-\alpha).
\]
The split $\delta=\gamma+\eta$ within the variance
bound is optimized numerically as in
\cref{eq:optimized_variance_upper}.

We numerically evaluate the refinement of
\cref{prop:estimated_variance} given in
\cref{eq:empirical_cantelli_refinement}, with
$\widehat\sigma_L=0$.
The Maurer and projection--Cantelli comparison
bounds use the same upper confidence bound
$\widehat\sigma_U$ and are evaluated at level
$\alpha-\delta$; see \cref{app:empirical_comparators}.

\begin{figure}[tbp]
\centering
\includegraphics[width=\textwidth]
{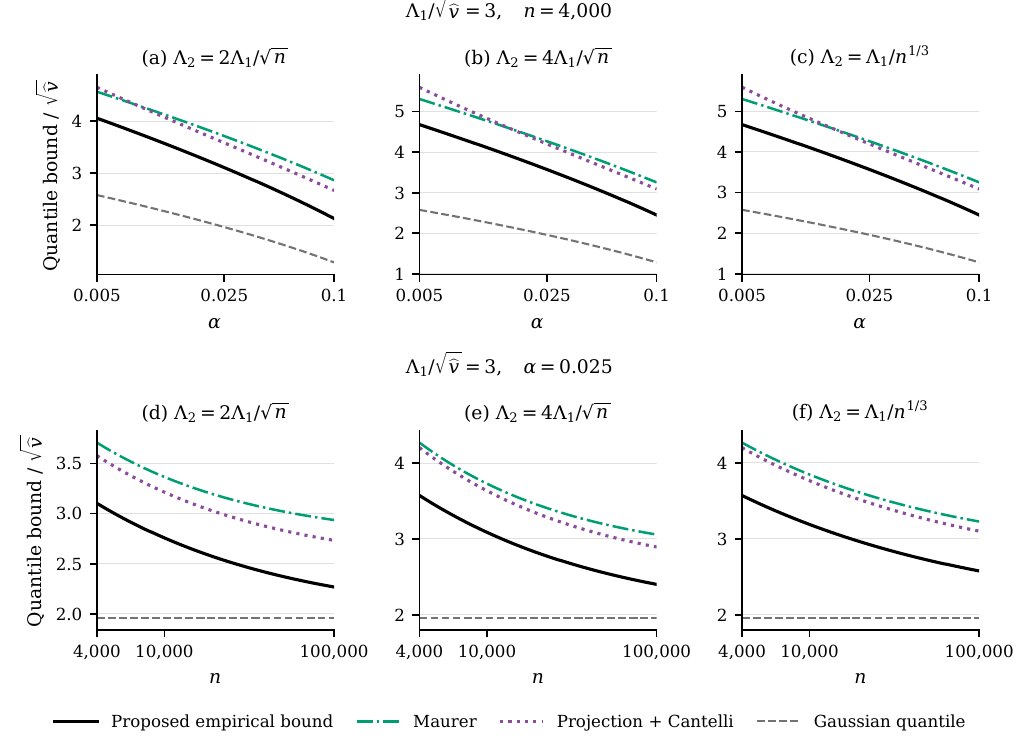}
\caption{Upper quantile bounds with estimated variance,
for $\Lambda_1/\sqrt{\widehat v}=3$.
Top row: $0.005\le\alpha\le0.1$ at $n=4{,}000$.
Bottom row: $4{,}000\le n\le10^5$ at $\alpha=0.025$.
Columns correspond to the interaction scales in
Figure~\ref{fig:quantile_comparison}.
The proposed bound is
\cref{eq:empirical_cantelli_refinement} with $\widehat\sigma_L=0$;
the comparison bounds are the Maurer and
projection--Cantelli bounds of
\cref{app:empirical_comparators}.
All bounds are divided by $\sqrt{\widehat v}$.
The dashed grey curve shows $\Phi^{-1}(1-\alpha)$
as a reference.}
\label{fig:empirical_variance_comparison}
\end{figure}

Figure~\ref{fig:empirical_variance_comparison} uses
the same interaction scales and ranges of $n$ and
$\alpha$ as Figure~\ref{fig:quantile_comparison}.
Here $\Lambda_1/\sqrt{\widehat v}=3$, and all
upper quantile bounds are expressed in units of
$\sqrt{\widehat v}$.
The proposed bound is smaller than both comparison
bounds throughout the displayed range.

Further comparisons for other values of
$\Lambda_1/\sqrt{\widehat v}$ are given in
\cref{app:further_numerics}.

\section{Score bounds}
\label{sec:score_bounds}
The main innovation of the paper is the introduction of the excess Wasserstein divergence $\widetilde W_x(\cdot,\cdot)$. However, since $\widetilde W_x$ does not satisfy the triangle inequality, it is not a metric but a divergence, meaning that the usual results that are used to control the Wasserstein-$p$ bound, namely the Otto--Villani bound \citep[Lemma~2]{OttoVillani2000}, do not apply in this setting. A key step of our proofs is therefore to develop novel score bounds that control it.

Let $Z\sim\mathcal N(0,1)$ be independent of $S_n$, and set
\[
X_t=e^{-t}S_n+\sqrt{1-e^{-2t}}\,Z,
\qquad t\ge0.
\]This is the Ornstein--Uhlenbeck interpolation between $S_n$ and $Z$.
For $t>0$, let $\rho_t$ denote the
density of $X_t$. A key quantity is\[
\xi_t(y)=-\frac{\rho_t'(y)}{\rho_t(y)}-y,
\] which intuitively captures how much the distribution of $X_t$ changes over the interpolation path. The quantity $-\frac{\rho_t'(y)}{\rho_t(y)}$ is often called the score of $X_t$; and if $S_n$ is a standard normal then $-\frac{\rho_t'(y)}{\rho_t(y)}=y$, so that $\xi_t\equiv0$. We obtain an upper bound for $\widetilde W_x(X_T,\mathcal{N}(0,1))$ for various $T\in [0,\infty)$ in terms of this score function.

\begin{lemma}\label{lem:score_bound_main_paper} 
{
Let $x\ge0$ and $T\ge0$, and suppose that $S_n\in L^2$. Let
$f:[T,\infty)\to\mathbb{R}$ be a continuous nonincreasing function that is
continuously differentiable on $(T,\infty)$ and satisfies $f(T)=1$ and
$f(t)\to0$ as $t\to\infty$. Then
\begin{align*}
\widetilde{W}_x(X_T, \mathcal{N}(0,1))
&\le\int_T^\infty
\left\|\left(-\xi_t(X_t)+f'(t)x\right)_+\right\|_2\,dt
\\&=\int_T^\infty  \left\| \left( \E \left[ e^{-t}S_n
- \frac{e^{-2t}}{\sqrt{1-e^{-2t}}}Z \,\middle|\, X_t \right]
 + f'(t)x \right)_+ \right\|_2 dt.
\end{align*}}

\end{lemma}

\begin{proof}
We define
\[
g(t):=\widetilde W_{xf(t)}(X_t,\mathcal N(0,1)).
\]
We have
\[
g(T)=\widetilde W_x(X_T,\mathcal N(0,1)),
\qquad
\lim_{t\to\infty}g(t)=0,
\]
since $0\le g(t)\le\|X_t-Z\|_2\to0$.

Let $\mu_t$ and $F_t$ denote the law and distribution
function of $X_t$. For $0<a\le b$, put
$\phi_{a,b}=F_b^{-1}\circ F_a$.
Since $\rho_t$, the density of $X_t$, is strictly positive for $t>0$,
both $F_a$ and $F_b^{-1}$ are strictly increasing,
and $\phi_{a,b}$ transports $\mu_a$ to $\mu_b$.

As in the proof of \cite[Lemma~2]{OttoVillani2000},
these maps satisfy the flow equation
\[
\partial_t\phi_{a,t}(y)
=\xi_t(\phi_{a,t}(y)),
\qquad
\phi_{a,a}(y)=y.
\]
Moreover, differentiation of the Gaussian convolution gives
\begin{equation}\label{eq:score_velocity_identity}
-\xi_t(X_t)
=
\E\left[
e^{-t}S_n-\frac{e^{-2t}}{\sqrt{1-e^{-2t}}}Z
\,\middle|\,X_t
\right].
\end{equation}

By \cref{lem:score_absolute_continuity}, $g$ is
absolutely continuous on every finite interval $[T,b]$
and $\int_T^\infty|g'(t)|\,dt<\infty$.

Therefore,
\begin{align*}
\widetilde W_x(X_T,\mathcal N(0,1))
=g(T)-\lim_{b\to\infty}g(b)
=\int_T^\infty D^+g(t)\,dt,
\end{align*}
where
\[
D^+g(t):=
\limsup_{s\downarrow0}
\frac{g(t)-g(t+s)}{s}
=-g'(t)
\quad\text{for almost every }t>T.
\]

It remains to bound $D^+g(t)$. Fix $t>T$ and $s>0$,
and let $(X_{t+s},Z')$ be an optimal coupling in the
definition of $g(t+s)$, so that $Z'$ is standard Gaussian and
\[
\|(X_{t+s}-Z'-xf(t+s))_+\|_2=g(t+s).
\]
Such a coupling exists by \cref{lem:tail_reduction}. Since
\[
\phi_{t,t+s}^{-1}(X_{t+s})\sim\mu_t,
\]
the pair $(\phi_{t,t+s}^{-1}(X_{t+s}),Z')$ is an admissible
coupling in the definition of $g(t)$. Hence
\[
g(t)
\leq
\left\|
\left(
\phi_{t,t+s}^{-1}(X_{t+s})-Z'-f(t)x
\right)_+
\right\|_2.
\]
By the mean value theorem, there exists
$\widetilde t\in[t,t+s]$ such that
\[
f(t+s)-f(t)=sf'(\widetilde t).
\]
Using $(a+b)_+\leq a_++b_+$ and Minkowski's inequality,
we obtain
\begin{align*}
g(t)
&\leq
\left\|
\left(
X_{t+s}-Z'-f(t+s)x
\right)_+
\right\|_2 + 
\left\|
\left(
\phi_{t,t+s}^{-1}(X_{t+s})-X_{t+s}
+sf'(\widetilde t)x
\right)_+
\right\|_2\\
&=
g(t+s)
+
\left\|
\left(
\phi_{t,t+s}^{-1}(X_{t+s})-X_{t+s}
+sf'(\widetilde t)x
\right)_+
\right\|_2.
\end{align*}
Since $\mu_{t+s}=(\phi_{t,t+s})_\#\mu_t$, this implies
\[
g(t)-g(t+s)
\leq
\left\|
\left(
X_t-\phi_{t,t+s}(X_t)+sf'(\widetilde t)x
\right)_+
\right\|_2.
\]
By the flow equation and the mean value theorem, the
expression inside the positive part equals
\[
\int_t^{t+s}
\bigl[-\xi_u(\phi_{t,u}(X_t))+xf'(u)\bigr]\,du.
\]
Taking positive parts and applying Minkowski's inequality
gives
\[
g(t)-g(t+s)
\le\int_t^{t+s}
\left\|
\left(-\xi_u(X_u)+xf'(u)\right)_+
\right\|_2\,du.
\]
The integrand is locally integrable by
\cref{eq:score_velocity_identity} and $S_n\in L^2$.
Dividing by $s$ and applying the Lebesgue differentiation
theorem, we obtain, for almost every $t>T$,
\[
D^+g(t)
\leq
\left\|
\left(
-\xi_t(X_t)+f'(t)x
\right)_+
\right\|_2.
\]
Integrating and using \cref{eq:score_velocity_identity} gives
\[
\widetilde W_x(X_T,\mathcal N(0,1))
\le\int_T^\infty
\left\|
\left(
\E\left[
e^{-t}S_n-
\frac{e^{-2t}}{\sqrt{1-e^{-2t}}}Z
\,\middle|\,X_t
\right]+f'(t)x
\right)_+
\right\|_2\,dt.
\]
\end{proof}

\begin{remark}
For comparison, \citet[Lemma~2]{OttoVillani2000} bound the Wasserstein-$p$ distance to the Gaussian by     \begin{align*}W_p(S_n,\mathcal{N}(0,1))&\le\int_0^\infty
\left\|-\xi_t(X_t)\right\|_p\,dt
\\&=\int_0^\infty  \left\|\E \left[ e^{-t}S_n
- \frac{e^{-2t}}{\sqrt{1-e^{-2t}}}Z \,\middle|\, X_t \right]
 \right\|_p dt. \end{align*}
 This has the same form as our score bound, with the $L^p$ norm in place of the $L^2$ norm, no positive part, and $x=0$.
\end{remark}

\begin{remark}

To establish the results in \cref{sec:first_order} we choose $T=0$ and $$f(t)=1-\sqrt{1-e^{-2t}}.$$
Applying \cref{lem:score_bound_main_paper}, we obtain
 \begin{align*}
\widetilde{W}_x(S_n, \mathcal{N}(0,1))
&\le\int_0^\infty \left\| \left( \E \left[ e^{-t}S_n-\frac{e^{-2t}}{\sqrt{1-e^{-2t}}}Z\,\middle|\, X_t \right]
- \frac{e^{-2t}}{\sqrt{1-e^{-2t}}}x \right)_+ \right\|_2 dt.
\end{align*}
Moreover, if $S_n$ admits a Stein kernel $\tau_n$,
 the Stein identity gives
\begin{align*}
\widetilde{W}_x(S_n, \mathcal{N}(0,1))
\le\int_0^\infty\frac{e^{-2t}}{\sqrt{1-e^{-2t}}} \left\| \left( Z(\tau_n-1)
- x \right)_+ \right\|_2 dt
= \left\| \left( Z(\tau_n-1)
- x \right)_+ \right\|_2 ;
\end{align*}
see \cref{thm:first_order_W}. This is further upper-bounded using the assumption that $\tau_n $ has conditionally sub-Gaussian increments.  The corresponding application to second-order Stein kernels
is given in \cref{thm:second_order_W}.

In \cref{sec:bounded_differences} we choose $T>0$ and 
\[
f(t)=
\gamma\frac{\ell(t)}{\ell(T)}
+(1-\gamma)\frac{m(t)}{m(T)},
\] where $\gamma\in[0,1]$ and\[
\ell(t)=1-\sqrt{1-e^{-2t}},
\qquad
m(t)=\sqrt{1-e^{-2t}}-2+\frac{1}{\sqrt{1-e^{-2t}}}.
\]
\cref{lem:score_bound_main_paper} then gives
\begin{align*}
\widetilde W_x(X_T,\mathcal N(0,1))
&\le
\int_T^\infty e^{-t}
\left\|
\left(
\mathbb E\left[
S_n-q_tZ\,\middle|\,X_t
\right]
-\frac{\gamma xq_t}{\ell(T)}
-\frac{(1-\gamma)xq_t^3}{m(T)}
\right)_+
\right\|_2\,dt,
\end{align*}
where $q_t=e^{-t}/\sqrt{1-e^{-2t}}$; see \cref{lem:bd_score_bound}.
This bound is further controlled using the Stein exchangeable-pair method of \cite[Section~4.1]{Chatterjee2005}.
\end{remark}

\section{Discussion and related literature}

In this paper, we proposed computable, sharp strong coupling inequalities and efficient concentration inequalities for a large class of statistics $f_n(X_1,\dots,X_n)$.

A key idea was the introduction of a novel transport divergence that we call the excess Wasserstein divergence. It differs from the traditional Wasserstein-$p$ distance by switching the cost function from the traditional Euclidean distance to the asymmetric shifted function $(y,z)\mapsto (y-z-x)_+$. This was directly inspired by the works of \citet{Bentkus2004,Talagrand1995,Pinelis1998} on almost optimal concentration inequalities. Other recent works have also proposed to modify the Wasserstein-$p$ distance, however, with different motivations. Notably, in the multivariate setting, \citet{fang2026martingale,fang2024sharp} changed the cost function from the Euclidean norm to, respectively, $\|u-v\|_r^p$, for $r\in[1,\infty]$, and a projected cost function. In both works, the motivation comes from high-dimensional Gaussian approximation, for example, to obtain sharper dependence on the dimension.  However, in one dimension, both metrics are equivalent to the usual Wasserstein-$p$ distance. Our divergence instead measures the coupling error when it exceeds a certain threshold, which we have seen leads to tighter bounds (e.g., see \cref{mg}).

To obtain computable upper bounds for the divergence $\widetilde W_x(S_n,\mathcal{N}(0,1))$, we developed a new score bound by interpolating both over $S_n$ and the shift parameter $x$; see \cref{sec:score_bounds}. This score bound plays a role analogous to that of
\cite[Lemma~2]{OttoVillani2000} for the
Wasserstein-$p$ distance.
When a Stein kernel with sub-Gaussian increments exists, we express our bounds in terms of that kernel. This builds on a substantial literature relating Wasserstein-$p$ distances and exponential moment bounds to Stein kernels (\citet{LedouxNourdinPeccati2015,Fathi2021,fang2023p,Chatterjee2012,BhattacharjeeGoldstein2016}). 
However, Stein kernels need not exist, and even when they do, the required sub-Gaussian increment conditions can be difficult to verify in applications. To obtain practically useful bounds, we therefore also develop an exchangeable-pair approach under bounded difference conditions. Our approach builds on \citet{bonis2020stein}, who use exchangeable pairs to bound Wasserstein-$p$ distances for sums of i.i.d. observations. They rely on an infinite Hermite polynomial expansion; we avoid this expansion by rewriting the relevant conditional expectations in terms of the hyperbolic tangent. This representation yields substantially sharper bounds. Our exchangeable-pair construction is the one developed by \citet{Chatterjee2005}.

Using either Stein kernels or exchangeable pairs, we express the score bound from \cref{sec:score_bounds} in terms of shifted moments of the form $\|(Z\sum_i\epsilon_i-x)_+\|_2$, where $Z$ is standard Gaussian and $(\epsilon_i)$ are bounded or sub-Gaussian increments. To bound these moments sharply in $x$ without knowing the increment distributions, we identify extremal distributions under boundedness or moment constraints. Similar extremal comparisons underlie Bentkus's inequality \cite{Bentkus2004}.

 Using Markov's inequality, we obtain strong coupling inequalities in \cref{sec:bounded_differences,sec:first_order} on the order of  $\mathbb{P}(\sqrt{n}(S_n-G)\ge t) \le Ke^{-ct}/\sqrt{t}$ where $c,K$ are explicit constants. We hence obtain a subexponential decay on the coupling error. Under suitable moment and nonlattice regularity conditions, when $S_n=n^{-1/2}\sum_{i=1}^n X_i$ is a normalized sum of i.i.d.\ standardized random variables, the Cornish--Fisher expansion 
 gives, under the quantile coupling (\citet{ChernozhukovFernandezValGalichon2010}),
\[
\sqrt{n}(S_n-G)
\xrightarrow{d}
\frac{\mathbb{E}(X_1^3)}{6}(G^2-1).
\]
Thus, when $\mathbb{E}(X_1^3)\ne0$, subexponential tail decay is optimal. It is, however, unclear whether our derived constants $c,K$ are tight. Notably, when the random variables $(X_i)$ admit a bounded Stein kernel, our exponent $c$ is $\frac{2}{3}$ times smaller than predicted by asymptotic theory. We leave it to future work to close this gap. It is also interesting to note that we obtain subexponential bounds far beyond the linear setting in which Cornish--Fisher expansions were developed.  When $\mathbb{E}(X_1^3)=0$, a second-order expansion gives $S_n-G=O_p(n^{-1})$ under suitable regularity conditions. In this setting, our second-order bounds are suboptimal by a factor of $\log n$. Whether Stein's method can recover the correct asymptotic rate under our assumptions remains an open question.

Strong coupling inequalities are some of the most important results in probability theory, notably at the heart of the famous  
Koml\'os--Major--Tusn\'ady (KMT)
 inequality.
 It is the key ingredient in Theorem 1 of \citet{KMT1975}. A long series of works has strengthened and extended it, notably to dependent and multivariate settings (\citet{sakhanenko1989accuracy,zaitsev2003estimates,berkes2014komlos,mies2023sequential,brown2008robust}).  We refer the reader to \citet{MasonZhou2012} for a survey. However, the literature has mostly focused on specific limited cases such as linear statistics, U-statistics, or some order statistics. In this paper we consider a general class of statistics and establish strong coupling inequalities under general conditions such as bounded differences. Moreover, many of these inequalities involve unspecified constants. Recently, \citet{waudby2025nonasymptotic} established nonasymptotic KMT inequalities and characterized classes of distributions over which the $O(\log n)$ approximation holds uniformly. However, the constants remain implicit.
 To obtain explicit constants, the literature has exploited Stein's methods (\citet{Chatterjee2012,BhattacharjeeGoldstein2016,ye2025computable}). However, the obtained bounds are generally prohibitively large or hold only in limited settings. Indeed, \citet{Chatterjee2012} requires a bounded Stein coefficient, which need not exist. Moreover, even if it does exist, as discussed in \cref{sec:first_order}, the obtained bounds are loose.  \citet{BhattacharjeeGoldstein2016} remove the requirement that the original random variables admit Stein kernels but require $\mathbb{E}(X_1^3)=0$ while retaining the $n^{-1/2}$ coupling scale, even in settings where faster convergence is possible.  Finally, \citet{ye2025computable, AusternMackey2022} obtain computable strong coupling and KMT inequalities for partial sums of bounded i.i.d.\ random variables. Those, however, use the Wasserstein-$p$ distance in its derivation and are hence significantly looser than the bounds proposed in this work. 

While strong coupling inequalities follow from a direct application of Markov's inequality, our argument for obtaining efficient concentration inequalities differs substantially from previous methods. Indeed, \cite{AusternMackey2022,wang2026steady,wang2026tail,fang2023p} combine a strong coupling inequality with a union bound. However, even when the strong coupling inequality is tight, the union bound introduces a loss and yields weaker bounds than ours. We instead use the quantile representation of $\widetilde W_x(S_n,\mathcal{N}(0,1))$. Other works have used other arguments. The first work to establish efficient concentration inequalities was \citet{romano2000finite}, using a Berry--Esseen argument. \citet{AusternMackey2024} instead bound the Hellinger distance between $S_n$ and a Gaussian, which gives efficient concentration inequalities for U-statistics. More recently, other approaches, such as betting inequalities, have been proposed to obtain efficient concentration inequalities (\citet{MartinezTaboadaRamdas2026,ming2026gaffke}). We note that some of these works allow for dependence, notably, \citet{liu2023wasserstein,wang2026tail,MartinezTaboadaRamdas2026}. However, all of these works focus on the linear setting.

This paper focuses on asymptotically normal statistics. An interesting direction is to extend our approach to non-normal limits, particularly weighted sums of chi-squared variables, which arise in degenerate U-statistics. The main challenge is to bound $\widetilde W_x(S_n,\nu)$ for non-Gaussian $\nu$. We leave this to future work.

\section*{Acknowledgements}
The authors were supported by NSF CAREER 2441652. MA was also supported by the Sloan Fellowship.

\section*{Statement on AI use}
The authors used generative AI tools (ChatGPT and Claude) to assist with
revising the manuscript, locating
relevant literature, checking mathematical arguments
and suggesting corrections, technical lemmas, and developing and debugging
the code for the numerical comparisons and figures.

\bibliographystyle{spr-ims-nameyear}
\bibliography{references}

\newpage
\begin{appendix}

\section{The quantile coupling and the excess Wasserstein divergence}
\label{app:tail_reduction}

\begin{lemma}\label{lem:tail_reduction}
Let $S_n\in L^2$, and let $G$ be the Gaussian variable in
its quantile coupling. Then, for every $x\in \mathbb R$,
\[
\widetilde W_x(S_n,\mathcal N(0,1))^2
=\E(S_n-G-x)_+^2.
\]
In particular, for every $a>0$,
\begin{equation}\label{eq:tail_reduction}
\mathbb P(S_n-G\ge a)
\le\inf_{0\le x<a}
\frac{\widetilde W_x(S_n,\mathcal N(0,1))^2}{(a-x)^2}.
\end{equation}
Moreover, for every $p\ge1$ such that $S_n\in L^p$,
\[
W_p(S_n,\mathcal N(0,1))^p=\E|S_n-G|^p.
\]
\end{lemma}

\begin{proof}
Put
\[
V:=F_n(S_n-)+U\bigl(F_n(S_n)-F_n(S_n-)\bigr).
\]
By the distributional transform \cite{Ruschendorf2009},
\[
V\sim\mathrm{Unif}(0,1),
\qquad
S_n=F_n^{-1}(V)\quad\text{a.s.}
\]
Since \(G=\Phi^{-1}(V)\), we have that \((S_n,G)\) is the comonotone coupling of the distribution of \(S_n\)
and the standard Gaussian distribution.

Fix \(x\in \mathbb R\). The function
\[
u\longmapsto (u-x)_+^2
\]
is convex. A standard one-dimensional rearrangement result for convex
functions of the difference \cite{CambanisSimonsStout1976} therefore shows
that the comonotone coupling minimizes $\E(S'-Z'-x)_+^2$
over all couplings \((S',Z')\) such that
\(S'\overset d=S_n\) and \(Z'\sim\mathcal N(0,1)\). Hence
\[
\E(S_n-G-x)_+^2
=
\inf_{\substack{S'\overset d=S_n\\ Z'\sim\mathcal N(0,1)}}
\E(S'-Z'-x)_+^2.
\]
Taking square roots and recalling the definition of
\(\widetilde W_x\) gives
\[
\|(S_n-G-x)_+\|_2
=
\widetilde W_x(S_n,\mathcal N(0,1)).
\]
The same rearrangement result, applied to the convex
function $u\mapsto|u|^p$, gives the Wasserstein-$p$ identity.

Now let \(a>0\) and \(0\le x<a\). On the event
\(\{S_n-G\ge a\}\),
\[
(S_n-G-x)_+\ge a-x.
\]
Therefore, by Markov's inequality and the preceding identity,
\begin{align*}
\mathbb P(S_n-G\ge a)
&\le
\mathbb P\bigl((S_n-G-x)_+^2\ge(a-x)^2\bigr)\\
&\le
\frac{\E(S_n-G-x)_+^2}{(a-x)^2}\\
&=
\frac{\widetilde W_x(S_n,\mathcal N(0,1))^2}{(a-x)^2}.
\end{align*}
Taking the infimum over \(0\le x<a\) proves
\cref{eq:tail_reduction}.
\end{proof}

\begin{lemma}\label{qt_representation}
Let $X\in L^2$ have a continuous distribution, and write
\[
\overline F_X^{-1}(u)
:=
\sup\{t\in\mathbb R:\mathbb P(X\ge t)\ge u\},
\qquad u\in(0,1).
\]

Then
\[
\widetilde W_x(X,\mathcal N(0,1))^2
=
\int_0^1
\left(
\overline F_X^{-1}(u)-\Phi^{-1}(1-u)-x
\right)_+^2\,du.
\]

\end{lemma}

\begin{proof}
Let $U\sim\operatorname{Unif}(0,1)$. The pair
$(\overline F_X^{-1}(U),\Phi^{-1}(1-U))$ is the
quantile coupling of $X$ with the standard Gaussian.
Thus \cref{lem:tail_reduction} gives
\[
\widetilde W_x(X,\mathcal N(0,1))^2
=
\E\bigl(\overline F_X^{-1}(U)-\Phi^{-1}(1-U)-x\bigr)_+^2,
\]
which is the stated integral.
\end{proof}

\section{The Ornstein--Uhlenbeck interpolation}\label{app:OU}

We keep the notation of \cref{sec:score_bounds} and 
\cref{lem:score_bound_main_paper}.

\begin{lemma}\label{lem:score_absolute_continuity}
Under the assumptions of \cref{lem:score_bound_main_paper},
the function
\[
g(t)=\widetilde W_{xf(t)}(X_t,\mathcal N(0,1))
\]
is absolutely continuous on $[T,b]$ for every $b>T$,
and $\int_T^\infty|g'(t)|\,dt<\infty$.
\end{lemma}

\begin{proof}
For $0<a\le t$, let $\phi_{a,t}=F_t^{-1}\circ F_a$.
The Ornstein--Uhlenbeck equation gives
$\partial_tF_t=-\rho_t\xi_t$.
Differentiating $F_t(\phi_{a,t}(y))=F_a(y)$ gives
$\partial_t\phi_{a,t}(y)=\xi_t(\phi_{a,t}(y))$.

Fix $T<a<b$. Choose $(X_a,Z')$ such that
$Z'\sim\mathcal N(0,1)$ and
$\|(X_a-Z'-xf(a))_+\|_2=g(a)$.
Since $\phi_{a,b}(X_a)\overset d=X_b$,
\begin{align*}
g(b)
&\le
\|(\phi_{a,b}(X_a)-Z'-xf(b))_+\|_2\\
&\le g(a)+\|\phi_{a,b}(X_a)-X_a\|_2
+x|f(b)-f(a)|.
\end{align*}
Likewise, choosing $(X_b,Z'')$ such that
$\|(X_b-Z''-xf(b))_+\|_2=g(b)$ gives
\begin{align*}
g(a)
&\le
\|(\phi_{a,b}^{-1}(X_b)-Z''-xf(a))_+\|_2\\
&\le g(b)+\|\phi_{a,b}^{-1}(X_b)-X_b\|_2
+x|f(b)-f(a)|.
\end{align*}
Here
\[\|\phi_{a,b}^{-1}(X_b)-X_b\|_2
=\|X_a-\phi_{a,b}(X_a)\|_2.\]
Consequently, the flow equation and Minkowski's inequality yield
\begin{align*}
|g(b)-g(a)|
&\le
\left\|\int_a^b\xi_t(\phi_{a,t}(X_a))\,dt\right\|_2
+x|f(b)-f(a)|\\
&\le
\int_a^b\|\xi_t(X_t)\|_2\,dt
+x\int_a^b|f'(t)|\,dt.
\end{align*}

By \cref{eq:score_velocity_identity},
\[
\|\xi_t(X_t)\|_2
\le e^{-t}\|S_n\|_2
+\frac{e^{-2t}}{\sqrt{1-e^{-2t}}},
\]
which is integrable on $(0,\infty)$.
Since $\int_T^\infty|f'(t)|\,dt=1$, the preceding
estimate proves local absolute continuity on $(T,\infty)$
and $\int_T^\infty|g'(t)|\,dt<\infty$.

It remains to check continuity at $T$.
Keep $(X_T,X_a)$ as defined by the interpolation.
Given a coupling $(X_T,Z')$ attaining $g(T)$,
sample $Z'$ conditionally on $X_T$, independently of $X_a$
given $X_T$. Then
\[
g(a)\le\|(X_a-Z'-xf(a))_+\|_2
\le g(T)+\|X_a-X_T\|_2+x|f(a)-f(T)|.
\]
Similarly, from a coupling $(X_a,Z'')$ attaining $g(a)$,
sample $Z''$ conditionally on $X_a$, independently of $X_T$
given $X_a$. This gives
\[
g(T)\le\|(X_T-Z''-xf(T))_+\|_2
\le g(a)+\|X_a-X_T\|_2+x|f(a)-f(T)|.
\]
Thus $g(a)\to g(T)$ as $a\downarrow T$, because
$X_a\to X_T$ in $L^2$ and $f(a)\to f(T)$.
Letting $a\downarrow T$ in the integral estimate above
proves absolute continuity on $[T,b]$.
\end{proof}

\begin{lemma}\label{lem:score_identities}
If $S_n$ has the Stein kernel $\tau_n$ and $Z$ is independent of $(S_n,\tau_n)$, then, for every $t>0$,
\begin{equation}\label{eq:first_score_identity}
\E\left[e^{-t}S_n-\frac{e^{-2t}}{\sqrt{1-e^{-2t}}}Z\,\middle|\,X_t\right]
=\frac{e^{-2t}}{\sqrt{1-e^{-2t}}}
\E\left[Z(\tau_n-1)\,\middle|\,X_t\right].
\end{equation}
If $S_n$ has the second-order Stein kernel $\Theta_n$ and $Z$ is independent of $(S_n,\Theta_n)$, then, for every $t>0$,
\begin{equation}\label{eq:second_score_identity}
\E\left[e^{-t}S_n-\frac{e^{-2t}}{\sqrt{1-e^{-2t}}}Z\,\middle|\,X_t\right]
=\frac{e^{-3t}}{1-e^{-2t}}
\E\left[(Z^2-1)\Theta_n\,\middle|\,X_t\right].
\end{equation}
\end{lemma}

\begin{proof}
Let $h$ be smooth and bounded, with bounded derivatives. For the first
identity, the Stein identity and
Gaussian integration by parts give
\begin{align*}
\E[S_nh(X_t)]
&=e^{-t}\E[\tau_nh'(X_t)],\\
\E[Zh(X_t)]
&=\sqrt{1-e^{-2t}}\E[h'(X_t)],\\
\E[Z(\tau_n-1)h(X_t)]
&=\sqrt{1-e^{-2t}}\E[(\tau_n-1)h'(X_t)].
\end{align*}
Combining these three equalities gives
\begin{align*}
&\E\left[
\left(e^{-t}S_n-\frac{e^{-2t}}{\sqrt{1-e^{-2t}}}Z\right)h(X_t)
\right]\\
&\qquad=\frac{e^{-2t}}{\sqrt{1-e^{-2t}}}
\E[Z(\tau_n-1)h(X_t)].
\end{align*}
Since this holds for every $h$, \cref{eq:first_score_identity} follows.

For the second identity, apply the second-order Stein identity to the
function $s\mapsto h(e^{-t} s+\sqrt{1-e^{-2t}} Z)$, and then integrate twice
by parts in $Z$:
\begin{align*}
e^{-2t}\E[\Theta_nh''(X_t)]
&=\E[S_nh(X_t)]-e^{-t}\E[h'(X_t)],\\
\E[(Z^2-1)\Theta_nh(X_t)]
&=(1-e^{-2t})\E[\Theta_nh''(X_t)].
\end{align*}
Combining the last two displays with the second equality in the first display
of this proof gives \cref{eq:second_score_identity}.
\end{proof}

\begin{corollary}\label{lem:second_order_score_bound}
Assume that $S_n$ admits a second-order Stein kernel $\Theta_n$. Then, for
every $T>0$, every $x\ge0$ and every $\alpha\in[0,1]$,
\begin{align*}
\widetilde W_x(S_n,\mathcal N(0,1))
&\le
\widetilde W_{\alpha x}(S_n,X_T)\\
&\quad+
\int_T^\infty
\frac{e^{-3t}}{1-e^{-2t}}
\Bigl\|
\Bigl(
\E\bigl[(Z^2-1)\Theta_n\bigm|X_t\bigr]\\
&\qquad\qquad-
\frac{(1-\alpha)x}{\arctanh(e^{-T})-e^{-T}}
\Bigr)_+
\Bigr\|_2
\,dt .
\end{align*}
\end{corollary}

\begin{proof}
For any couplings of $(S_n,X_T)$ and of $(X_T,G')$ with
$G'\sim\mathcal N(0,1)$,
\[
\left(S_n-G'-x\right)_+
\le
\left(S_n-X_T-\alpha x\right)_+
+
\left(X_T-G'-(1-\alpha)x\right)_+ ,
\]
so Minkowski's inequality followed by an infimum over the two couplings gives
\begin{equation}\label{eq:shifted_triangle}
\widetilde W_x(S_n,\mathcal N(0,1))
\le
\widetilde W_{\alpha x}(S_n,X_T)
+
\widetilde W_{(1-\alpha)x}(X_T,\mathcal N(0,1)).
\end{equation}
It remains to bound the second term. Put
\[
f(t):=\int_t^\infty\frac{e^{-3s}}{1-e^{-2s}}\,ds=\arctanh(e^{-t})-e^{-t},
\]
so that $f$ is decreasing and $f(t)\to0$ as $t\to\infty$. By \cref{lem:score_bound_main_paper}, applied
with $(1-\alpha)x$ in place of $x$ and $f/f(T)$ in place of $f$, and by
\cref{eq:second_score_identity},
\[
\widetilde W_{(1-\alpha)x}(X_T,\mathcal N(0,1))
\le
\int_T^\infty
\frac{e^{-3t}}{1-e^{-2t}}
\left\|
\left(
\E\left[(Z^2-1)\Theta_n\,\middle|\,X_t\right]-\frac{(1-\alpha)x}{f(T)}
\right)_+
\right\|_2 dt .
\]
Substituting this bound into \cref{eq:shifted_triangle} proves the corollary.

\end{proof}

\section{Proofs for first-order Stein kernels}
\label{app:first_order}
\begin{corollary}\label{thm:first_order_W}
Suppose that $S_n$ admits a Stein kernel
$\tau_n\in L^2$, and let
$Z\sim\mathcal N(0,1)$ be independent of $\mathcal F_n$, with $(\mathcal F_i)$ as in \cref{sec:first_order}.
Then, for every $x\ge0$,
\begin{equation}\label{eq:first_order_W}
\widetilde W_x(S_n,\mathcal N(0,1))
\le
\bigl\|\bigl(Z(\tau_n-1)-x\bigr)_+\bigr\|_2.
\end{equation}
\end{corollary}
\begin{proof}
By \cref{lem:score_bound_main_paper} with $T=0$ and $f(t)=1-\sqrt{1-e^{-2t}}$,
\[
\widetilde{W}_x(S_n, \mathcal{N}(0,1))
\le\int_0^\infty \left\| \left( \E \left[ e^{-t}S_n
- \frac{e^{-2t}}{\sqrt{1-e^{-2t}}}Z \,\middle|\, X_t \right]
- \frac{e^{-2t}}{\sqrt{1-e^{-2t}}}x \right)_+ \right\|_2 dt .
\]
Then notice that for all $t>0$ we have
\begin{align*}
&\left\|\left(\E\left[e^{-t}S_n-\frac{e^{-2t}}{\sqrt{1-e^{-2t}}}Z\,\middle|\,X_t\right]
-\frac{e^{-2t}}{\sqrt{1-e^{-2t}}}x\right)_+\right\|_2\\
&\qquad=\frac{e^{-2t}}{\sqrt{1-e^{-2t}}}
\left\|\left(\E\left[Z(\tau_n-1)\,\middle|\,X_t\right]-x\right)_+\right\|_2
\le \frac{e^{-2t}}{\sqrt{1-e^{-2t}}}\left\|\left(Z(\tau_n-1)-x\right)_+\right\|_2,
\end{align*}
where the equality is \cref{eq:first_score_identity} and the inequality is
conditional Jensen. Since
\[
\int_0^\infty\frac{e^{-2t}}{\sqrt{1-e^{-2t}}}\,dt=1,
\]
this proves \cref{eq:first_order_W}.
\end{proof}

\begin{lemma}\label{lem:comparison}
Let $(\zeta_i,\mathcal H_i)_{i=1}^n$ be a martingale-difference
sequence such that, for deterministic $0<v_i\le c_i$,
\[
|\zeta_i|\le c_i,
\qquad
\E(\zeta_i^2\mid\mathcal H_{i-1})\le v_i^2
\qquad\text{a.s.}
\]
Let $A$ be a real random variable independent of $\mathcal H_n$, and let
$(\varepsilon_i)_{i=1}^n$ be independent random variables, independent of
$\mathcal H_n$ and of $A$, with
\[
\varepsilon_i=
\begin{cases}
1,
&\displaystyle\text{with probability }\frac{v_i^2}{c_i^2+v_i^2},\\[3mm]
-\displaystyle\frac{v_i^2}{c_i^2},
&\displaystyle\text{with probability }\frac{c_i^2}{c_i^2+v_i^2}.
\end{cases}
\]
Then, for every $x\in\mathbb R$,
\[
\E\left(
A\sum_{i=1}^n\zeta_i-x
\right)_+^2
\le
\E\left(
|A|\sum_{i=1}^nc_i\varepsilon_i-x
\right)_+^2.
\]
If $v_i=c_i$, the second assumption follows from the first and the
$\varepsilon_i$ are Rademacher variables.
\end{lemma}

\begin{proof}
The variable $c_i\varepsilon_i$ has mean zero and variance $v_i^2$, and it takes
the value $c_i$ with positive probability. It is therefore the two-point
variable of \cite[(2.2)]{Bentkus2004} with $b_i=c_i$ and $\sigma_i=v_i$. The
differences of the martingale $\sum_{i\le k}\zeta_i$ satisfy $\zeta_i\le c_i$ and
$\E(\zeta_i^2\mid\mathcal H_{i-1})\le v_i^2$, so
\cite[Lemma~4.4(ii)]{Bentkus2004} gives, for every $a\in\mathbb R$,
\[
\E\left(
\sum_{i=1}^n\zeta_i-a
\right)_+^2
\le
\E\left(
\sum_{i=1}^nc_i\varepsilon_i-a
\right)_+^2.
\]
Since $|\zeta_i|\le c_i$, the sequence $(-\zeta_i)_{i=1}^n$ satisfies the same
two assumptions, so the same inequality holds with every $\zeta_i$ replaced by
$-\zeta_i$.

Since $A$ is independent of $\mathcal H_n$, conditionally on $A$ the
$\zeta_i$ still form a martingale-difference sequence satisfying both
assumptions. If $A>0$, apply the preceding comparison conditionally
on $A$ to $(\zeta_i)_{i=1}^n$ with threshold $a=x/A$. If $A<0$, apply it
to $(-\zeta_i)_{i=1}^n$ with threshold $a=x/|A|$. If $A=0$, the two sides
are equal. This proves the lemma.
\end{proof}

\begin{lemma}\label{lem:gaussian_convex_order}
Let $0<v_i\le R_i$ for $i=1,\dots,n$, let $p_i$ and $L_i$ be as in
\cref{thm:first_order_tail}(B), and let $\varepsilon_1,\dots,\varepsilon_n$ be
as in \cref{lem:comparison} with $c_i=R_i$. Then, for every convex
$f:\mathbb R\to\mathbb R$ and $Z'\sim\mathcal N(0,1)$,
\[
\E f\Bigl(\sum_{i=1}^nR_i\varepsilon_i\Bigr)
\le
\E f\Bigl(\Bigl(\sum_{i=1}^nL_i^2\Bigr)^{1/2}Z'\Bigr).
\]
\end{lemma}

\begin{proof}
Fix $i$. The variable $R_i\varepsilon_i$ takes the value $R_i$ with probability
$p_i$ and the value $-v_i^2/R_i$ otherwise, and it has mean zero. The function
\[
a\longmapsto\E(L_iZ'-a)_+
=L_i\varphi\Bigl(\frac a{L_i}\Bigr)-a\,\bPhi\Bigl(\frac a{L_i}\Bigr)
\]
is convex, with derivative $-\bPhi(a/L_i)$. At the point
$L_i\Phi^{-1}(1-p_i)$ its derivative is $-p_i$ and, by the definition of $L_i$,
its value equals that of $a\mapsto p_i(R_i-a)$. This line is therefore a
tangent, and by convexity
\[
\E(L_iZ'-a)_+\ge p_i(R_i-a),
\qquad a\in\mathbb R .
\]
For $-v_i^2/R_i\le a\le R_i$ the right-hand side equals
$\E(R_i\varepsilon_i-a)_+$. For $a>R_i$ we have $\E(R_i\varepsilon_i-a)_+=0$,
and for $a<-v_i^2/R_i$ we have
\[
\E(R_i\varepsilon_i-a)_+=-a=\E(L_iZ'-a)\le\E(L_iZ'-a)_+ .
\]
Therefore
\[
\E(R_i\varepsilon_i-a)_+\le\E(L_iZ'-a)_+,
\qquad a\in\mathbb R .
\]
Since both variables have mean zero, this means that $R_i\varepsilon_i$ is
smaller than $L_iZ'$ in the convex order, and the convex order is preserved
under sums of independent variables \cite[Section~3.A]{ShakedShanthikumar2007}.
Applying this to $R_1\varepsilon_1,\dots,R_n\varepsilon_n$ and independent
copies of $L_1Z',\dots,L_nZ'$, whose sum has the law of
$(\sum_iL_i^2)^{1/2}Z'$, proves the lemma.
\end{proof}

\begin{lemma}\label{lem:first_proxy}
Let $a_1,\dots,a_n$ be real numbers with $\sum_ia_i^2=1$, and let
$B=\sum_ia_i\delta_i$, where $\delta_1,\dots,\delta_n$ are independent
Rademacher variables, independent of $Z$. Then, for every $\tilde x>1$,
\begin{equation}\label{eq:first_proxy_bound}
\bigl\|(|Z|B-\tilde x)_+\bigr\|_2^2
\le
\frac{8e}{9\sqrt{2\pi}\sqrt{\tilde x-1}}e^{-\tilde x}.
\end{equation}
{The same bound holds when $B$ is a standard Gaussian variable independent of
$Z$.}
\end{lemma}

\begin{proof}
Fix $0\leq s<\tilde x$. Since
\[
\sup_{u\geq 0}\frac{u^2}{(u+\tilde x-s)^3}
=\frac{4}{27(\tilde x-s)},
\]
we have
\[
(|Z|B-\tilde x)_+^2
\leq
\frac{4}{27(\tilde x-s)}(|Z|B-s)_+^3.
\]
Conditionally on $Z=z$, the random variable $|z|B$ is symmetric. Hence
\[
\E(|z|B-s)_+^3
=
\frac12\E(|zB|-s)_+^3.
\]
The function
\[
x\longmapsto (|zx|-s)_+^3
\]
is even and has a convex second derivative. Therefore, by the
Rademacher--Gaussian comparison inequality \cite[Theorem~2.3]{Pinelis1994}{,
which extends \cite{Eaton1970},}
for an independent $Z'\sim\mathcal N(0,1)$,
\[
\E(|zB|-s)_+^3
\le
\E(|zZ'|-s)_+^3.
\]
{If $B$ is standard Gaussian, this holds with equality.} Since $|z|Z'$ is
symmetric,
\[
\frac12\E(|zZ'|-s)_+^3
=
\E(|z|Z'-s)_+^3.
\]
Consequently,
\[
\E(|z|B-s)_+^3
\le
\E(|z|Z'-s)_+^3.
\]
Integrating over $Z$, we obtain
\[
\E(|Z|B-\tilde x)_+^2
\le
\frac{4}{27(\tilde x-s)}
\E(|Z|Z'-s)_+^3.
\]
Since $|Z|Z'\overset{d}=ZZ'$, this becomes
\[
\E(|Z|B-\tilde x)_+^2
\le
\frac{4}{27(\tilde x-s)}
\E(ZZ'-s)_+^3.
\]

The product $ZZ'$ has density $\pi^{-1}K_0(|x|)$ \cite{Craig1936}, where
$K_0(x)=\int_0^\infty e^{-x\cosh u}\,du$ \cite[(10.32.9)]{NISTHandbook2010}. Since
$\cosh u\ge1+u^2/2$,
\[
K_0(x)\le e^{-x}\int_0^\infty e^{-xu^2/2}\,du=\sqrt{\frac\pi{2x}}\,e^{-x},
\qquad x>0,
\]
and therefore
\[
\E(ZZ'-s)_+^3
=\frac1\pi\int_s^\infty(x-s)^3K_0(x)\,dx
\le\frac1{\sqrt{2\pi s}}\int_s^\infty(x-s)^3e^{-x}\,dx
=\frac{6}{\sqrt{2\pi s}}e^{-s}.
\]
Consequently,
\[
\E(|Z|B-\tilde x)_+^2
\leq
\inf_{0<s<\tilde x}
\frac{8}{9\sqrt{2\pi}}
\frac{e^{-s}}{(\tilde x-s)\sqrt{s}},
\]
and taking $s=\tilde x-1$ gives \cref{eq:first_proxy_bound}.
\end{proof}

\begin{proof}[Proof of \cref{thm:first_order_tail}(B)]
Let $(\delta_i)_{i=1}^n$ be independent Rademacher variables, independent of
$\mathcal F_n$ and of $Z$, and define
$$
\beta_n:=\frac{1}{n}\sqrt{\sum_{i=1}^nR_i^2},
\qquad
B_n:=
\frac{\sum_{i=1}^nR_i\delta_i}
{\sqrt{\sum_{i=1}^nR_i^2}}.
$$
Then $B_n$ is symmetric and $\E(B_n^2)=1$, and the claim reads
\[
\mathbb P(S_n-G\ge\beta_nt)\le\frac{e^4}{16}\,\frac{e^{-t}}{\sqrt t},
\qquad t>0.
\]
Since $\tau_n-1=\sum_iD_i$ and $|D_i|\le R_i/n$, \cref{eq:first_order_W}
and \cref{lem:comparison}, applied with $A=Z$, $\zeta_i=D_i$,
$\mathcal H_i=\cF_i$ and $c_i=v_i=R_i/n$, give
\begin{align*}
    & \widetilde W_x(S_n,\mathcal N(0,1))^2
\le
\left\|
\left(
\frac{|Z|}{n}\sum_{i=1}^nR_i\delta_i-x
\right)_+
\right\|_2^2\\
\implies & \widetilde W_{\beta_n \tilde{x}}(S_n,\mathcal N(0,1))^2
\le
\beta_n^2\E(ZB_n-\tilde{x})_+^2, \qquad \tilde{x}\geq 0,
\end{align*}
since $B_n$ is symmetric, $|Z|B_n\overset d=ZB_n$.
Consequently, by \cref{lem:tail_reduction},
\begin{align}
\mathbb P(S_n-G\ge\beta_n t)
\le
\inf_{0\le y<t}
\frac{\E(ZB_n-y)_+^2}{(t-y)^2}.
\label{eq:first_order_tail_reduction}
\end{align}

Since $|Z|B_n$ is symmetric and has second moment one,
$$
\E(|Z|B_n)_+^2
=
\frac12.
$$
Taking $y=0$ in \cref{eq:first_order_tail_reduction} gives
$$
\mathbb P(S_n-G\ge\beta_n t)
\le
\min\left\{1,\frac{1}{2t^2}\right\}.
$$

For $0<t\le4$,
$$
\min\left\{1,\frac{1}{2t^2}\right\}
\le
\frac{e^4}{16}\frac{e^{-t}}{\sqrt t}.
$$
Indeed, the right-hand side is decreasing in $t$, and at $t=1$ it equals
$$
\frac{e^3}{16}>1,
$$
because $e>27/10$ and $(27/10)^3>16$. This gives the bound for $0<t<1$. For
$1\le t\le4$, the left-hand side is $1/(2t^2)$, and
$$
\frac{d}{dt}\log\frac{e^t}{2t^{3/2}}=1-\frac{3}{2t},
$$
so $e^t/(2t^{3/2})$ attains its maximum over $[1,4]$ at one of the endpoints.
Since $e^3>16$,
$$
\frac{e}{2}<\frac{e^4}{16}=\frac{e^4}{2\cdot4^{3/2}},
$$
so the maximum is $e^4/16$, and the required bound holds on $[1,4]$.

For $t\ge4$, take
$$
y=t-\frac32.
$$
Then $y>1$ and $t-y=3/2$. Therefore, by \cref{eq:first_proxy_bound} with
$B=B_n$,
\begin{align*}
\mathbb P(S_n-G\ge\beta_n t)
&\le
\frac49
\E\left(|Z|B_n-t+\frac32\right)_+^2\\
&\le
\frac{32e^{5/2}}{81\sqrt{2\pi}}
\frac{e^{-t}}{\sqrt{t-\frac52}}\\
&\le
\frac{e^4}{16}\frac{e^{-t}}{\sqrt t}.
\end{align*}
For the last inequality, note that, for $t\ge4$,
$$
\sqrt{\frac{t}{t-\frac52}}
\le
\sqrt{\frac83},
$$
and
$$
\frac{32e^{5/2}}{81\sqrt{2\pi}}
\sqrt{\frac83}
=
\frac{64e^{5/2}}{81\sqrt{3\pi}}
<
\frac{e^4}{16}.
$$
The ranges $(0,4]$ and $[4,\infty)$ cover every $t>0$.

Suppose now that, in addition, $\E(D_i^2\mid\cF_{i-1})\le v_i^2/n^2$ a.s., and
define $\beta_n$ as above with $L_i$ in place of $R_i$. Let
$\varepsilon_1,\dots,\varepsilon_n$ be as in \cref{lem:comparison} with
$c_i=R_i$, and let $Z'\sim\mathcal N(0,1)$, both independent of
$\mathcal F_n$ and of $Z$. By \cref{eq:first_order_W} and
\cref{lem:comparison}, applied with $A=Z$, $\zeta_i=D_i$, $\mathcal H_i=\cF_i$,
$c_i=R_i/n$ and $v_i/n$ in place of $v_i$ (the $\varepsilon_i$ depend only on
$v_i/c_i$), and then by \cref{lem:gaussian_convex_order}, applied conditionally
on $Z$ to the convex function $y\mapsto(|Z|y/n-x)_+^2$,
\[
\widetilde W_x(S_n,\mathcal N(0,1))^2
\le
\E\Bigl(\frac{|Z|}n\sum_{i=1}^nR_i\varepsilon_i-x\Bigr)_+^2
\le
\E\bigl(\beta_n|Z|Z'-x\bigr)_+^2 .
\]
Since $|Z|Z'\overset d=ZZ'$, the bound on
$\widetilde W_{\beta_n\tilde x}(S_n,\mathcal N(0,1))$ at the start of this proof
holds with $B_n$ replaced by $Z'$. Since
$|Z|Z'$ is symmetric with second moment one, and \cref{eq:first_proxy_bound}
holds with $B=Z'$ by \cref{lem:first_proxy}, the rest of the proof applies
verbatim.
 
\end{proof}

\begin{lemma}\label{lem:first_order_sg}
Suppose that
\[
\E\exp(\lambda(\tau_n-1))\le\exp\left(\frac{\lambda^2\sigma^2}{2n}\right),
\qquad\lambda\in\mathbb R,
\]
and let
\[
U_1:=\frac{\sqrt n\,Z(\tau_n-1)}{\sigma}.
\]
Then
\[
\mathbb P(U_1>u)\le\sqrt{\frac{2e}{\pi u}}\,e^{-u},\quad u\ge1,
\qquad\text{and}\qquad
\E(U_1-y)_+^2\le2\sqrt{\frac{2e}{\pi y}}\,e^{-y},\quad y\ge1 .
\]
\end{lemma}

\begin{proof}
Let $\xi:=\sqrt n(\tau_n-1)/\sigma$, so that $U_1=Z\xi$, where $Z$ is
independent of $\xi$ and
\[
\E e^{\lambda\xi}\le e^{\lambda^2/2},
\qquad\lambda\in\mathbb R .
\]
Conditionally on $\xi\ne0$, the variable $U_1$ is centered Gaussian with variance
$\xi^2$, so the Mills ratio bound $\bPhi(x)\le\varphi(x)/x$ gives
\[
\mathbb P(U_1>u)
=\E\Bigl[\bPhi\Bigl(\frac u{|\xi|}\Bigr)\mathbf 1_{\{\xi\ne0\}}\Bigr]
\le\frac1{u\sqrt{2\pi}}\,
\E\Bigl[|\xi|\exp\Bigl(-\frac{u^2}{2\xi^2}\Bigr)\mathbf 1_{\{\xi\ne0\}}\Bigr].
\]
Let $u\ge1$, let $a>0$ and put $r:=a/\sqrt u$. Since
$r+\frac1{2r^2}\ge\frac32$ and $re^{-r}\le e^{-1}$,
\[
r\exp\Bigl(-u\Bigl(r+\frac1{2r^2}-\frac32\Bigr)\Bigr)
\le r\exp\Bigl(-r-\frac1{2r^2}+\frac32\Bigr)
\le e^{3/2}re^{-r}\le\sqrt e,
\]
that is,
\[
a\exp\Bigl(-\frac{u^2}{2a^2}\Bigr)
\le\sqrt{eu}\,\exp\Bigl(\sqrt u\,a-\frac{3u}2\Bigr).
\]
We apply this with $a=|\xi|$. Since
\[
\E e^{\sqrt u|\xi|}\le\E e^{\sqrt u\,\xi}+\E e^{-\sqrt u\,\xi}\le2e^{u/2},
\]
we obtain
\[
\mathbb P(U_1>u)
\le\frac{\sqrt{eu}}{u\sqrt{2\pi}}\,e^{-3u/2}\cdot2e^{u/2}
=\sqrt{\frac{2e}{\pi u}}\,e^{-u}.
\]
Finally, for $y\ge1$, the layer-cake identity gives
\[
\E(U_1-y)_+^2=2\int_y^\infty(u-y)\,\mathbb P(U_1>u)\,du
\le2\sqrt{\frac{2e}{\pi y}}\int_y^\infty(u-y)e^{-u}\,du
=2\sqrt{\frac{2e}{\pi y}}\,e^{-y}. 
\]
\end{proof}

\begin{proof}[Proof of \cref{thm:first_order_tail}(A)]
Let $\bar\sigma:=
\left(\frac1n\sum_{i=1}^n\sigma_i^2\right)^{1/2}$. Since $\tau_n-1=\sum_{i=1}^nD_i$, successive
conditioning gives, for every $\lambda\in\mathbb R$,
\[
\E\exp\bigl(\lambda(\tau_n-1)\bigr)
\le
\exp\left(
\frac{\lambda^2}{2n^2}\sum_{i=1}^n\sigma_i^2
\right)
=
\exp\left(\frac{\lambda^2\bar\sigma^2}{2n}\right).
\]

Let
\[
U_1:=\frac{\sqrt n\,Z(\tau_n-1)}{\bar\sigma}.
\]
With
$x=\bar\sigma y/\sqrt n$,
\[
\widetilde W_{\bar\sigma y/\sqrt n}
(S_n,\mathcal N(0,1))
\le
\frac{\bar\sigma}{\sqrt n}\,
\|(U_1-y)_+\|_2 .
\]
Thus \cref{lem:tail_reduction} gives, for $s>0$
and $0\le y<s$,
\[
\mathbb P\bigl(
\sqrt n(S_n-G)\ge\bar\sigma s
\bigr)
\le
\frac{\E(U_1-y)_+^2}{(s-y)^2}.
\]

For $s\ge4$, take $y=s-2\ge2$.
By \cref{lem:first_order_sg} and $s-2\ge s/2$,
\[
\mathbb P\bigl(
\sqrt n(S_n-G)\ge\bar\sigma s
\bigr)
\le
\frac12\sqrt{\frac{2e}{\pi(s-2)}}\,e^{2-s}
\le
\frac{e^{5/2}}{\sqrt\pi}\,
\frac{e^{-s}}{\sqrt s}.
\]

For $0<s<4$, take $y=0$.
The sub-Gaussian bound established above implies
\[
\E(\tau_n-1)^2\le\frac{\bar\sigma^2}{n}.
\]
Since $Z$ is independent of $\tau_n$ and
$\E Z^2=1$, it follows that
\[
\E U_1^2
=
\frac{n\,\E(\tau_n-1)^2}{\bar\sigma^2}
\le1.
\]
Moreover, $U_1$ is symmetric, so
$\E(U_1)_+^2\le\frac12$ and
\[
\mathbb P\bigl(
\sqrt n(S_n-G)\ge\bar\sigma s
\bigr)
\le
\min\Bigl\{1,\frac1{2s^2}\Bigr\}
\le
\frac{e^4}{16}\,\frac{e^{-s}}{\sqrt s}
\le
\frac{e^{5/2}}{\sqrt\pi}\,
\frac{e^{-s}}{\sqrt s}.
\]
The second inequality is shown in the proof of
\cref{thm:first_order_tail}(B), and the last one
holds because $e^{3/2}\sqrt\pi<16$.
Combining the two ranges completes the proof.
\end{proof}

\section{Proofs for second-order Stein kernels}
\label{app:second_order}

\begin{lemma}\label{thm:second_order_W}
Suppose that $S_n$ admits a Stein kernel
$\tau_n\in L^2$ and a second-order Stein kernel
$\Theta_n\in L^2$.
Let $Z\sim\mathcal N(0,1)$ be independent of
$(S_n,\tau_n,\Theta_n)$.
For every $T>0$, $x\ge0$ and $\alpha\in[0,1]$,
\begin{align}
\widetilde W_x(S_n,\mathcal N(0,1))
&\le
\sqrt{1-e^{-2T}}\,
\Bigl\|
\Bigl(
Z(\tau_n-1)
-\frac{\alpha x}{\sqrt{1-e^{-2T}}}
\Bigr)_+
\Bigr\|_2
\notag\\
&\quad+
\bigl(\arctanh(e^{-T})-e^{-T}\bigr)
\Bigl\|
\Bigl(
(Z^2-1)\Theta_n
-\frac{(1-\alpha)x}
{\arctanh(e^{-T})-e^{-T}}
\Bigr)_+
\Bigr\|_2.
\label{eq:second_order_W}
\end{align}
\end{lemma}
\begin{proof}
Apply \cref{lem:second_order_score_bound} with the given $x$ and $\alpha$.
For $0<\varepsilon<T$, we have
\[
\widetilde W_{\alpha x}(S_n,X_T)
\le
\|S_n-X_\varepsilon\|_2
+
\widetilde W_{\alpha x}(X_\varepsilon,X_T).
\]
Coupling $X_\varepsilon$ and $X_T$ through
$\phi_{\varepsilon,T}$, and using
\[
\int_\varepsilon^T
\frac{e^{-2t}}{\sqrt{1-e^{-2t}}}\,dt
\le \sqrt{1-e^{-2T}},
\]
we obtain, by the flow equation, Minkowski's
inequality and \cref{eq:first_score_identity},
\begin{align*}
\widetilde W_{\alpha x}(X_\varepsilon,X_T)
&\le
\int_\varepsilon^T
\frac{e^{-2t}}{\sqrt{1-e^{-2t}}}
\Bigl\|
\Bigl(
\E[Z(\tau_n-1)\mid X_t]
-\frac{\alpha x}{\sqrt{1-e^{-2T}}}
\Bigr)_+
\Bigr\|_2\,dt\\
&\le
\sqrt{1-e^{-2T}}\,
\Bigl\|
\Bigl(
Z(\tau_n-1)
-\frac{\alpha x}{\sqrt{1-e^{-2T}}}
\Bigr)_+
\Bigr\|_2,
\end{align*}
where the second inequality is conditional Jensen.
Letting $\varepsilon\downarrow0$ proves the
required bound for the first term, since
$\|S_n-X_\varepsilon\|_2\to0$.

For the second term, conditional Jensen gives, for every $t\ge T$,
\begin{align*}
&\left\|\left(\E\left[(Z^2-1)\Theta_n\,\middle|\,X_t\right]
-\frac{(1-\alpha)x}{\arctanh(e^{-T})-e^{-T}}\right)_+\right\|_2\\
&\qquad\le\left\|\left((Z^2-1)\Theta_n
-\frac{(1-\alpha)x}{\arctanh(e^{-T})-e^{-T}}\right)_+\right\|_2 ,
\end{align*}
a bound that does not depend on $t$. Since
\[
\int_T^\infty\frac{e^{-3t}}{1-e^{-2t}}\,dt
=\arctanh(e^{-T})-e^{-T} ,
\]
integrating over $[T,\infty)$ in \cref{lem:second_order_score_bound} gives
the second term on the right of \cref{eq:second_order_W}.
\end{proof}

\begin{lemma}\label{lem:second_order_bounded}
Suppose that $|D_i|\le R_{1,i}/n$ and $|\Delta_i|\le R_{2,i}/n^{3/2}$ a.s.\
for deterministic $R_{1,i},R_{2,i}>0$, and let $\Tilde R_1,\Tilde R_2$ be
as in \cref{thm:second_order_tail}(B). Let $(\varepsilon^{(1)}_i)_{i\le n}$
and $(\varepsilon^{(2)}_i)_{i\le n}$ be independent Rademacher variables,
independent of each other, of $\mathcal F_n$ and of $Z$, and set
\[
B_j:=
\frac{\sum_{i=1}^nR_{j,i}\varepsilon^{(j)}_i}
{\sqrt{\sum_{i=1}^nR_{j,i}^2}},
\qquad j=1,2 .
\]
Then, for every $T>0$ and every $x\ge0$,
\begin{align}
\widetilde W_x(S_n,\mathcal N(0,1))
&\le
\frac{\Tilde R_1}{\sqrt n}\sqrt{1-e^{-2T}}\;
\left\|\left(|Z|B_1-\frac{nx}{\rho_T}\right)_+\right\|_2\notag\\
&\quad+
\frac{\Tilde R_2}{n}
\left(\arctanh(e^{-T})-e^{-T}\right)
\left\|\left(|Z^2-1|B_2-\frac{nx}{\rho_T}\right)_+\right\|_2 ,
\label{eq:second_order_proxy_bound}
\end{align}
where
\begin{equation}\label{eq:second_order_scale}
\rho_T:=
\sqrt{n(1-e^{-2T})}\,\Tilde R_1
+\left(\arctanh(e^{-T})-e^{-T}\right)\Tilde R_2.
\end{equation}
\end{lemma}

\begin{proof}
Apply \cref{thm:second_order_W} with
\[
\alpha:=\frac{\sqrt{n(1-e^{-2T})}\,\Tilde R_1}{\rho_T}\in(0,1),
\]
and write $y:=nx/\rho_T$. Then
\[
\frac{\alpha x}{\sqrt{1-e^{-2T}}}=\frac{\Tilde R_1}{\sqrt n}\,y,
\qquad
\frac{(1-\alpha)x}{\arctanh(e^{-T})-e^{-T}}=\frac{\Tilde R_2}{n}\,y .
\]
Since
\[
\frac1n\sum_{i=1}^nR_{1,i}\varepsilon^{(1)}_i=\frac{\Tilde R_1}{\sqrt n}\,B_1,
\]
\cref{lem:comparison}, applied with $A=Z$, $\zeta_i=D_i$, $\mathcal H_i=\cF_i$
and $c_i=v_i=R_{1,i}/n$, gives
\[
\left\|\left(Z(\tau_n-1)-\frac{\Tilde R_1}{\sqrt n}y\right)_+\right\|_2
\le\frac{\Tilde R_1}{\sqrt n}\left\|\left(|Z|B_1-y\right)_+\right\|_2 .
\]
Since $\Theta_n=\sum_i\Delta_i$ and
\[
\frac1{n^{3/2}}\sum_{i=1}^nR_{2,i}\varepsilon^{(2)}_i=\frac{\Tilde R_2}{n}\,B_2,
\]
\cref{lem:comparison}, applied with $A=Z^2-1$, $\zeta_i=\Delta_i$,
$\mathcal H_i=\cF_i$ and $c_i=v_i=R_{2,i}/n^{3/2}$, gives
\[
\left\|\left((Z^2-1)\Theta_n-\frac{\Tilde R_2}{n}y\right)_+\right\|_2
\le\frac{\Tilde R_2}{n}\left\|\left(|Z^2-1|B_2-y\right)_+\right\|_2 .
\]
Substituting into \cref{eq:second_order_W} proves the lemma.
\end{proof}

\paragraph*{\textbf{Notation}} Throughout the rest of this section, we write
$$\kappa:=3\cdot2^{-5/3},$$
and $B_1,B_2$ and $\rho_T$ are as in \cref{lem:second_order_bounded}. Note
that $\kappa<1$.

\begin{lemma}\label{lem:second_order_tail_T}
Under the assumptions of \cref{lem:second_order_bounded}, for every $T>0$
and every $t>0$,
\[
\mathbb P\left(
n(S_n-G)\ge
\rho_T t
\right)
\le
5\,t^{-1/3}
\exp\left(-\kappa\,t^{2/3}\right).
\]
\end{lemma}

\begin{proof}
Suppose first that $0<t\le15$. Since $B_1$ and $B_2$ are symmetric and
independent of $Z$, the random variables $|Z|B_1$ and $|Z^2-1|B_2$ are
symmetric and
\[
\left\|\left(|Z|B_1\right)_+\right\|_2^2
=\tfrac12\E(Z^2)\,\E(B_1^2)=\tfrac12,
\]
\[
\left\|\left(|Z^2-1|B_2\right)_+\right\|_2^2
=\tfrac12\E\left[(Z^2-1)^2\right]\E(B_2^2)=1 ,
\]
so $y=0$ in \cref{lem:second_order_reduction} and \cref{lem:small_t_range}
give
\[
\mathbb P(n(S_n-G)\ge \rho_T t)\le\min\{1,t^{-2}\}
\le5\,t^{-1/3}\exp\left(-\kappa t^{2/3}\right).
\]

Suppose now that $t\ge15$, and take $y=t-2t^{1/3}$ in
\cref{lem:second_order_reduction}, so that $t-y=2t^{1/3}$. By
\cref{lem:proxy_at_y},
\begin{align*}
\mathbb P(n(S_n-G)\ge \rho_T t)
&\le
\frac{1}{4t^{2/3}}\cdot
\frac{16}{9}e^{9\kappa/4}
\left(t^{1/3}+2^{2/3}t^{-1/3}\right)
e^{-\kappa t^{2/3}}\\
&=
\frac49e^{9\kappa/4}
\left(1+2^{2/3}t^{-2/3}\right)
t^{-1/3}e^{-\kappa t^{2/3}}\\
&\le
\frac49e^{9\kappa/4}
\left(1+\left(\tfrac2{15}\right)^{2/3}\right)
t^{-1/3}e^{-\kappa t^{2/3}}
\le
5\,t^{-1/3}e^{-\kappa t^{2/3}} .
\end{align*}
The two ranges cover every $t>0$.
\end{proof}

We now state and prove the lemmas used above.

\begin{lemma}\label{lem:second_order_reduction}
In the setting of \cref{lem:second_order_tail_T}, for every $t>0$,
\begin{align*}
&\mathbb P\left(n(S_n-G)\ge\rho_T\,t\right)\\
&\qquad\le
\min\left\{
1,\;
\inf_{0\le y<t}
\frac{\max\left\{
\left\|\left(|Z|B_1-y\right)_+\right\|_2^2,\;
\left\|\left(|Z^2-1|B_2-y\right)_+\right\|_2^2
\right\}}
{(t-y)^2}
\right\}.
\end{align*}
\end{lemma}

\begin{proof}
Let $0\le y<t$. By \cref{lem:tail_reduction} with $a=\rho_Tt/n$ and
$x=\rho_Ty/n$,
\[
\mathbb P\left(n(S_n-G)\ge\rho_T\,t\right)
\le\frac{\widetilde W_{\rho_T y/n}(S_n,\mathcal N(0,1))^2}
{(\rho_T/n)^2(t-y)^2} .
\]
By \cref{eq:second_order_proxy_bound} with $x=\rho_T\,y/n$, and then
\cref{eq:second_order_scale},
\begin{align*}
\widetilde W_{\rho_T y/n}(S_n,\mathcal N(0,1))
&\le\frac{\Tilde R_1}{\sqrt n}\sqrt{1-e^{-2T}}
\left\|\left(|Z|B_1-y\right)_+\right\|_2\\
&\quad+\frac{\Tilde R_2}{n}
\left(\arctanh(e^{-T})-e^{-T}\right)
\left\|\left(|Z^2-1|B_2-y\right)_+\right\|_2\\
&\le\frac{\rho_T}{n}
\max\left\{\left\|\left(|Z|B_1-y\right)_+\right\|_2,\;
\left\|\left(|Z^2-1|B_2-y\right)_+\right\|_2\right\} .
\end{align*}
Taking the infimum over $y$ gives the result.
\end{proof}

\begin{lemma}\label{lem:small_t_range}
For every $0<t\le15$,
\[
\min\{1,t^{-2}\}\le5\,t^{-1/3}e^{-\kappa t^{2/3}}.
\]
\end{lemma}

\begin{proof}
It suffices to show that
\[
\min\{1,t^{-2}\}\,t^{1/3}e^{\kappa t^{2/3}}\le5,\qquad 0<t\le15.
\]

\medskip

For $0<t\le1$, we have
\[
\min\{1,t^{-2}\}\,t^{1/3}e^{\kappa t^{2/3}}=t^{1/3}e^{\kappa t^{2/3}},
\]
which is increasing, so
$$\max_{0< t \leq 1} \left[\min\{1,t^{-2}\}\,t^{1/3}e^{\kappa t^{2/3}}\right]=e^\kappa<e<5.$$

\medskip

For $1\le t\le15$, we have
\[
\min\{1,t^{-2}\}\,t^{1/3}e^{\kappa t^{2/3}}=t^{-5/3}e^{\kappa t^{2/3}}
\]
and
\[
\frac{d}{dt}\log \left[ t^{-5/3}e^{\kappa t^{2/3}} \right]
=\frac{2\kappa t^{2/3}-5}{3t} ,
\]
whose numerator is increasing in $t$ and negative at $t=1$ because
$2\kappa<2<5$. Hence, the maximum must be attained at either of the
boundaries:
\[
\arg \max_{1\le t\le15}t^{-5/3}e^{\kappa t^{2/3}} \in \{1,15\}.
\]
Checking
\[
\frac{e^{\kappa\,15^{2/3}}}{15\cdot15^{2/3}}<5
\]
completes the proof.
\end{proof}

\begin{lemma}\label{lem:laplace_integral}
Let $u>0$ and $a:=\kappa u^{2/3}$. Then
\begin{align*}
&\int_0^\infty\sqrt x\,\exp\left(-\frac x2-\frac{u^2}{2x^2}\right)dx\\
&\qquad\le\sqrt2\,u\,e^{-a}\left[\frac{\sqrt\pi}2\left(1+\sqrt{\frac{24}5}\right)\frac1{\sqrt a}
+e^{-\frac{5a}{12}}\left(\frac{12\sqrt2}{7a}
+\frac{\sqrt\pi}2\left(\frac{12}{7a}\right)^{3/2}\right)\right].
\end{align*}
\end{lemma}

\begin{proof}
Substitute $x=2^{1/3}u^{2/3}r$, and let
\[
\psi(r):=\frac{(r-1)^2(2r+1)}{3r^2}=\frac{2r}3-1+\frac1{3r^2},
\qquad r>0 .
\]
Since $2^{-5/3}=\kappa/3$,
\begin{align*}
\frac x2+\frac{u^2}{2x^2}
&=2^{-5/3}u^{2/3}\left(2r+r^{-2}\right)=a\bigl(1+\psi(r)\bigr),\\
\sqrt x\,dx&=\sqrt2\,u\sqrt r\,dr.
\end{align*}
{Hence the integral equals $\sqrt2\,u\,e^{-a}$ times}
\[
\int_0^\infty\sqrt r\,e^{-a\psi(r)}\,dr .
\]
{First,} $2r+1-3r^2=(1-r)(3r+1)\ge0$ on $(0,1]$; next, $(2r+1)/(3r^2)$ is decreasing and equals $\frac5{12}$ at $r=2$;
finally, $\psi''(r)=2r^{-4}>0$, so $\psi$ lies above its tangent line
$\frac5{12}+\frac7{12}(r-2)$ at $r=2$. In this order, these facts give
\begin{equation}\label{eq:psi_bounds}
\psi(r)\ge
\begin{cases}
(r-1)^2, & 0<r\le1,\\[1mm]
\frac5{12}(r-1)^2, & 1\le r\le2,\\[1mm]
\frac5{12}+\frac7{12}(r-2), & r\ge2.
\end{cases}
\end{equation}

{Use the three bounds} in \cref{eq:psi_bounds}, with
$\sqrt r\le1$ on $(0,1]$, $\sqrt r\le\sqrt2$ on $[1,2]$ and
$\sqrt{2+\rho}\le\sqrt2+\sqrt\rho$ for $r=2+\rho\ge2$. Extending the first two
ranges to $(-\infty,1]$ and $[1,\infty)$, and using
\[
\int_0^\infty\sqrt\rho\,e^{-b\rho}\,d\rho=\frac{\sqrt\pi}{2}b^{-3/2},
\qquad b>0,
\]
we obtain
\[
\int_0^\infty\sqrt r\,e^{-a\psi(r)}\,dr
\le\frac12\sqrt{\frac\pi a}+\frac{\sqrt2}2\sqrt{\frac{12\pi}{5a}}
+e^{-\frac{5a}{12}}\left(\frac{12\sqrt2}{7a}
+\frac{\sqrt\pi}2\left(\frac{12}{7a}\right)^{3/2}\right),
\]
which is the bracket {in the claim}.
\end{proof}

\begin{lemma}\label{lem:Q_tail}
Let $Z'$ be a standard normal random variable independent of $Z$, and put
$Q:=(Z^2-1)Z'$. Then, for every $u\ge7$,
\[
\mathbb P(Q>u)\le\frac12u^{-1/3}e^{-\kappa u^{2/3}} .
\]
\end{lemma}

\begin{proof}
Conditionally on $Z=z$, the variable $Q$ is $\mathcal N(0,(z^2-1)^2)$. On
$\{|Z|\le1\}$ we have $|Z^2-1|\le1$, so
\[
\mathbb P(Q>u,|Z|\le1)\le\bPhi(u)\le e^{-u^2/2}.
\]
On $\{|Z|>1\}$, by symmetry in $Z$ and the Mills ratio bound
$\bPhi(x)\le\varphi(x)/x$,
\begin{align*}
\mathbb P(Q>u,|Z|>1)
&=2\int_1^\infty\varphi(z)\,\bPhi\!\left(\frac u{z^2-1}\right)dz \\
&\le\frac1{\pi u}\int_1^\infty(z^2-1)
\exp\left(-\frac{z^2}2-\frac{u^2}{2(z^2-1)^2}\right)dz .
\end{align*}
Substitute $x=z^2-1$, use $x/\sqrt{x+1}\le\sqrt x$, and {apply
\cref{lem:laplace_integral}}. With $a:=\kappa u^{2/3}$ and
$a^{-1/2}=\kappa^{-1/2}u^{-1/3}$, this gives
\begin{align*}
\mathbb P(Q>u,|Z|>1)
&\le\frac{e^{-1/2}}{2\pi u}\int_0^\infty\sqrt x\,
\exp\left(-\frac x2-\frac{u^2}{2x^2}\right)dx\\
&\le\frac{1}{\pi\sqrt{2e\kappa}}\Bigl[\frac{\sqrt\pi}2\Bigl(1+\sqrt{\frac{24}5}\Bigr)\\
&\qquad+e^{-\frac{5a}{12}}\Bigl(\frac{12\sqrt2}{7\sqrt a}
+\frac{\sqrt\pi}2\Bigl(\frac{12}7\Bigr)^{3/2}\frac1a\Bigr)\Bigr]
u^{-1/3}e^{-\kappa u^{2/3}} .
\end{align*}
The bracket is decreasing in $u$, and so is
$u^{1/3}e^{-u^2/2+\kappa u^{2/3}}$ for $u\ge1$, because $\kappa<1$. Adding the
two bounds and checking at $u=7$ that the sum of the two coefficients of
$u^{-1/3}e^{-\kappa u^{2/3}}$ is less than $\frac12$ gives the claim.
\end{proof}

\begin{lemma}\label{lem:Q_moment}
With $Q$ as in \cref{lem:Q_tail}, for every $a\ge7$,
\[
\E(Q-a)_+^3\le12\left(2^{2/3}+a^{2/3}\right)e^{-\kappa a^{2/3}} .
\]
\end{lemma}

\begin{proof}
By the layer-cake identity and \cref{lem:Q_tail},
\[
\E(Q-a)_+^3
=3\int_a^\infty(u-a)^2\,\mathbb P(Q>u)\,du
\le\frac32\int_a^\infty(u-a)^2u^{-1/3}e^{-\kappa u^{2/3}}\,du .
\]
Substitute
\[
v=u^{2/3},
\qquad
q=a^{2/3},
\qquad
u^{-1/3}\,du=\frac32\,dv ,
\]
so that
\[
\E(Q-a)_+^3
\le\frac94\int_q^\infty\left(v^{3/2}-q^{3/2}\right)^2e^{-\kappa v}\,dv .
\]
For $v\ge q$, concavity of $x \mapsto \sqrt{x}$ gives
\begin{align*}
v^{3/2}-q^{3/2}
&=\frac32(v-q)\int_0^1\sqrt{q+\rho(v-q)}\,d\rho
\le\frac32(v-q)\sqrt{\frac{v+q}2}\\
\implies\quad
\left(v^{3/2}-q^{3/2}\right)^2
&\le\frac98(v-q)^2(v+q) .
\end{align*}
Substituting $p=v-q$ and evaluating the Gamma integrals,
\begin{align*}
    \E(Q-a)_+^3
\le\frac{81}{32}e^{-\kappa q}
\int_0^\infty p^2(p+2q)e^{-\kappa p}\,dp
=\frac{81}{32}e^{-\kappa q}
\left(\frac6{\kappa^4}+\frac{4q}{\kappa^3}\right)\\
= 12\left(2^{2/3}+q\right)e^{-\kappa q}
=12\left(2^{2/3}+a^{2/3}\right)e^{-\kappa a^{2/3}}.
\end{align*}
The last two steps above follow by plugging in $\kappa = 3\cdot2^{-5/3}$.
\end{proof}

\begin{lemma}\label{lem:proxy_at_y}
For every $t\ge15$, with $y:=t-2t^{1/3}$,
\[
\max\left\{
\left\|\left(|Z|B_1-y\right)_+\right\|_2^2,\;
\left\|\left(|Z^2-1|B_2-y\right)_+\right\|_2^2
\right\}
\le
\frac{16}9e^{9\kappa/4}
\left(t^{1/3}+2^{2/3}t^{-1/3}\right)
e^{-\kappa t^{2/3}} .
\]
\end{lemma}

\begin{proof}
\emph{The first norm.} From $t^{1/3}>2$,
\[
y=t^{1/3}\left(t^{2/3}-2\right)>2 ,
\qquad
\frac{y}{t^{2/3}}=t^{1/3}-2t^{-1/3}>1>\kappa .
\]
Hence, by \cref{lem:first_proxy} with $B=B_1$ and $\frac{8e}{9\sqrt{2\pi}}<1$,
\[
\left\|\left(|Z|B_1-y\right)_+\right\|_2^2
\le\frac{8e}{9\sqrt{2\pi}}\,\frac{e^{-y}}{\sqrt{y-1}}
\le e^{-y}
\le e^{-\kappa t^{2/3}}
\le\frac{16}9e^{9\kappa/4}
\left(t^{1/3}+2^{2/3}t^{-1/3}\right)e^{-\kappa t^{2/3}} ,
\]
the last step because
\[
\frac{16}9e^{9\kappa/4}t^{1/3}>\frac{32}9>1 .
\]

\medskip

\noindent\emph{The second norm.} Since
\[
\sup_{\rho\ge0}\frac{\rho^2}{\left(\rho+t^{1/3}\right)^3}
=\frac4{27t^{1/3}} ,
\]
and since
\[
y-\left(t-3t^{1/3}\right)=t^{1/3},
\]
we have, for every $w\in\mathbb R$,
\begin{align*}
(w-y)_+^2&\le\frac4{27t^{1/3}}
\left(w-\left(t-3t^{1/3}\right)\right)_+^3\\
\implies
\left\|\left(|Z^2-1|B_2-y\right)_+\right\|_2^2
&\le\frac4{27t^{1/3}}\,
\E\left(\left|Z^2-1\right|B_2-\left(t-3t^{1/3}\right)\right)_+^3 .
\end{align*}
Let $Z'$ be a standard normal independent of $Z$ and put $Q=(Z^2-1)Z'$. Fix
$a\ge0$. Conditionally on $Z=z$ the variable $|z^2-1|B_2$ is
symmetric, and $$b\mapsto\left(\left|(z^2-1)b\right|-a\right)_+^3$$ is even
with convex second derivative, so the Rademacher--Gaussian comparison
\cite[Theorem~2.3]{Pinelis1994} gives
\begin{align*}
&\E\left(\left|z^2-1\right|B_2-a\right)_+^3
=\frac12\,\E\left(\left|(z^2-1)B_2\right|-a\right)_+^3\\
&\le\frac12\,\E\left(\left|(z^2-1)Z'\right|-a\right)_+^3
=\E\left(\left(z^2-1\right)Z'-a\right)_+^3.
\end{align*}
Taking another expectation we get
\[\E\left(\left|Z^2-1\right|B_2-a\right)_+^3
\le\E(Q-a)_+^3.
\]
Taking $a=t-3t^{1/3}>7$, \cref{lem:Q_moment} gives
\[
\left\|\left(|Z^2-1|B_2-y\right)_+\right\|_2^2
\le\frac{16}9\,
\frac{\left(t-3t^{1/3}\right)^{2/3}+2^{2/3}}{t^{1/3}}\,
e^{-\kappa\left(t-3t^{1/3}\right)^{2/3}} .
\]
Since $x\mapsto x^{-1}\left(1-(1-x)^{2/3}\right)$ is increasing,
\[
\sup_{0<x \le1/2}\frac{1-(1-x)^{2/3}}{x}
=2\left(1-2^{-2/3}\right)\le\frac34
\implies
(1-x)^{2/3}\ge1-\frac34 x ,
\qquad 0\le x \le\frac12 ,
\]
so, with $x=3t^{-2/3}\le\frac12$,
\begin{align*}
    \left(1-3t^{-2/3}\right)^{2/3}
&\ge1-\frac34\cdot3t^{-2/3}
=1-\frac94t^{-2/3}\\
\implies\quad
t^{2/3}
\ge\left(t-3t^{1/3}\right)^{2/3}
&=t^{2/3}\left(1-3t^{-2/3}\right)^{2/3}
\ge t^{2/3}-\frac94 .
\end{align*}
Therefore
\begin{align*}
    \left\|\left(|Z^2-1|B_2-y\right)_+\right\|_2^2
&\le\frac{16}9\,\frac{t^{2/3}+2^{2/3}}{t^{1/3}}\,
e^{-\kappa\left(t^{2/3}-9/4\right)}\\
&=\frac{16}9e^{9\kappa/4}
\left(t^{1/3}+2^{2/3}t^{-1/3}\right)e^{-\kappa t^{2/3}} , 
\end{align*}
completing the proof.
\end{proof}

\begin{lemma}\label{lem:optimal_T}
For $A,B>0$, the function
\[
h(T):=\sqrt{1-e^{-2T}}\,A+\left(\arctanh(e^{-T})-e^{-T}\right)B,
\qquad T>0,
\]
is minimal at
\[
T_*=\frac12\log\left(1+\frac{B^2}{A^2}\right),
\qquad\text{where}\qquad
h(T_*)=B\arcsinh\left(\frac AB\right).
\]
\end{lemma}

\begin{proof}
Set
\[
\theta:=\frac BA,
\]
so that
\[
h(T)
=A
\left[\sqrt{1-e^{-2T}}
+\theta\left(\arctanh(e^{-T})-e^{-T}\right)\right].
\]
Since
\[
\frac{d}{dT}\sqrt{1-e^{-2T}}=\frac{e^{-2T}}{\sqrt{1-e^{-2T}}},
\qquad
\frac{d}{dT}\left(\arctanh(e^{-T})-e^{-T}\right)
=-\frac{e^{-3T}}{1-e^{-2T}},
\]
we get
\[
h'(T)
=A\,
\frac{e^{-2T}}{\sqrt{1-e^{-2T}}}
\left(1-\frac\theta{\sqrt{e^{2T}-1}}\right).
\]
The map $T\mapsto\left(e^{2T}-1\right)^{-1/2}$ decreases from $\infty$ to $0$,
so the derivative changes sign once, from negative to positive, at the unique
$T_*$ with $\sqrt{e^{2T_*}-1}=\theta$, that is
\[
T_*=\frac12\log\left(1+\theta^2\right),
\qquad
e^{-T_*}=\frac1{\sqrt{1+\theta^2}},
\qquad
\sqrt{1-e^{-2T_*}}=\frac\theta{\sqrt{1+\theta^2}}=\theta\,e^{-T_*} .
\]
Hence $h$ is minimized at $T_*$, where
\begin{align*}
h(T_*)
&=A
\left[\theta\,e^{-T_*}
+\theta\arctanh\left(e^{-T_*}\right)
-\theta\,e^{-T_*}\right]\\
&=B
\arctanh\left(\frac1{\sqrt{1+\theta^2}}\right)
=B
\log\left(\frac{1+\sqrt{1+\theta^2}}\theta\right)
=B\arcsinh\left(\frac1\theta\right),
\end{align*}
concluding the proof.
\end{proof}

\begin{proof}[Proof of \cref{thm:second_order_tail}(B)]
By \cref{eq:second_order_scale}, $\rho_T$ is the function $h(T)$ of
\cref{lem:optimal_T} with
\[
A=\sqrt n\,\Tilde R_1,\qquad B=\Tilde R_2 .
\]
Taking $T=T_*$ in \cref{lem:second_order_tail_T} gives the claim, since
\[
\rho_{T_*}=\Tilde R_2\arcsinh\bigl(\sqrt n\,\Tilde R_1/\Tilde R_2\bigr).
\]

Suppose now that, in addition, the conditional-variance bound of
\cref{thm:second_order_tail}(B) holds for $j=2$. Let
$\varepsilon_1,\dots,\varepsilon_n$ be as in \cref{lem:comparison} with
$c_i=R_{2,i}$ and $v_{2,i}$ in place of $v_i$, and let $Z'\sim\mathcal N(0,1)$,
both independent of $\mathcal F_n$ and of $Z$. In the proof of
\cref{lem:second_order_bounded}, \cref{lem:comparison} applies to $\Delta_i$
with $c_i=R_{2,i}/n^{3/2}$ and $v_{2,i}/n^{3/2}$ in place of $v_i$ (the
$\varepsilon_i$ depend only on $v_i/c_i$). Then
\cref{lem:gaussian_convex_order}, applied with $(R_{2,i},v_{2,i})$ in place of
$(R_i,v_i)$, conditionally on $Z$, to the convex function
$x\mapsto(|Z^2-1|x/n^{3/2}-w)_+^2$ with $w\ge0$, gives
\[
\E\Bigl(\frac{|Z^2-1|}{n^{3/2}}\sum_{i=1}^nR_{2,i}\varepsilon_i-w\Bigr)_+^2
\le\E\Bigl(\frac{|Z^2-1|}{n^{3/2}}\Bigl(\sum_{i=1}^nL_{2,i}^2\Bigr)^{1/2}Z'
-w\Bigr)_+^2 .
\]
Hence \cref{lem:second_order_bounded} holds with $R_{2,i}$ replaced by
$L_{2,i}$ in $\Tilde R_2$ and in $\rho_T$, and with $B_2$ replaced by $Z'$. The
proof of \cref{lem:second_order_tail_T} uses only that $B_1$ and $B_2$ are
symmetric, independent of $Z$ and have second moment one, together with
\cref{lem:proxy_at_y}, whose proof applies to $B_2=Z'$, since the
Rademacher--Gaussian comparison is then an equality. The rest of the proof is
unchanged. The case $j=1$ is the same, with $A=Z$, $\zeta_i=D_i$,
$c_i=R_{1,i}/n$ and $v_{1,i}/n$ in place of $v_i$, and with $B_1$ replaced by
$Z'$. In the proof of \cref{lem:proxy_at_y}, \cref{lem:first_proxy} then
applies with $B=Z'$. If the bound holds for both $j$, both replacements are
made, with independent copies of $Z'$.
 
\end{proof}

\begin{lemma}\label{lem:second_order_sg_tail}
Suppose that
\[
\E\exp(\lambda\Theta_n)\le\exp\left(\frac{\lambda^2\sigma_2^2}{2n^2}\right),
\qquad\lambda\in\mathbb R,
\]
and let
\[
U_2:=\frac{n(Z^2-1)\Theta_n}{\sigma_2}.
\]
Then
\[
\mathbb P(U_2>u)\le\frac35\,u^{-1/3}e^{-\kappa u^{2/3}},\qquad u\ge4 .
\]
\end{lemma}

\begin{proof}
Let $\xi:=n\Theta_n/\sigma_2$, so that $U_2=(Z^2-1)\xi$, where $Z$ is
independent of $\xi$ and
\[
\E e^{\lambda\xi}\le e^{\lambda^2/2},
\qquad\lambda\in\mathbb R .
\]
Let $u\ge4$. If $\xi<0$, the event $\{U_2>u\}$ requires $(1-Z^2)|\xi|>u$,
hence $|\xi|>u$, so Chernoff's bound gives
\[
\mathbb P(U_2>u,\ \xi<0)\le\mathbb P(\xi<-u)\le e^{-u^2/2}.
\]
On $\{\xi>0\}$ the event $\{U_2>u\}$ is $\{Z^2>1+u/\xi\}$. Since $Z$ is
independent of $\xi$, the Mills ratio bound $\bPhi(x)\le\varphi(x)/x$ gives
\[
\mathbb P(U_2>u,\ \xi>0)
\le\E\Bigl[\frac{2\varphi\bigl(\sqrt{1+u/\xi}\bigr)}{\sqrt{1+u/\xi}}
\mathbf 1_{\{\xi>0\}}\Bigr]
\le\sqrt{\frac2{\pi eu}}\;
\E\Bigl[\sqrt\xi\,\exp\Bigl(-\frac u{2\xi}\Bigr)\mathbf 1_{\{\xi>0\}}\Bigr].
\]
Let $m:=(u/2)^{2/3}$, so that $m\ge1$, let $a>0$ and put $r:=a/\sqrt m$. Then
\[
\sqrt a\,\exp\Bigl(-\frac u{2a}\Bigr)
=m^{1/4}\exp\bigl(\sqrt m\,a-2m\bigr)\,
\sqrt r\,\exp\Bigl(-m\Bigl(\sqrt r-\frac1{\sqrt r}\Bigr)^2\Bigr).
\]
Since $m\ge1$, the last factor is at most $1$ if $r\le1$. If $r\ge1$, it is at
most
\[
\exp\Bigl(\bigl(\sqrt r-1\bigr)-\bigl(\sqrt r-1\bigr)^2\Bigr)\le e^{1/4},
\]
because $\sqrt r\le e^{\sqrt r-1}$ and $\sqrt r-1/\sqrt r\ge\sqrt r-1\ge0$.
Hence
\[
\sqrt a\,\exp\Bigl(-\frac u{2a}\Bigr)
\le e^{1/4}m^{1/4}\exp\bigl(\sqrt m\,a-2m\bigr),
\qquad a>0 .
\]
We apply this with $a=\xi$. Since $\E e^{\sqrt m\,\xi}\le e^{m/2}$,
$m^{1/4}=(u/2)^{1/6}$ and $\frac32m=\kappa u^{2/3}$,
\[
\mathbb P(U_2>u,\ \xi>0)
\le\sqrt{\frac2{\pi eu}}\,e^{1/4}\Bigl(\frac u2\Bigr)^{1/6}e^{-\frac32m}
=\frac{2^{1/3}}{\sqrt\pi\,e^{1/4}}\,u^{-1/3}e^{-\kappa u^{2/3}} .
\]
Finally, $u^{1/3}e^{\kappa u^{2/3}-u^2/2}$ is decreasing for $u\ge1$, because
$\kappa<1$, and it is less than $\frac1{100}$ at $u=4$. Adding the two bounds
and using
\[
\frac{2^{1/3}}{\sqrt\pi\,e^{1/4}}+\frac1{100}<\frac35
\]
proves the claim.
\end{proof}

\begin{lemma}\label{lem:second_order_sg_moment}
Suppose that, for every $\lambda\in\mathbb R$,
\[
\E\exp(\lambda(\tau_n-1))\le\exp\left(\frac{\lambda^2\sigma_1^2}{2n}\right)
\qquad\text{and}\qquad
\E\exp(\lambda\Theta_n)\le\exp\left(\frac{\lambda^2\sigma_2^2}{2n^2}\right),
\]
and let
\[
U_1:=\frac{\sqrt n\,Z(\tau_n-1)}{\sigma_1},
\qquad
U_2:=\frac{n(Z^2-1)\Theta_n}{\sigma_2}.
\]
Then, for every $y\ge4$,
\[
\max\left\{\E(U_1-y)_+^2,\;\E(U_2-y)_+^2\right\}
\le\frac65\left(2^{4/3}y^{1/3}+\frac83y^{-1/3}\right)e^{-\kappa y^{2/3}} .
\]
\end{lemma}

\begin{proof}
By the layer-cake identity and \cref{lem:second_order_sg_tail},
\[
\E(U_2-y)_+^2=2\int_y^\infty(u-y)\,\mathbb P(U_2>u)\,du
\le\frac65\int_y^\infty(u-y)\,u^{-1/3}e^{-\kappa u^{2/3}}\,du .
\]
Substitute $v=u^{2/3}$ and $q=y^{2/3}$, so that $u^{-1/3}du=\frac32dv$. For
$v\ge q$, the mean value theorem and the concavity of $v\mapsto v^{1/2}$ give
\[
v^{3/2}-q^{3/2}\le\frac32(v-q)v^{1/2},
\qquad
v^{1/2}\le q^{1/2}+\frac{v-q}{2q^{1/2}},
\]
and therefore
\[
\int_y^\infty(u-y)\,u^{-1/3}e^{-\kappa u^{2/3}}\,du
=\frac32\int_q^\infty\left(v^{3/2}-q^{3/2}\right)e^{-\kappa v}\,dv
\le\frac94e^{-\kappa q}\left(\frac{q^{1/2}}{\kappa^2}+\frac1{q^{1/2}\kappa^3}\right).
\]
Since
\[
\kappa^3=\frac{27}{32},
\qquad
\kappa^2=9\cdot2^{-10/3},
\]
this gives
\[
\E(U_2-y)_+^2\le\frac65\left(2^{4/3}y^{1/3}+\frac83y^{-1/3}\right)e^{-\kappa y^{2/3}} .
\]
By \cref{lem:first_order_sg},
\[
\E(U_1-y)_+^2\le2\sqrt{\frac{2e}{\pi y}}\,e^{-y}
\le\frac65\,2^{4/3}y^{1/3}e^{-\kappa y^{2/3}},
\]
where the last inequality holds because $y\ge\kappa y^{2/3}$ and
$y^{-1/2}\le y^{1/3}$ for $y\ge1$, and $2\sqrt{2e/\pi}<\frac65\,2^{4/3}$.
\end{proof}

\begin{lemma}\label{lem:small_s_sg}
For every $0<s\le8$,
\[
\min\{1,2s^{-2}\}\le4s^{-1/3}e^{-\kappa s^{2/3}}.
\]
\end{lemma}

\begin{proof}
For $0<s\le\sqrt2$,
\[
\min\{1,2s^{-2}\}\,s^{1/3}e^{\kappa s^{2/3}}=s^{1/3}e^{\kappa s^{2/3}},
\]
which is increasing, so it is at most
\[
2^{1/6}e^{\kappa2^{1/3}}=2^{1/6}e^{3\cdot2^{-4/3}}<4 .
\]
For $\sqrt2\le s\le8$,
\[
\min\{1,2s^{-2}\}\,s^{1/3}e^{\kappa s^{2/3}}=2s^{-5/3}e^{\kappa s^{2/3}},
\qquad
\frac{d}{ds}\log\left[2s^{-5/3}e^{\kappa s^{2/3}}\right]
=\frac{\frac23\kappa s^{2/3}-\frac53}{s},
\]
and the numerator of the derivative is increasing, so the maximum over this
range is attained at $s=\sqrt2$ or $s=8$. The value at $s=\sqrt2$ is
$2^{1/6}e^{3\cdot2^{-4/3}}<4$, and the value at $s=8$ is $e^{4\kappa}/16<4$.
\end{proof}

\begin{lemma}\label{lem:second_order_sg_T}
Suppose that, for every $\lambda\in\mathbb R$,
\[
\E\exp(\lambda(\tau_n-1))\le\exp\left(\frac{\lambda^2\sigma_1^2}{2n}\right)
\qquad\text{and}\qquad
\E\exp(\lambda\Theta_n)\le\exp\left(\frac{\lambda^2\sigma_2^2}{2n^2}\right),
\]
and for
$T>0$ let
\[
\rho'_T:=\sqrt{n(1-e^{-2T})}\,\sigma_1
+\left(\arctanh(e^{-T})-e^{-T}\right)\sigma_2 .
\]
Then, for every $T>0$ and every $s>0$,
\[
\mathbb P\bigl(n(S_n-G)\ge\rho'_Ts\bigr)\le4s^{-1/3}e^{-\kappa s^{2/3}}.
\]
 
\end{lemma}

\begin{proof}
Let
\[
U_1:=\frac{\sqrt n\,Z(\tau_n-1)}{\sigma_1},
\qquad
U_2:=\frac{n(Z^2-1)\Theta_n}{\sigma_2},
\]
and let $0\le y<s$. Apply \cref{thm:second_order_W} with
\[
x=\frac{\rho'_Ty}{n},
\qquad
\alpha=\frac{\sqrt{n(1-e^{-2T})}\,\sigma_1}{\rho'_T}.
\]
Then
\[
\frac{\alpha x}{\sqrt{1-e^{-2T}}}=\frac{\sigma_1y}{\sqrt n},
\qquad
\frac{(1-\alpha)x}{\arctanh(e^{-T})-e^{-T}}=\frac{\sigma_2y}{n},
\]
so \cref{eq:second_order_W} gives
\[
\widetilde W_{\rho'_Ty/n}(S_n,\mathcal N(0,1))
\le\frac{\rho'_T}n\max\left\{\|(U_1-y)_+\|_2,\;\|(U_2-y)_+\|_2\right\},
\]
and \cref{lem:tail_reduction} with $a=\rho'_Ts/n$ gives
\begin{equation}\label{eq:sg_reduction}
\mathbb P\bigl(n(S_n-G)\ge\rho'_Ts\bigr)
\le\frac{\max\left\{\E(U_1-y)_+^2,\;\E(U_2-y)_+^2\right\}}{(s-y)^2}.
\end{equation}

Suppose first that {$0<s\le8$}, and take $y=0$ in \cref{eq:sg_reduction}.
The assumptions imply
\[
\E(\tau_n-1)^2\le\frac{\sigma_1^2}n,
\qquad
\E\Theta_n^2\le\frac{\sigma_2^2}{n^2}.
\]
Since $U_1$ is symmetric and $\E(Z^2-1)^2=2$, it follows that
\[
\E(U_1)_+^2=\frac12\E U_1^2\le\frac12,
\qquad
\E(U_2)_+^2\le\E U_2^2=\frac{n^2\,\E(Z^2-1)^2\,\E\Theta_n^2}{\sigma_2^2}\le2 .
\]
Hence, by \cref{lem:small_s_sg},
\[
\mathbb P\bigl(n(S_n-G)\ge\rho'_Ts\bigr)\le\min\{1,2s^{-2}\}
{\le4s^{-1/3}e^{-\kappa s^{2/3}}}.
\]

Suppose now that $s\ge8$, and take $y=s-2s^{1/3}$, so that $s-y=2s^{1/3}$.
Since $y$ is increasing in $s$ and equals $4$ at $s=8$, we have $y\ge4$ and
$y/s=1-2s^{-2/3}\ge\frac12$. Let $r:=(y/s)^{1/3}$, so that
$2^{-1/3}\le r<1$. By \cref{eq:sg_reduction} and
\cref{lem:second_order_sg_moment},
\[
\mathbb P\bigl(n(S_n-G)\ge\rho'_Ts\bigr)
\le\frac3{10}\left(2^{4/3}r+\frac83(ys)^{-1/3}\right)
e^{\kappa(s^{2/3}-y^{2/3})}\,s^{-1/3}e^{-\kappa s^{2/3}} .
\]
Since $w\mapsto w^{-1/3}$ is convex, the trapezoidal bound gives
\[
s^{2/3}-y^{2/3}=\frac23\int_y^sw^{-1/3}\,dw
\le\frac13(s-y)\left(y^{-1/3}+s^{-1/3}\right)=\frac23\left(1+\frac1r\right).
\]
Since $\frac23\kappa=2^{-2/3}<r$, the function $r\mapsto re^{2^{-2/3}/r}$ is
increasing on $[2^{-1/3},1]$, so
\[
2^{4/3}r\,e^{\kappa(s^{2/3}-y^{2/3})}
\le2^{4/3}e^{2^{-2/3}}\,re^{2^{-2/3}/r}
\le2^{4/3}e^{2^{1/3}} .
\]
Moreover, $ys\ge32$ and $1/r\le2^{1/3}$, so
\[
\frac83(ys)^{-1/3}e^{\kappa(s^{2/3}-y^{2/3})}
\le\frac83\,2^{-5/3}e^{2^{-2/3}+2^{-1/3}}
=\frac{2^{4/3}}3\,e^{2^{-2/3}+2^{-1/3}} .
\]
Hence
\[
\mathbb P\bigl(n(S_n-G)\ge\rho'_Ts\bigr)
\le\frac3{10}\,2^{4/3}\left(e^{2^{1/3}}+\frac13e^{2^{-2/3}+2^{-1/3}}\right)
s^{-1/3}e^{-\kappa s^{2/3}},
\]
and the coefficient is less than $4$. The two ranges cover every $s>0$.
 
\end{proof}

\begin{proof}[Proof of \cref{thm:second_order_tail}(A)]
Conditioning successively on $\mathcal F_{n-1},\dots,\mathcal F_0$ in the two
assumptions, and using $\tau_n-1=\sum_{i=1}^nD_i$ and
$\Theta_n=\sum_{i=1}^n\Delta_i$, gives
\[
\E\exp(\lambda(\tau_n-1))\le\exp\left(\frac{\lambda^2\sigma_1^2}{2n}\right)
\qquad\text{and}\qquad
\E\exp(\lambda\Theta_n)\le\exp\left(\frac{\lambda^2\sigma_2^2}{2n^2}\right),
\qquad\lambda\in\mathbb R,
\]
so \cref{lem:second_order_sg_moment,lem:second_order_sg_T} apply.
The scale $\rho'_T$ in \cref{lem:second_order_sg_T} is the function $h(T)$ of
\cref{lem:optimal_T} with
\[
A=\sqrt n\,\sigma_1,\qquad B=\sigma_2,
\]
so it is minimal at $T=T_*$, where
\[
\rho'_{T_*}=\sigma_2\arcsinh\left(\frac{\sqrt n\,\sigma_1}{\sigma_2}\right).
\]
Taking $T=T_*$ and $s=t$ in \cref{lem:second_order_sg_T} gives the claim.
 
\end{proof}

\section{Proofs for statistics with bounded differences}
\label{app:bounded_differences}

\begingroup
\subsection{Exchangeable-pair construction}

We work under the assumptions and notation of
\cref{sec:bounded_differences}. Let $I$ be uniformly distributed on $\{1,\dots,n\}$,
independently of $\mathbf X$ and $\widetilde{\mathbf X}$,
and define
\[
\mathbf X':=\mathbf X^{(I)},
\qquad
S_n':=f_n(\mathbf X').
\]
Then $(\mathbf X,\mathbf X')$ is an exchangeable pair.

Let $\mathbf X^*=(X_1^*,\dots,X_n^*)$ be an independent
copy of $\mathbf X$, independent of
$(\mathbf X,\widetilde{\mathbf X},I)$.
Let $Z\sim\mathcal N(0,1)$ be independent of
$(\mathbf X,\widetilde{\mathbf X},\mathbf X^*,I)$.

To construct $F$, let $(I_k)_{k\ge1}$ be an i.i.d.\
sequence of uniform random variables on $\{1,\dots,n\}$.
For every $k\ge1$ and $i\in\{1,\dots,n\}$,
let $\widetilde X_i^{\,k}$ be an independent copy of $X_i$.
Assume that all these random variables are mutually
independent and independent of
$(\mathbf X,\widetilde{\mathbf X},\mathbf X^*,I,Z)$.

We construct two coupled Markov chains
\[
(\mathbf X^k)_{k\ge0}
\qquad\text{and}\qquad
(\mathbf Y^k)_{k\ge0}
\]
with initial states
\[
\mathbf X^0=\mathbf X,
\qquad
\mathbf Y^0=\mathbf X'.
\]
At step $k\ge1$, the same coordinate $I_k$ in both
chains is replaced by the same fresh observation
$\widetilde X_{I_k}^{\,k}$:
\[
\mathbf X^k
=(\mathbf X^{k-1})^{I_k\leftarrow\widetilde X_{I_k}^{\,k}},
\qquad
\mathbf Y^k
=(\mathbf Y^{k-1})^{I_k\leftarrow\widetilde X_{I_k}^{\,k}}.
\]
We then define
\[
F(\mathbf x,\mathbf y)
:=
\sum_{k=0}^{\infty}
\E\left[
f_n(\mathbf X^k)-f_n(\mathbf Y^k)
\,\middle|\,
\mathbf X^0=\mathbf x,\,
\mathbf Y^0=\mathbf y
\right].
\]

Set
\[
\mathbf X^{*(i)}
:=\mathbf X^{i\leftarrow X_i^*},
\qquad
(\mathbf X')^{*(i)}
:=(\mathbf X')^{i\leftarrow X_i^*}.
\]
For a measurable function $H$ of the pair, define
\[
\Delta_i^*H(\mathbf X,\mathbf X')
:=
H(\mathbf X,\mathbf X')
-H(\mathbf X^{*(i)},(\mathbf X')^{*(i)}).
\]

\begin{lemma}\label{lem:F_properties}
With $F$ defined as above, the following facts hold.
\begin{enumerate}
\item[(i)]
\[
F(\mathbf X,\mathbf X')
=-F(\mathbf X',\mathbf X).
\]

\item[(ii)]
\[
\E\left[F(\mathbf X,\mathbf X')\mid\mathbf X\right]
=f_n(\mathbf X).
\]

\item[(iii)] For every $i\in\{1,\dots,n\}$,
\[
\left\|
F(\mathbf X,\mathbf X')\mathbf1_{\{I=i\}}
\right\|_\infty
\le n\|\Delta_i\|_\infty.
\]

\item[(iv)] For every $i\ne j$, on $\{I=i\}$,
\[
\left|\Delta_j^*F(\mathbf X,\mathbf X')\right|
\le\frac n2\|\Delta_{i,j}\|_\infty
\qquad\text{a.s.}
\]

\item[(v)]
\[
\E\left[
F(\mathbf X,\mathbf X')(S_n-S_n')
\right]=2.
\]

\item[(vi)] For every $i\in\{1,\dots,n\}$,
on $\{I=i\}$,
\[
\left|F(\mathbf X,\mathbf X')-n(S_n-S_n')\right|
\le
\frac n2\sum_{j\ne i}\|\Delta_{i,j}\|_\infty
\le\frac{n\Lambda_2}{2}
\qquad\text{a.s.}
\]

\item[(vii)]
\[
F(\mathbf X,\mathbf X')
=S_n-S_n'
+\frac1n\sum_{i\ne I}
\E\left[
F(\mathbf X^{*(i)},(\mathbf X')^{*(i)})
\,\middle|\,\mathbf X,\mathbf X',I
\right].
\]
\end{enumerate}
\end{lemma}

\begin{proof}
Parts (i)--(ii) follow from
\cite[Lemma~4.2]{Chatterjee2005}, and (iii) follows
from the bounded-differences example immediately
following that lemma.

To prove (iv), suppose that $I=i$ and $j\ne i$.
Using the same updates for the chains before and
after replacing $X_j$ by $X_j^*$, we have
\begin{align*}
&\left|\Delta_j^*F(\mathbf X,\mathbf X')\right|\\
&\quad\le
\sum_{k=0}^{\infty}
\left|
\Delta_j^*
\E\left[
f_n(\mathbf X^k)-f_n(\mathbf Y^k)
\,\middle|\,\mathbf X,\mathbf X',I=i
\right]
\right|.
\end{align*}
The alternating difference vanishes as soon as
either coordinate $i$ or coordinate $j$ is replaced,
and otherwise its absolute value is at most
$\|\Delta_{i,j}\|_\infty$. Hence
\[
\left|\Delta_j^*F(\mathbf X,\mathbf X')\right|
\le
\|\Delta_{i,j}\|_\infty
\sum_{k=0}^{\infty}\left(1-\frac2n\right)^k
=
\frac n2\|\Delta_{i,j}\|_\infty.
\]

By exchangeability and (i)--(ii),
\[
\E\left[F(\mathbf X,\mathbf X')(S_n-S_n')\right]
=
2\E\left[F(\mathbf X,\mathbf X')S_n\right]
=
2\E S_n^2=2,
\]
which proves (v).

For (vi), suppose again that $I=i$.
Before coordinate $i$ is replaced, each other
coordinate $j$ that has been replaced contributes
at most $\|\Delta_{i,j}\|_\infty$ to the change
in $f_n(\mathbf X^k)-f_n(\mathbf Y^k)$.
Consequently,
\begin{align*}
&\left|
\E\left[
f_n(\mathbf X^k)-f_n(\mathbf Y^k)
\,\middle|\,\mathbf X,\mathbf X',I=i
\right]
-\left(1-\frac1n\right)^k(S_n-S_n')
\right|\\
&\quad\le
\sum_{j\ne i}\|\Delta_{i,j}\|_\infty
\,\mathbb P\left(
i\notin\{I_1,\dots,I_k\},\
j\in\{I_1,\dots,I_k\}
\right)\\
&\quad=
\sum_{j\ne i}\|\Delta_{i,j}\|_\infty
\left[
\left(1-\frac1n\right)^k
-\left(1-\frac2n\right)^k
\right].
\end{align*}
Summing over $k$ gives
\begin{align*}
\left|F(\mathbf X,\mathbf X')-n(S_n-S_n')\right|
&\le
\sum_{j\ne i}\|\Delta_{i,j}\|_\infty
\left(n-\frac n2\right)\\
&=
\frac n2\sum_{j\ne i}\|\Delta_{i,j}\|_\infty
\le\frac{n\Lambda_2}{2}.
\end{align*}

Finally, to prove (vii), note that
\begin{align*}
F(\mathbf X,\mathbf X')
={}&S_n-S_n'\\
&+\sum_{k=1}^{\infty}
\E\left[
f_n(\mathbf X^k)-f_n(\mathbf Y^k)
\,\middle|\,\mathbf X,\mathbf X',I
\right].
\end{align*}
If $I_1=I$, the two chains agree from the first
step onwards, so
\[
\E\left[
\sum_{k=1}^{\infty}
\bigl(f_n(\mathbf X^k)-f_n(\mathbf Y^k)\bigr)
\,\middle|\,\mathbf X,\mathbf X',I,\ I_1=I
\right]=0.
\]
If $I_1=i\ne I$, the Markov property gives
\begin{align*}
&\E\left[
\sum_{k=1}^{\infty}
\bigl(f_n(\mathbf X^k)-f_n(\mathbf Y^k)\bigr)
\,\middle|\,\mathbf X,\mathbf X',I,\ I_1=i
\right]\\
&\quad=
\E\left[
F(\mathbf X^{*(i)},(\mathbf X')^{*(i)})
\,\middle|\,\mathbf X,\mathbf X',I
\right].
\end{align*}
Averaging over $I_1$ proves (vii).
\end{proof}

\begin{lemma}\label{lem:H_bound}
We have
\[
\E\left|F(\mathbf X,\mathbf X')(S_n-S_n')\right|
\le\widetilde\Lambda_1:=
\min\Bigl\{\Lambda_1,\
2\sqrt{1+\frac{n\Lambda_2^2}{32(n-1)}}\Bigr\}.
\]
\end{lemma}

\begin{proof}
By {\cref{lem:F_properties}},
\[
\mathbb E\left[
F(\mathbf X,\mathbf X')(S_n-S_n')
\right]=2.
\]
By {\cref{lem:F_properties}} we also get that
\[
F(\mathbf X,\mathbf X')
=
S_n-S_n'
+\frac1n\sum_{i\ne I}
\mathbb E\left[
F(\mathbf X^{*(i)},(\mathbf X')^{*(i)})
\,\middle|\,\mathbf X,\mathbf X',I
\right].
\]

Rearranging, we obtain
\begin{equation}
n(S_n-S_n')
=
F(\mathbf X,\mathbf X')
+\sum_{i\ne I}
\mathbb E\left[
\Delta_i^*F(\mathbf X,\mathbf X')
\,\middle|\,\mathbf X,\mathbf X',I
\right].
\label{eq:chouix-recursion}
\end{equation}
 Now notice that $$\mathbb E\left[\mathbf1_{\{I\ne i\}}
\Delta_i^*F(\mathbf X,\mathbf X')F(\mathbf X,\mathbf X')
\right]=-\mathbb E\left[\mathbf1_{\{I\ne i\}}
\Delta_i^*F(\mathbf X,\mathbf X')F(\mathbf X^{*(i)},{\mathbf X'}^{*(i)})
\right]$$

Hence \cref{eq:chouix-recursion}
gives us \begin{align}
\mathbb E F(\mathbf X,\mathbf X')^2
&=
2n-\frac12\sum_{i=1}^n
\mathbb E\left[
\mathbf1_{\{I\ne i\}}
\bigl(\Delta_i^*F(\mathbf X,\mathbf X')\bigr)^2
\right],
\label{eq:chouix-F-square}
\end{align}
Similarly, we observe that \begin{align}
n\mathbb E(S_n-S_n')^2
&=
2+\frac12\sum_{i=1}^n
\mathbb E\left[
\mathbf1_{\{I\ne i\}}
\Delta_i^*F(\mathbf X,\mathbf X')
\Delta_i^*(S_n-S_n')
\right].
\label{eq:chouix-cross}
\end{align}

In particular, $\mathbb EF(\mathbf X,\mathbf X')^2\le2n$.
Moreover, Cauchy--Schwarz implies
\[
4=\mathbb E\Big[F(\mathbf X,\mathbf X')(S_n-S_n')\Big]^2
\le
\mathbb EF(\mathbf X,\mathbf X')^2\,
\mathbb E(S_n-S_n')^2,
\]
and hence $\mathbb E(S_n-S_n')^2\ge2/n$.
Consequently,
\[
\left(\mathbb EF(\mathbf X,\mathbf X')^2-2n\right)
\left(\mathbb E(S_n-S_n')^2-\frac2n\right)
\le0.
\]
Expanding this inequality and substituting
\cref{eq:chouix-F-square}--\cref{eq:chouix-cross} yields
\begin{align*}
&\mathbb EF(\mathbf X,\mathbf X')^2\,
 \mathbb E(S_n-S_n')^2\\
&\quad\le
2n\mathbb E(S_n-S_n')^2
+\frac2n\mathbb EF(\mathbf X,\mathbf X')^2-4\\
&\quad=
4+\sum_{i=1}^n
\mathbb E\left[
\mathbf1_{\{I\ne i\}}
\left\{
\Delta_i^*F(\mathbf X,\mathbf X')
\Delta_i^*(S_n-S_n')
-\frac{\bigl(\Delta_i^*F(\mathbf X,\mathbf X')\bigr)^2}{n}
\right\}
\right]\\
&\quad\le
4+\frac n4\sum_{i=1}^n
\mathbb E\left[
\mathbf1_{\{I\ne i\}}
\bigl(\Delta_i^*(S_n-S_n')\bigr)^2
\right]\\&\quad=
4+\frac n4\sum_{i=1}^n
\sum_{{j\ne i}}\mathbb E\left[
\mathbf1_{\{I=j\}}
\bigl(\Delta_i^*(S_n-S_n')\bigr)^2
\right]\\
&\quad\overset{}{=}
4+\frac14\sum_{i\ne j}\mathbb E(\Delta_{i,j})^2
\\&\quad\overset{(a)}{\le}4+\frac18{\Lambda_2}^2\frac{n}{n-1} ,
\end{align*}
where, writing $\mathbf X_{-i}=(X_k)_{k\ne i}$,
(a) follows because, conditionally on $\mathbf X_{-i}$
and $\widetilde X_j$, the random variable
$f_n(\mathbf X)-f_n(\mathbf X^{(j)})$ has range
at most $\|\Delta_{i,j}\|_\infty$. Hence, according to {Popoviciu's inequality \cite{Popoviciu1935}}
\[
\begin{aligned}
\mathbb E(\Delta_{i,j})^2
&=
2\mathbb E\operatorname{Var}\left(
f_n(\mathbf X)-f_n(\mathbf X^{(j)})
\,\middle|\,\mathbf X_{-i},\widetilde X_j
\right)\\
&\le
\frac12\|\Delta_{i,j}\|_\infty^2
\le\frac{{\Lambda_2}^2}{2(n-1)^2}.
\end{aligned}
\]

Therefore, by one last application of Cauchy--Schwarz, we obtain \begin{align*}
&\mathbb E\Big|F(\mathbf X,\mathbf X')(S_n-S_n')\Big|\\
&\quad\le\sqrt{4+{\frac18}{\Lambda_2}^2\frac{n}{n-1} }.
\end{align*}
For the other bound, $\mathbb EF(\mathbf X,\mathbf X')^2\le2n$
directly gives
\[
\mathbb EF(\mathbf X,\mathbf X')^2\,
\mathbb E(S_n-S_n')^2
\le
2n\mathbb E(S_n-S_n')^2
=
2\sum_i\mathbb E(\Delta_i)^2.
\]

Finally, conditionally on $\mathbf X_{-i}$,
$f_n(\mathbf X)$ has essential range length at most
$\|\Delta_i\|_\infty$.
Hence by {Popoviciu's inequality \cite{Popoviciu1935}}
\[
\mathbb E(\Delta_i)^2
=
2\mathbb E\operatorname{Var}
\bigl(f_n(\mathbf X)\mid\mathbf X_{-i}\bigr)
\le
\frac12\|\Delta_i\|_\infty^2
\le\frac{{\Lambda_1}^2}{2n}.
\]Hence Cauchy--Schwarz gives the desired result.

\end{proof}

\begin{lemma}\label{lem:unrevealed}
For $0\le i\le n$, let
$\mathcal H_i:=\sigma(Z,X_1,\dots,X_i)$.
For $1\le i<j\le n$,
\begin{align*}
&\E\left[
\left|\Delta_i^*\left\{
F(\mathbf X,\mathbf X')(S_n-S_n')
\right\}\right|
\,\middle|\,\mathcal H_i\vee\sigma(X_i^*),I=j
\right]\\
&\quad\le
\frac{3n}{4}
\|\Delta_j\|_\infty\|\Delta_{i,j}\|_\infty
\le
\frac{3\sqrt n\,\Lambda_1\Lambda_2}{4(n-1)}.
\end{align*}
\end{lemma}

\begin{proof}
First remark that
\begin{align*}
&\Delta_i^*\left\{
F(\mathbf X,\mathbf X')(S_n-S_n')
\right\}\\
&\quad=
\bigl(\Delta_i^*F(\mathbf X,\mathbf X')\bigr)
(S_n-S_n')\\
&\qquad+
F(\mathbf X^{*(i)},(\mathbf X')^{*(i)})
\Delta_i^*(S_n-S_n').
\end{align*}
Therefore, by the triangle inequality and conditional
Cauchy--Schwarz inequality,
\begin{align*}
&\E\left[
\left|\Delta_i^*\left\{
F(\mathbf X,\mathbf X')(S_n-S_n')
\right\}\right|
\,\middle|\,(X_k)_{k\ne j},X_i^*,I=j
\right]\\
&\quad\le
\left(
\E\left[
\bigl(\Delta_i^*F(\mathbf X,\mathbf X')\bigr)^2
\,\middle|\,(X_k)_{k\ne j},X_i^*,I=j
\right]
\right)^{1/2}\\
&\qquad\quad\times
\left(
\E\left[
(S_n-S_n')^2
\,\middle|\,(X_k)_{k\ne j},X_i^*,I=j
\right]
\right)^{1/2}\\
&\qquad+
\left(
\E\left[
F(\mathbf X^{*(i)},(\mathbf X')^{*(i)})^2
\,\middle|\,(X_k)_{k\ne j},X_i^*,I=j
\right]
\right)^{1/2}\\
&\qquad\quad\times
\left(
\E\left[
\bigl(\Delta_i^*(S_n-S_n')\bigr)^2
\,\middle|\,(X_k)_{k\ne j},X_i^*,I=j
\right]
\right)^{1/2}.
\end{align*}
Recall that, for independent copies $U,U'$ and
a bounded measurable function $h$,
\[
\E\bigl[(h(U)-h(U'))^2\bigr]
=2\Var(h(U))
\le\frac12
\bigl(\operatorname*{ess\,sup}h(U)
-\operatorname*{ess\,inf}h(U)\bigr)^2,
\]
by Popoviciu's inequality \cite{Popoviciu1935}.

The representation in
\cite[Lemma~4.1]{Chatterjee2005} gives
$F(\mathbf x,\mathbf y)=g(\mathbf x)-g(\mathbf y)$
for a measurable function $g$.
Conditionally on $(X_k)_{k\ne j},X_i^*$ and $I=j$,
the variables $X_j,\widetilde X_j$ are independent
copies. Each of
\[
\Delta_i^*F(\mathbf X,\mathbf X'),\qquad
S_n-S_n',\qquad
F(\mathbf X^{*(i)},(\mathbf X')^{*(i)}),\qquad
\Delta_i^*(S_n-S_n')
\]
is therefore of the form $h(X_j)-h(\widetilde X_j)$.
By \cref{lem:F_properties}(iii)--(iv) and the
definitions of the differences, the corresponding
functions $h$ have essential range lengths at most
\[
\frac n2\|\Delta_{i,j}\|_\infty,\qquad
\|\Delta_j\|_\infty,\qquad
n\|\Delta_j\|_\infty,\qquad
\|\Delta_{i,j}\|_\infty,
\]
respectively. Hence
\begin{align*}
&\E\left[
\left|\Delta_i^*\left\{
F(\mathbf X,\mathbf X')(S_n-S_n')
\right\}\right|
\,\middle|\,(X_k)_{k\ne j},X_i^*,I=j
\right]\\
&\quad\le
\frac12\left(
\frac n2\|\Delta_{i,j}\|_\infty
\|\Delta_j\|_\infty
+
n\|\Delta_j\|_\infty
\|\Delta_{i,j}\|_\infty
\right)\\
&\quad=
\frac{3n}{4}
\|\Delta_j\|_\infty\|\Delta_{i,j}\|_\infty.
\end{align*}
Since $j>i$ and $Z$ is independent, taking conditional
expectations given
$\mathcal H_i\vee\sigma(X_i^*)$ and $I=j$
proves the result.
\end{proof}

\subsection{Bounds along the Gaussian interpolation}

\begin{lemma}\label{lem:tanh_identity}
For $t>0$, let
$q_t:=e^{-t}/\sqrt{1-e^{-2t}}$.
Let $(\mathbf X,\mathbf X')$ be an exchangeable pair,
and let $F$ be an antisymmetric function such that
\[
\E\left[F(\mathbf X,\mathbf X')\mid\mathbf X\right]=S_n.
\]
For every odd integer $k\ge1$, we have
\begin{align*}
&\E\left[
F(\mathbf X,\mathbf X')(S_n-S_n')^{k-1}
\,\middle|\,X_t
\right]\\
&\quad=
\E\left[
F(\mathbf X,\mathbf X')(S_n-S_n')^{k-1}
\tanh\left(
\frac{q_tZ(S_n-S_n')}{2}
+\frac{q_t^2(S_n-S_n')^2}{4}
\right)
\,\middle|\,X_t
\right].
\end{align*}
\end{lemma}

\begin{proof}
Denote
\[
p_t(y,s):=
\frac1{\sqrt{1-e^{-2t}}}
\varphi\left(
\frac{y-e^{-t}s}{\sqrt{1-e^{-2t}}}
\right).
\]
For odd $k\ge1$, exchangeability of
$(\mathbf X,\mathbf X')$ and antisymmetry of $F$
give, for every $y\in\mathbb R$,
\begin{align}
&\E\left[
F(\mathbf X,\mathbf X')(S_n-S_n')^{k-1}
p_t(y,S_n)
\right]\notag\\
&\quad=
\frac12\E\left[
F(\mathbf X,\mathbf X')(S_n-S_n')^{k-1}
\bigl[p_t(y,S_n)-p_t(y,S_n')\bigr]
\right]\notag\\
&\quad=
\frac12\E\left[
F(\mathbf X,\mathbf X')(S_n-S_n')^{k-1}
\frac{p_t(y,S_n)-p_t(y,S_n')}
     {p_t(y,S_n)+p_t(y,S_n')}
\bigl[p_t(y,S_n)+p_t(y,S_n')\bigr]
\right]\notag\\
&\quad=
\E\left[
F(\mathbf X,\mathbf X')(S_n-S_n')^{k-1}
\frac{p_t(y,S_n)-p_t(y,S_n')}
     {p_t(y,S_n)+p_t(y,S_n')}
p_t(y,S_n)
\right].
\label{dian}
\end{align}
Now $p_t(y,S_n)$ is the conditional density of
$X_t$ given $(\mathbf X,\mathbf X')$.
Hence
\begin{align*}
&\E\left[
F(\mathbf X,\mathbf X')(S_n-S_n')^{k-1}
\,\middle|\,X_t=y
\right]\\
&\quad=
\frac{
\E\left[
F(\mathbf X,\mathbf X')(S_n-S_n')^{k-1}
p_t(y,S_n)
\right]}
{\E[p_t(y,S_n)]}\\
&\quad\overset{(a)}=
\E\left[
F(\mathbf X,\mathbf X')(S_n-S_n')^{k-1}
\frac{p_t(y,S_n)-p_t(y,S_n')}
     {p_t(y,S_n)+p_t(y,S_n')}
\,\middle|\,X_t=y
\right]\\
&\quad=
\E\left[
F(\mathbf X,\mathbf X')(S_n-S_n')^{k-1}
\tanh\left(
\frac{q_tZ(S_n-S_n')}{2}
+\frac{q_t^2(S_n-S_n')^2}{4}
\right)
\,\middle|\,X_t=y
\right],
\end{align*}
where (a) follows from \cref{dian}, and the last
equality uses
\[
\frac12\log\frac{p_t(X_t,S_n)}{p_t(X_t,S_n')}
=
\frac{q_tZ(S_n-S_n')}{2}
+\frac{q_t^2(S_n-S_n')^2}{4}.
\]
\end{proof}

\begin{corollary}
\label{lem:bd_score_bound}
For $t>0$, let
\[
q_t:=\frac{e^{-t}}{\sqrt{1-e^{-2t}}},
\qquad
\ell(t):=1-\sqrt{1-e^{-2t}},
\qquad
m(t):=\sqrt{1-e^{-2t}}-2+\frac1{\sqrt{1-e^{-2t}}}.
\]
Then, for all $T>0$, $x\ge0$ and $\gamma\in[0,1]$,
\[
\widetilde W_x(X_T,\mathcal N(0,1))
\le\int_T^\infty e^{-t}\Bigl\|\Bigl(\E[S_n-q_tZ\mid X_t]
-\frac{\gamma xq_t}{\ell(T)}-\frac{(1-\gamma)xq_t^3}{m(T)}\Bigr)_+\Bigr\|_2\,dt .
\]
\end{corollary}

\begin{proof}
Put
\[
w(t):=\gamma\frac{\ell(t)}{\ell(T)}+(1-\gamma)\frac{m(t)}{m(T)},
\qquad t\ge T .
\]
Differentiating gives $\ell'(t)=-e^{-t}q_t$ and $m'(t)=-e^{-t}q_t^3$. Hence
$w(T)=1$, $w(t)\to0$ as $t\to\infty$, and
\[
w'(t)=-e^{-t}\Bigl(\frac{\gamma q_t}{\ell(T)}+\frac{(1-\gamma)q_t^3}{m(T)}\Bigr).
\]
In particular, $w$ is decreasing, and the corollary follows from
\cref{lem:score_bound_main_paper} applied with $w$ in place of $f$.
\end{proof}

\begin{lemma}\label{lem:bd_score_t}
Let
$c_{n,i}:=\Lambda_1^2+
\frac{3\sqrt n\,\Lambda_1\Lambda_2}{2(n-1)}
\left(i-1+\frac{n-i}{2}\right)$.
{Let $T>0$, with $q_t,\ell,m$ as in
\cref{lem:bd_score_bound} and $\widetilde\Lambda_1$
as in \cref{lem:H_bound}.}
For every $x\ge0$, $\gamma\in[0,1]$, and $t\ge T$,
we have
\begin{align*}
&\left\|
\left(
\E[S_n-q_tZ\mid X_t]
-\frac{(1-\gamma)xq_t^3}{m(T)}
-\frac{\gamma xq_t}{\ell(T)}
\right)_+
\right\|_2
\\
&\le q_t\Bigg\|
\Bigg(
\frac{\Lambda_1^2q_t^2}{8n}
\Bigg[
2\max\left\{\frac23,\frac{(-Z)_+^3}{3}\right\}
+\frac{\widetilde\Lambda_1-2}{2}
\left(
\frac23+\max\left\{\frac23,\frac{|Z|^3}{3}\right\}
\right)
\Bigg]
\\
&\qquad+
\frac1n\sum_{i=1}^n\varepsilon_i
\max\Bigg\{
\frac Z2+\frac{\Lambda_1^2q_t^2}{8n}
\max\left\{\frac23,\frac{(-Z)_+^3}{3}\right\},
\;
-\frac Z2+\frac{\Lambda_1^2q_t^2}{8n}
\max\left\{\frac23,\frac{Z_+^3}{3}\right\}
\Bigg\}
\\
&\qquad-
\frac{(1-\gamma)xq_t^2}{m(T)}
-\frac{\gamma x}{\ell(T)}
\Bigg)_+
\Bigg\|_2,
\end{align*}
where $\varepsilon_1,\ldots,\varepsilon_n$ are mutually
independent and independent of $Z$, with
\[
\varepsilon_i
\sim
\frac13\delta_{-c_{n,i}/2}
+\frac23\operatorname{Unif}[-c_{n,i}/2,c_{n,i}],
\qquad i=1,\ldots,n.
\]
\end{lemma}

\begin{proof}
Using \cref{lem:tanh_identity} with $k=1$
{and with $k=3$ in the last equality},
we obtain that
\begin{align*}
&\E[S_n-q_tZ\mid X_t]
-q_t\E\left[
Z\left(
\frac12\E\left[
F(\mathbf X,\mathbf X')(S_n-S_n')
\,\middle|\,\mathbf X
\right]-1
\right)
\,\middle|\,X_t
\right]
\\
&=\E[S_n\mid X_t]
-q_t\E\left[
\frac Z2\E\left[
F(\mathbf X,\mathbf X')(S_n-S_n')
\,\middle|\,\mathbf X
\right]
\,\middle|\,X_t
\right]
\\
&=
\E\Bigg[
F(\mathbf X,\mathbf X')
\Bigg\{
\tanh\left(
\frac{q_tZ(S_n-S_n')}{2}
+\frac{q_t^2(S_n-S_n')^2}{4}
\right)
\\
&\hspace{30mm}
-\frac{q_tZ(S_n-S_n')}{2}
\Bigg\}
\,\Biggm|\,X_t
\Bigg]
\\
&=
\E\Bigg[
F(\mathbf X,\mathbf X')
\Bigg\{
\tanh\left(
\frac{q_tZ(S_n-S_n')}{2}
+\frac{q_t^2(S_n-S_n')^2}{4}
\right)
\\
&\hspace{30mm}
-\frac{q_tZ(S_n-S_n')}{2}
-\frac{q_t^2(S_n-S_n')^2}{4}
\Bigg\}
\,\Biggm|\,X_t
\Bigg]
\\
&\qquad+
\frac{q_t^2}{4}
\E\left[
F(\mathbf X,\mathbf X')(S_n-S_n')^2
\,\middle|\,X_t
\right]
\\
&=
\E\Bigg[
F(\mathbf X,\mathbf X')
\Bigg\{
\left(1+\frac{q_t^2(S_n-S_n')^2}{4}\right)
\tanh\left(
\frac{q_tZ(S_n-S_n')}{2}
+\frac{q_t^2(S_n-S_n')^2}{4}
\right)
\\
&\hspace{43mm}
-\frac{q_tZ(S_n-S_n')}{2}
-\frac{q_t^2(S_n-S_n')^2}{4}
\Bigg\}
\,\Biggm|\,X_t
\Bigg].
\end{align*}
{The remainder vanishes when $S_n=S_n'$.
In the following calculation, suppose that $S_n\ne S_n'$.}
When $F(\mathbf X,\mathbf X')(S_n-S_n')\ge0$,
applying \cref{lem:tanh_remainder} with
$r=q_t(S_n-S_n')$ and $z=Z$, we obtain
\begin{align*}
&F(\mathbf X,\mathbf X')
\Bigg[
\left(1+\frac{q_t^2(S_n-S_n')^2}{4}\right)
\\
&\qquad\times\tanh\left(
\frac{q_tZ(S_n-S_n')}{2}
+\frac{q_t^2(S_n-S_n')^2}{4}
\right)
\\
&\hspace{35mm}
-\frac{q_tZ(S_n-S_n')}{2}
-\frac{q_t^2(S_n-S_n')^2}{4}
\Bigg]
\\
&=
\frac{F(\mathbf X,\mathbf X')(S_n-S_n')^3}{8}
\frac8{(S_n-S_n')^3}
\Bigg[
\left(1+\frac{q_t^2(S_n-S_n')^2}{4}\right)
\\
&\qquad\times\tanh\left(
\frac{q_tZ(S_n-S_n')}{2}
+\frac{q_t^2(S_n-S_n')^2}{4}
\right)
\\
&\hspace{35mm}
-\frac{q_tZ(S_n-S_n')}{2}
-\frac{q_t^2(S_n-S_n')^2}{4}
\Bigg]
\\
&\le
\frac{{q_t^3}
F(\mathbf X,\mathbf X')(S_n-S_n')^3}{8}
\max\left\{\frac23,\frac{{(-Z)_+^3}}{3}\right\}.
\end{align*}
A similar inequality is obtained when
$F(\mathbf X,\mathbf X')(S_n-S_n')\le0$ by applying
\cref{lem:tanh_remainder} with $r=-q_t(S_n-S_n')$
and $z=-Z$. Therefore,
\begin{align*}
&F(\mathbf X,\mathbf X')
\Bigg[
\left(1+\frac{q_t^2(S_n-S_n')^2}{4}\right)
\tanh\left(
\frac{q_tZ(S_n-S_n')}{2}
+\frac{q_t^2(S_n-S_n')^2}{4}
\right)
\\
&\hspace{35mm}
-\frac{q_tZ(S_n-S_n')}{2}
-\frac{q_t^2(S_n-S_n')^2}{4}
\Bigg]
\\
&\le
\frac{q_t^3(S_n-S_n')^2}{8}
\Bigg[
\bigl(F(\mathbf X,\mathbf X')(S_n-S_n')\bigr)_+
\max\left\{\frac23,\frac{(-Z)_+^3}{3}\right\}
\\
&\hspace{35mm}+
\bigl(-F(\mathbf X,\mathbf X')(S_n-S_n')\bigr)_+
\max\left\{\frac23,\frac{Z_+^3}{3}\right\}
\Bigg]
\\
&\overset{(a)}{\le}
\frac{\Lambda_1^2q_t^3}{8n}
\Bigg[
\bigl(F(\mathbf X,\mathbf X')(S_n-S_n')\bigr)_+
\max\left\{\frac23,\frac{(-Z)_+^3}{3}\right\}
\\
&\hspace{35mm}+
\bigl(-F(\mathbf X,\mathbf X')(S_n-S_n')\bigr)_+
\max\left\{\frac23,\frac{Z_+^3}{3}\right\}
\Bigg],
\end{align*}
where in (a) we used $|S_n-S_n'|\le\Lambda_1/\sqrt n$.
Now $c=c_+-c_-$ for every $c\in\mathbb R$, and hence
\[
F(\mathbf X,\mathbf X')(S_n-S_n')
=
\bigl(F(\mathbf X,\mathbf X')(S_n-S_n')\bigr)_+
-
\bigl(F(\mathbf X,\mathbf X')(S_n-S_n')\bigr)_-.
\]
It follows that
\begin{align*}
&F(\mathbf X,\mathbf X')
\Bigg[
\left(1+\frac{q_t^2(S_n-S_n')^2}{4}\right)
\tanh\left(
\frac{q_tZ(S_n-S_n')}{2}
+\frac{q_t^2(S_n-S_n')^2}{4}
\right)
\\
&\hspace{25mm}
-\frac{q_tZ(S_n-S_n')}{2}
-\frac{q_t^2(S_n-S_n')^2}{4}
\Bigg]
+\frac{q_tZ}{2}
\bigl[F(\mathbf X,\mathbf X')(S_n-S_n')-2\bigr]
\\
&\le q_t\Bigg[
\left(
\frac Z2+\frac{\Lambda_1^2q_t^2}{8n}
\max\left\{\frac23,\frac{(-Z)_+^3}{3}\right\}
\right)
\bigl(F(\mathbf X,\mathbf X')(S_n-S_n')\bigr)_+
\\
&\hspace{17mm}+
\left(
-\frac Z2+\frac{\Lambda_1^2q_t^2}{8n}
\max\left\{\frac23,\frac{Z_+^3}{3}\right\}
\right)
\bigl(-F(\mathbf X,\mathbf X')(S_n-S_n')\bigr)_+
-Z\Bigg].
\end{align*}
We denote
\begin{align*}
B:={}&
\left(
\frac Z2+\frac{\Lambda_1^2q_t^2}{8n}
\max\left\{\frac23,\frac{(-Z)_+^3}{3}\right\}
\right)
\\
&\qquad\times
\Bigg\{
\E\left[
\bigl(F(\mathbf X,\mathbf X')(S_n-S_n')\bigr)_+
\,\middle|\,\mathbf X
\right]
-\E\left[
\bigl(F(\mathbf X,\mathbf X')(S_n-S_n')\bigr)_+
\right]
\Bigg\}
\\
&+
\left(
-\frac Z2+\frac{\Lambda_1^2q_t^2}{8n}
\max\left\{\frac23,\frac{Z_+^3}{3}\right\}
\right)
\\
&\qquad\times
\Bigg\{
\E\left[
\bigl(-F(\mathbf X,\mathbf X')(S_n-S_n')\bigr)_+
\,\middle|\,\mathbf X
\right]
-\E\left[
\bigl(-F(\mathbf X,\mathbf X')(S_n-S_n')\bigr)_+
\right]
\Bigg\}.
\end{align*}
Using Jensen's inequality, we obtain
\begin{align*}
&\left\|
\left(
\E[S_n-q_tZ\mid X_t]
-\frac{(1-\gamma)xq_t^3}{m(T)}
-\frac{\gamma xq_t}{\ell(T)}
\right)_+
\right\|_2
\\
&\le q_t\Bigg\|
\Bigg(
\left(
\frac Z2+\frac{\Lambda_1^2q_t^2}{8n}
\max\left\{\frac23,\frac{(-Z)_+^3}{3}\right\}
\right)
\E\left[
\bigl(F(\mathbf X,\mathbf X')(S_n-S_n')\bigr)_+
\,\middle|\,\mathbf X
\right]
\\
&\qquad+
\left(
-\frac Z2+\frac{\Lambda_1^2q_t^2}{8n}
\max\left\{\frac23,\frac{Z_+^3}{3}\right\}
\right)
\E\left[
\bigl(-F(\mathbf X,\mathbf X')(S_n-S_n')\bigr)_+
\,\middle|\,\mathbf X
\right]
-Z
\\
&\qquad-
\frac{(1-\gamma)xq_t^2}{m(T)}
-\frac{\gamma x}{\ell(T)}
\Bigg)_+\Bigg\|_2
\\
&\overset{(a)}{=}q_t\Bigg\|
\Bigg(
B+
\frac{\Lambda_1^2q_t^2}{8n}
\Bigg[
\max\left\{\frac23,\frac{(-Z)_+^3}{3}\right\}
\E\left[
\bigl(F(\mathbf X,\mathbf X')(S_n-S_n')\bigr)_+
\right]
\\
&\hspace{35mm}+
\max\left\{\frac23,\frac{Z_+^3}{3}\right\}
\E\left[
\bigl(-F(\mathbf X,\mathbf X')(S_n-S_n')\bigr)_+
\right]
\Bigg]
\\
&\qquad-
\frac{(1-\gamma)xq_t^2}{m(T)}
-\frac{\gamma x}{\ell(T)}
\Bigg)_+\Bigg\|_2,
\end{align*}
where (a) uses the definition of $B$ and the identity
\begin{align*}
&-Z
+\frac Z2\E\left[
\bigl(F(\mathbf X,\mathbf X')(S_n-S_n')\bigr)_+
\right]
-\frac Z2\E\left[
\bigl(-F(\mathbf X,\mathbf X')(S_n-S_n')\bigr)_+
\right]
\\
&=-Z+\frac Z2\E\left[
F(\mathbf X,\mathbf X')(S_n-S_n')
\right]
=0.
\end{align*}
We first bound
$\E[(F(\mathbf X,\mathbf X')(S_n-S_n'))_+]$
and $\E[(-F(\mathbf X,\mathbf X')(S_n-S_n'))_+]$.
Since $a_+=(|a|+a)/2$, we have
\begin{align*}
&\E\left[
\bigl(F(\mathbf X,\mathbf X')(S_n-S_n')\bigr)_+
\right]
\\
&\quad=
\frac{\E[|F(\mathbf X,\mathbf X')(S_n-S_n')|]+2}{2}
\\
&\quad=
2+\frac{\E[|F(\mathbf X,\mathbf X')(S_n-S_n')|]-2}{2},
\end{align*}
and
\[
\E\left[
\bigl(-F(\mathbf X,\mathbf X')(S_n-S_n')\bigr)_+
\right]
=
\frac{\E[|F(\mathbf X,\mathbf X')(S_n-S_n')|]-2}{2}.
\]
Moreover, one of $Z_+$ and $(-Z)_+$ is zero, while the
other equals $|Z|$. Consequently,
\[
\max\left\{\frac23,\frac{(-Z)_+^3}{3}\right\}
+\max\left\{\frac23,\frac{Z_+^3}{3}\right\}
=
\frac23+\max\left\{\frac23,\frac{|Z|^3}{3}\right\}.
\]
This implies
\begin{align*}
&\max\left\{\frac23,\frac{(-Z)_+^3}{3}\right\}
\E\left[
\bigl(F(\mathbf X,\mathbf X')(S_n-S_n')\bigr)_+
\right]
\\
&\quad+
\max\left\{\frac23,\frac{Z_+^3}{3}\right\}
\E\left[
\bigl(-F(\mathbf X,\mathbf X')(S_n-S_n')\bigr)_+
\right]
\\
&=
\max\left\{\frac23,\frac{(-Z)_+^3}{3}\right\}
\left(
2+\frac{\E[|F(\mathbf X,\mathbf X')(S_n-S_n')|]-2}{2}
\right)
\\
&\quad+
\max\left\{\frac23,\frac{Z_+^3}{3}\right\}
\frac{\E[|F(\mathbf X,\mathbf X')(S_n-S_n')|]-2}{2}
\\
&=
2\max\left\{\frac23,\frac{(-Z)_+^3}{3}\right\}
\\
&\quad+
\frac{\E[|F(\mathbf X,\mathbf X')(S_n-S_n')|]-2}{2}
\left(
\max\left\{\frac23,\frac{(-Z)_+^3}{3}\right\}
+\max\left\{\frac23,\frac{Z_+^3}{3}\right\}
\right)
\\
&=
2\max\left\{\frac23,\frac{(-Z)_+^3}{3}\right\}
\\
&\quad+
\frac{\E[|F(\mathbf X,\mathbf X')(S_n-S_n')|]-2}{2}
\left(
\frac23+\max\left\{\frac23,\frac{|Z|^3}{3}\right\}
\right)
\\
&\le
2\max\left\{\frac23,\frac{(-Z)_+^3}{3}\right\}
+\frac{\widetilde\Lambda_1-2}{2}
\left(
\frac23+\max\left\{\frac23,\frac{|Z|^3}{3}\right\}
\right),
\end{align*}
where the last inequality follows from \cref{lem:H_bound}.
Hence
\begin{align*}
&\left\|
\left(
\E[S_n-q_tZ\mid X_t]
-\frac{(1-\gamma)xq_t^3}{m(T)}
-\frac{\gamma xq_t}{\ell(T)}
\right)_+
\right\|_2
\\
&\le q_t\Bigg\|
\Bigg(
B+
\frac{\Lambda_1^2q_t^2}{8n}
\Bigg[
2\max\left\{\frac23,\frac{(-Z)_+^3}{3}\right\}
+\frac{\widetilde\Lambda_1-2}{2}
\left(
\frac23+\max\left\{\frac23,\frac{|Z|^3}{3}\right\}
\right)
\Bigg]
\\
&\qquad-
\frac{(1-\gamma)xq_t^2}{m(T)}
-\frac{\gamma x}{\ell(T)}
\Bigg)_+\Bigg\|_2.
\end{align*}
Moreover, using $a_+=(a+|a|)/2$ and
\cref{lem:F_properties}(v), we have
\begin{align*}
&\E\left[
\bigl(F(\mathbf X,\mathbf X')(S_n-S_n')\bigr)_+
\,\middle|\,\mathbf X
\right]
-\E\left[
\bigl(F(\mathbf X,\mathbf X')(S_n-S_n')\bigr)_+
\right]
\\
&=
\frac12\left(
\E\left[
F(\mathbf X,\mathbf X')(S_n-S_n')
\,\middle|\,\mathbf X
\right]-2
\right)
\\
&\quad+
\frac12\Bigg(
\E\left[
|F(\mathbf X,\mathbf X')(S_n-S_n')|
\,\middle|\,\mathbf X
\right]
-\E[|F(\mathbf X,\mathbf X')(S_n-S_n')|]
\Bigg),
\end{align*}
and similarly
\begin{align*}
&\E\left[
\bigl(-F(\mathbf X,\mathbf X')(S_n-S_n')\bigr)_+
\,\middle|\,\mathbf X
\right]
-\E\left[
\bigl(-F(\mathbf X,\mathbf X')(S_n-S_n')\bigr)_+
\right]
\\
&=
-\frac12\left(
\E\left[
F(\mathbf X,\mathbf X')(S_n-S_n')
\,\middle|\,\mathbf X
\right]-2
\right)
\\
&\quad+
\frac12\Bigg(
\E\left[
|F(\mathbf X,\mathbf X')(S_n-S_n')|
\,\middle|\,\mathbf X
\right]
-\E[|F(\mathbf X,\mathbf X')(S_n-S_n')|]
\Bigg).
\end{align*}
Thus
\begin{align*}
B={}&
\Bigg[
\frac Z2+\frac{\Lambda_1^2q_t^2}{16n}
\left(
\max\left\{\frac23,\frac{(-Z)_+^3}{3}\right\}
-\max\left\{\frac23,\frac{Z_+^3}{3}\right\}
\right)
\Bigg]
\\
&\qquad\times
\left(
\E\left[
F(\mathbf X,\mathbf X')(S_n-S_n')
\,\middle|\,\mathbf X
\right]-2
\right)
\\
&+
\frac{\Lambda_1^2q_t^2}{16n}
\left(
\frac23+\max\left\{\frac23,\frac{|Z|^3}{3}\right\}
\right)
\\
&\qquad\times
\Bigg(
\E\left[
|F(\mathbf X,\mathbf X')(S_n-S_n')|
\,\middle|\,\mathbf X
\right]
-\E[|F(\mathbf X,\mathbf X')(S_n-S_n')|]
\Bigg).
\end{align*}
To further bound this, introduce the filtration
$\mathcal F_i=\sigma(X_1,\ldots,X_i,Z)$, with
$\mathcal F_0=\sigma(Z)$, and define
\begin{align*}
D_i:={}&
\E\left[
F(\mathbf X,\mathbf X')(S_n-S_n')
\,\middle|\,\mathcal F_i
\right]
-\E\left[
F(\mathbf X,\mathbf X')(S_n-S_n')
\,\middle|\,\mathcal F_{i-1}
\right],
\\
E_i:={}&
\E\left[
|F(\mathbf X,\mathbf X')(S_n-S_n')|
\,\middle|\,\mathcal F_i
\right]
-\E\left[
|F(\mathbf X,\mathbf X')(S_n-S_n')|
\,\middle|\,\mathcal F_{i-1}
\right],
\\
B_i:={}&
\E[B\mid\mathcal F_i]-\E[B\mid\mathcal F_{i-1}].
\end{align*}
We then have
\begin{align*}
B&=\sum_{i=1}^nB_i,
\\
B_i&=
\Bigg[
\frac Z2+\frac{\Lambda_1^2q_t^2}{16n}
\left(
\max\left\{\frac23,\frac{(-Z)_+^3}{3}\right\}
-\max\left\{\frac23,\frac{Z_+^3}{3}\right\}
\right)
\Bigg]D_i
\\
&\quad+
\frac{\Lambda_1^2q_t^2}{16n}
\left(
\frac23+\max\left\{\frac23,\frac{|Z|^3}{3}\right\}
\right)E_i.
\end{align*}
Also,
$\E[B_i\mid\mathcal F_{i-1}]
=\E[D_i\mid\mathcal F_{i-1}]
=\E[E_i\mid\mathcal F_{i-1}]=0$.
Write
\begin{align*}
D_{i,j}:={}&
\frac1n\E\left[
F(\mathbf X,\mathbf X')(S_n-S_n')
\,\middle|\,\mathcal F_i,I=j
\right]
\\
&-
\frac1n\E\left[
F(\mathbf X,\mathbf X')(S_n-S_n')
\,\middle|\,\mathcal F_{i-1},I=j
\right],
\\
{E_{i,j}}:={}&
\frac1n\E\left[
|F(\mathbf X,\mathbf X')(S_n-S_n')|
\,\middle|\,\mathcal F_i,I=j
\right]
\\
&-
\frac1n\E\left[
|F(\mathbf X,\mathbf X')(S_n-S_n')|
\,\middle|\,\mathcal F_{i-1},I=j
\right].
\end{align*}
Then $D_i=\sum_jD_{i,j}$ and $E_i=\sum_jE_{i,j}$.
{For these functions, $\Delta_i^*$ denotes
replacement of $X_i$ by $X_i^*$. For $j\ne i$,}
\[
\Delta_i^*D_{i,j}
=
\frac1n\E\left[
\Delta_i^*\left\{
F(\mathbf X,\mathbf X')(S_n-S_n')
\right\}
\,\middle|\,\mathcal F_i,I=j,X_i^*
\right].
\]
Moreover, the reverse triangle inequality gives
\[
|\Delta_i^*E_{i,j}|
\le
\frac1n\E\left[
\left|
\Delta_i^*\left\{
F(\mathbf X,\mathbf X')(S_n-S_n')
\right\}
\right|
\,\middle|\,\mathcal F_i,I=j,X_i^*
\right].
\]
{Writing $\operatorname{range}(Y\mid\mathcal F)$
for the length of the conditional essential range
of $Y$, we obtain
\begin{align*}
\operatorname{range}(D_i\mid\mathcal F_{i-1})
&\le
\sum_{j=1}^n
\operatorname*{ess\,sup}
\bigl(|\Delta_i^*D_{i,j}|\mid\mathcal F_{i-1}\bigr),
\\
\operatorname{range}(E_i\mid\mathcal F_{i-1})
&\le
\sum_{j=1}^n
\operatorname*{ess\,sup}
\bigl(|\Delta_i^*E_{i,j}|\mid\mathcal F_{i-1}\bigr).
\end{align*}}
For $j\ne i$, on $\{I=j\}$,
\cref{lem:F_properties}(iv) gives
\[
|\Delta_i^*F(\mathbf X,\mathbf X')|
\le\frac n2\|\Delta_{i,j}\|_\infty.
\]
Indeed, the alternating coupled difference vanishes
as soon as either coordinate $i$ or coordinate $j$
is refreshed, and its absolute value before that
time is at most $\|\Delta_{i,j}\|_\infty$.
Consequently,
\begin{align*}
&\left|
\Delta_i^*\left\{
F(\mathbf X,\mathbf X')(S_n-S_n')
\right\}
\right|
\\
&\le
|\Delta_i^*F(\mathbf X,\mathbf X')|\,|S_n-S_n'|
+
\left|F(\mathbf X^{*(i)},(\mathbf X')^{*(i)})\right|
|\Delta_i^*(S_n-S_n')|
\\
&\le
\frac{3n}{2}
\|\Delta_j\|_\infty\|\Delta_{i,j}\|_\infty.
\end{align*}
Hence, if $j<i$,
\[
\max\{|\Delta_i^*D_{i,j}|,|\Delta_i^*E_{i,j}|\}
\le
\frac32\|\Delta_j\|_\infty\|\Delta_{i,j}\|_\infty.
\]
If $j>i$, \cref{lem:unrevealed} gives
\[
{
\max\{|\Delta_i^*D_{i,j}|,|\Delta_i^*E_{i,j}|\}
\le
\frac34\|\Delta_j\|_\infty\|\Delta_{i,j}\|_\infty.
}
\]
For $j=i$, first remark that
\[
F(\mathbf X,\mathbf X')
-F(\mathbf X^{*(i)},\mathbf X')
=
F(\mathbf X,\mathbf X^{*(i)}).
\]
{
With $(X_k)_{k\ne i}$ and $\widetilde X_i$ fixed,
the ranges of $F(\mathbf X,\mathbf X')$ and
$S_n-S_n'$ contain zero and have lengths at most
$n\|\Delta_i\|_\infty$ and $\|\Delta_i\|_\infty$.
For $a\le0\le b$ and $c\le0\le d$,
\[
\max\{ac,bd\}-\min\{ad,bc\}
\le(b-a)(d-c).
\]
Their product therefore has range length at most
$n\|\Delta_i\|_\infty^2$, as does its absolute value.
After averaging,
\[
\max\{|\Delta_i^*D_{i,i}|,|\Delta_i^*E_{i,i}|\}
\le\|\Delta_i\|_\infty^2.
\]
}
Summing over {$j=1,\ldots,n$} gives
\begin{align*}
&\max\{
\operatorname{range}(D_i\mid{\mathcal F_{i-1}}),
\operatorname{range}(E_i\mid{\mathcal F_{i-1}})
\}
\\
&\le
\|\Delta_i\|_\infty^2
+\frac32\sum_{j<i}
\|\Delta_j\|_\infty\|\Delta_{i,j}\|_\infty
{
+\frac34\sum_{j>i}
\|\Delta_j\|_\infty\|\Delta_{i,j}\|_\infty
}
\\
&\le
\frac{\Lambda_1^2}{n}
+\frac{3\Lambda_1\Lambda_2}{2\sqrt n(n-1)}
\left(i-1+\frac{n-i}{2}\right)
=\frac{c_{n,i}}n.
\end{align*}
Thus the conditional ranges of both $D_i$ and $E_i$
have length at most $c_{n,i}/n$. It follows that
\begin{align*}
&\operatorname{range}
(B_i\mid{\mathcal F_{i-1}})
\\
&\le
\frac{c_{n,i}}n
\Bigg\{
\left|
\frac Z2+\frac{\Lambda_1^2q_t^2}{16n}
\left(
\max\left\{\frac23,\frac{(-Z)_+^3}{3}\right\}
-\max\left\{\frac23,\frac{Z_+^3}{3}\right\}
\right)
\right|
\\
&\hspace{20mm}+
\frac{\Lambda_1^2q_t^2}{16n}
\left(
\max\left\{\frac23,\frac{(-Z)_+^3}{3}\right\}
+\max\left\{\frac23,\frac{Z_+^3}{3}\right\}
\right)
\Bigg\}
\\
&=
\frac{c_{n,i}}n
\max\Bigg\{
\frac Z2+\frac{\Lambda_1^2q_t^2}{8n}
\max\left\{\frac23,\frac{(-Z)_+^3}{3}\right\},
\;
-\frac Z2+\frac{\Lambda_1^2q_t^2}{8n}
\max\left\{\frac23,\frac{Z_+^3}{3}\right\}
\Bigg\}.
\end{align*}
Applying \cref{lem:atom_uniform}
{successively, conditionally on $Z$},
we obtain
\begin{align*}
&\left\|
\left(
\E[S_n-q_tZ\mid X_t]
-\frac{(1-\gamma)xq_t^3}{m(T)}
-\frac{\gamma xq_t}{\ell(T)}
\right)_+
\right\|_2
\\
&\le q_t\Bigg\|
\Bigg(
\frac{\Lambda_1^2q_t^2}{8n}
\Bigg[
2\max\left\{\frac23,\frac{(-Z)_+^3}{3}\right\}
+\frac{\widetilde\Lambda_1-2}{2}
\left(
\frac23+\max\left\{\frac23,\frac{|Z|^3}{3}\right\}
\right)
\Bigg]
\\
&\qquad+
\frac1n\sum_{i=1}^n\varepsilon_i
\max\Bigg\{
\frac Z2+\frac{\Lambda_1^2q_t^2}{8n}
\max\left\{\frac23,\frac{(-Z)_+^3}{3}\right\},
\;
-\frac Z2+\frac{\Lambda_1^2q_t^2}{8n}
\max\left\{\frac23,\frac{Z_+^3}{3}\right\}
\Bigg\}
\\
&\qquad-
\frac{(1-\gamma)xq_t^2}{m(T)}
-\frac{\gamma x}{\ell(T)}
\Bigg)_+
\Bigg\|_2,
\end{align*}
as claimed.
\end{proof}

\begin{lemma}\label{lem:bd_smoothed}
Let $\kappa>0$ and
$T=\frac12\log(1+\Lambda_1^2/(n\kappa^2))$.
Let $q_t,\ell,m$ be as in \cref{lem:bd_score_bound},
$\widetilde\Lambda_1$ as in \cref{lem:H_bound},
and $\varepsilon_1,\ldots,\varepsilon_n$ as in
\cref{lem:bd_score_t}.
For every $x\ge0$,
\[
\widetilde W_x(X_T,\mathcal N(0,1))
\le \omega^T_{\Lambda_1,\Lambda_2}(n,x),
\]
where
\[
\begin{aligned}
&\omega^T_{\Lambda_1,\Lambda_2}(n,x)
:=\inf_{\gamma\in[0,1]}
\Biggl\{
\left(\ell(T)-\frac{m(T)}{q_T^2}\right)
\left\|\left(
\frac{|Z|}{2n}\sum_{i=1}^n\varepsilon_i
-\frac{\gamma x}{\ell(T)}
\right)_+\right\|_2
\\
&\quad+\frac{m(T)}{q_T^2}
\Bigg\|\Bigg(
\frac{\kappa^2}{8}
\left[
2\max\left\{\frac23,\frac{(-Z)_+^3}{3}\right\}
+\frac{\widetilde\Lambda_1-2}{2}
\left(\frac23+\max\left\{\frac23,\frac{|Z|^3}{3}\right\}\right)
\right]
\\
&\qquad+
\frac1n\sum_{i=1}^n\varepsilon_i
\max\left\{
\frac Z2+\frac{\kappa^2}{8}
\max\left\{\frac23,\frac{(-Z)_+^3}{3}\right\},
-\frac Z2+\frac{\kappa^2}{8}
\max\left\{\frac23,\frac{Z_+^3}{3}\right\}
\right\}
\\
&\qquad-
\frac{(1-\gamma)xq_T^2}{m(T)}
-\frac{\gamma x}{\ell(T)}
\Bigg)_+\Bigg\|_2
\Biggr\}.
\end{aligned}
\]
\end{lemma}

\begin{proof}
{By \cref{lem:bd_score_bound}, it suffices to bound the integral on its right-hand side.}
We first remark that $x\mapsto x_+$ is convex and
$q_t^2\le q_T^2$.
\[
\mathbb E\left[\sum_{i=1}^n{\varepsilon}_i\,\middle|\,Z\right]=0.
\]
\begin{align*}
0\le{}&\max\Bigg\{
\frac Z2+\frac{{\Lambda_1}^2q_t^2}{8n}
\max\left\{\frac23,\frac{(-Z)_+^3}{3}\right\},\;
-\frac Z2+\frac{{\Lambda_1}^2q_t^2}{8n}
\max\left\{\frac23,\frac{Z_+^3}{3}\right\}
\Bigg\}
\\
\le{}&\left(1-\frac{q_t^2}{q_T^2}\right)\frac{|Z|}{2}
\\
&+\frac{q_t^2}{q_T^2}
\max\Bigg\{
\frac Z2+\frac{{\Lambda_1}^2q_T^2}{8n}
\max\left\{\frac23,\frac{(-Z)_+^3}{3}\right\},\;
-\frac Z2+\frac{{\Lambda_1}^2q_T^2}{8n}
\max\left\{\frac23,\frac{Z_+^3}{3}\right\}
\Bigg\}.
\end{align*}
{Conditionally on $Z$, the sum
$\sum_{i=1}^n\varepsilon_i$ is centered, so increasing
its nonnegative coefficient increases the expectation
of any convex function of that sum. Thus, by Jensen's
inequality and then Minkowski's inequality,}
\begin{align*}
&\Bigg\|\Bigg(
\frac{{\Lambda_1}^2q_t^2}{8n}
\Bigg[
2\max\left\{\frac23,\frac{(-Z)_+^3}{3}\right\}
+\frac{{\widetilde\Lambda_1}-2}{2}
\left(\frac23+\max\left\{\frac23,\frac{|Z|^3}{3}\right\}\right)
\Bigg]
\\
&\qquad+\frac1n\sum_{i=1}^n{\varepsilon}_i
\max\Bigg\{
\frac Z2+\frac{{\Lambda_1}^2q_t^2}{8n}
\max\left\{\frac23,\frac{(-Z)_+^3}{3}\right\},\;
-\frac Z2+\frac{{\Lambda_1}^2q_t^2}{8n}
\max\left\{\frac23,\frac{Z_+^3}{3}\right\}
\Bigg\}
\\
&\hspace{35mm}
-\frac{(1-\gamma)xq_t^2}{m(T)}
-\frac{\gamma x}{\ell(T)}
\Bigg)_+\Bigg\|_2
\\
&\overset{\mathrm{Jensen}}{\le}
\Bigg\|\Bigg(
\frac{{\Lambda_1}^2q_t^2}{8n}
\Bigg[
2\max\left\{\frac23,\frac{(-Z)_+^3}{3}\right\}
+\frac{{\widetilde\Lambda_1}-2}{2}
\left(\frac23+\max\left\{\frac23,\frac{|Z|^3}{3}\right\}\right)
\Bigg]
\\
&\qquad+\frac1n\sum_{i=1}^n{\varepsilon}_i
\Bigg[
\left(1-\frac{q_t^2}{q_T^2}\right)\frac{|Z|}{2}
\\
&\qquad\quad
+\frac{q_t^2}{q_T^2}
\max\Bigg\{
\frac Z2+\frac{{\Lambda_1}^2q_T^2}{8n}
\max\left\{\frac23,\frac{(-Z)_+^3}{3}\right\},\;
-\frac Z2+\frac{{\Lambda_1}^2q_T^2}{8n}
\max\left\{\frac23,\frac{Z_+^3}{3}\right\}
\Bigg\}
\Bigg]
\\
&\hspace{35mm}
-\frac{(1-\gamma)xq_t^2}{m(T)}
-\frac{\gamma x}{\ell(T)}
\Bigg)_+\Bigg\|_2
\\
&\le
\left(1-\frac{q_t^2}{q_T^2}\right)
\left\|\left(
\frac{|Z|}{2n}\sum_{i=1}^n{\varepsilon}_i
-\frac{\gamma x}{\ell(T)}
\right)_+\right\|_2
\\
&\qquad+\frac{q_t^2}{q_T^2}
\Bigg\|\Bigg(
\frac{{\Lambda_1}^2q_T^2}{8n}
\Bigg[
2\max\left\{\frac23,\frac{(-Z)_+^3}{3}\right\}
+\frac{{\widetilde\Lambda_1}-2}{2}
\left(\frac23+\max\left\{\frac23,\frac{|Z|^3}{3}\right\}\right)
\Bigg]
\\
&\qquad+\frac1n\sum_{i=1}^n{\varepsilon}_i
\max\Bigg\{
\frac Z2+\frac{{\Lambda_1}^2q_T^2}{8n}
\max\left\{\frac23,\frac{(-Z)_+^3}{3}\right\},\;
-\frac Z2+\frac{{\Lambda_1}^2q_T^2}{8n}
\max\left\{\frac23,\frac{Z_+^3}{3}\right\}
\Bigg\}
\\
&\hspace{35mm}
-\frac{(1-\gamma)xq_T^2}{m(T)}
-\frac{\gamma x}{\ell(T)}
\Bigg)_+\Bigg\|_2.
\end{align*}
Moreover, we have that
\[
\int_T^\infty e^{-t}q_t\,dt=\ell(T),
\qquad
\int_T^\infty e^{-t}q_t^3\,dt=m(T).
\]
Hence, using {\cref{lem:bd_score_t}},
we obtain that
\begin{align*}
&\int_T^\infty e^{-t}
\left\|\left(
\mathbb E[S_n-q_tZ\mid X_t]
-\frac{\gamma xq_t}{\ell(T)}
-\frac{(1-\gamma)xq_t^3}{m(T)}
\right)_+\right\|_2\,dt
\\
&\le
\int_T^\infty e^{-t}q_t
\Bigg\|\Bigg(
\frac{{\Lambda_1}^2q_t^2}{8n}
\Bigg[
2\max\left\{\frac23,\frac{(-Z)_+^3}{3}\right\}
+\frac{{\widetilde\Lambda_1}-2}{2}
\left(\frac23+\max\left\{\frac23,\frac{|Z|^3}{3}\right\}\right)
\Bigg]
\\
&\qquad+\frac1n\sum_{i=1}^n{\varepsilon}_i
\max\Bigg\{
\frac Z2+\frac{{\Lambda_1}^2q_t^2}{8n}
\max\left\{\frac23,\frac{(-Z)_+^3}{3}\right\},\;
-\frac Z2+\frac{{\Lambda_1}^2q_t^2}{8n}
\max\left\{\frac23,\frac{Z_+^3}{3}\right\}
\Bigg\}
\\
&\hspace{35mm}
-\frac{(1-\gamma)xq_t^2}{m(T)}
-\frac{\gamma x}{\ell(T)}
\Bigg)_+\Bigg\|_2\,dt
\\
&\le
\left(\ell(T)-\frac{m(T)}{q_T^2}\right)
\left\|\left(
\frac{|Z|}{2n}\sum_{i=1}^n{\varepsilon}_i
-\frac{\gamma x}{\ell(T)}
\right)_+\right\|_2
\\
&\qquad+\frac{m(T)}{q_T^2}
\Bigg\|\Bigg(
\frac{{\Lambda_1}^2q_T^2}{8n}
\Bigg[
2\max\left\{\frac23,\frac{(-Z)_+^3}{3}\right\}
+\frac{{\widetilde\Lambda_1}-2}{2}
\left(\frac23+\max\left\{\frac23,\frac{|Z|^3}{3}\right\}\right)
\Bigg]
\\
&\qquad+\frac1n\sum_{i=1}^n{\varepsilon}_i
\max\Bigg\{
\frac Z2+\frac{{\Lambda_1}^2q_T^2}{8n}
\max\left\{\frac23,\frac{(-Z)_+^3}{3}\right\},\;
-\frac Z2+\frac{{\Lambda_1}^2q_T^2}{8n}
\max\left\{\frac23,\frac{Z_+^3}{3}\right\}
\Bigg\}
\\
&\hspace{35mm}
-\frac{(1-\gamma)xq_T^2}{m(T)}
-\frac{\gamma x}{\ell(T)}
\Bigg)_+\Bigg\|_2.
\end{align*}
Moreover, we note that
\[
\frac{{\Lambda_1}^2q_T^2}{n}=\kappa^2,
\]
which gives the claimed bound after taking the infimum over $\gamma\in[0,1]$.

\end{proof}

\subsection{The explicit coupling bound}

\begin{lemma}\label{lem:bd_positive_parts}
Let $Z$ and $Z'$ be independent standard normal variables.
For all $x>0$, we have
\begin{equation}\label{eq:nonlinear-rho-cutoff}
\begin{aligned}
&\widetilde W_{8\rho_n x}(S_n,\mathcal N(0,1))
\\
&\quad\le
\left\|\left(
\rho_n\frac{Z^2+(Z')^2}{2}
-\frac{4\rho_n x}{2}
\right)_+\right\|_2
+
\left\|\left(
Z\sqrt{\frac{2\Lambda_1^2x}{n}
+\frac{2\pi\Lambda_1^6x^2}{n^2}}
-4\rho_n x
\right)_+\right\|_2
\\
&\qquad+
\Bigg\|\Bigg(
\frac{\Lambda_1\widetilde\Lambda_1}
     {8\sqrt{2x}\sqrt n}
\max\left\{\frac23,\frac{|Z|^3}{3}\right\}
\\
&\hspace{27mm}
+\frac{2\Lambda_1\sqrt{2x}\rho_n}{\sqrt n}|Z'|
\left(
\frac{|Z|}{2}
+\frac{1}{16x}
\max\left\{\frac23,\frac{|Z|^3}{3}\right\}
\right)
-2\rho_nx
\Bigg)_+\Bigg\|_2.
\end{aligned}
\end{equation}
\end{lemma}

\begin{proof}
First, observe that $\Lambda_1\ge2$ and
$2\le\widetilde\Lambda_1\le\Lambda_1$.
{Indeed, the Efron--Stein inequality
and the conditional range--variance bound give
\[
1=\Var S_n
\le\frac14\sum_{i=1}^n\|\Delta_i\|_\infty^2
\le\frac{\Lambda_1^2}{4},
\]
while \cref{lem:F_properties}(v) and
\cref{lem:H_bound} give
\[
2=\E[F(\mathbf X,\mathbf X')(S_n-S_n')]
\le\E|F(\mathbf X,\mathbf X')(S_n-S_n')|
\le\widetilde\Lambda_1\le\Lambda_1.
\]}
Fix $x>0$ and choose
\[
\kappa=(2x)^{-1/2},
\qquad
T=\frac12\log\left(1+\frac{2\Lambda_1^2x}{n}\right).
\]
Then $\Lambda_1^2q_T^2/n=\kappa^2$, and
\begin{equation}\label{eq:bd_smoothing_coefficients}
\begin{gathered}
0\le\frac{m(T)}{q_T^2}\le\ell(T)\le1,
\qquad
\frac{m(T)}{q_T^2}\le\Lambda_1\sqrt{\frac{2x}{n}},
\\
1-e^{-T}\le\sqrt{1-e^{-2T}}
\le\Lambda_1\sqrt{\frac{2x}{n}},
\qquad
1-e^{-T}\le\frac{\Lambda_1^2x}{n}.
\end{gathered}
\end{equation}
Moreover, by \cref{eq:shifted_triangle},
\[
\widetilde W_{8\rho_n x}(S_n,\mathcal N(0,1))
\le
\widetilde W_{4\rho_n x}(S_n,X_T)
+
\widetilde W_{4\rho_n x}(X_T,\mathcal N(0,1)).
\]
Apply \cref{lem:bd_smoothed} with cutoff
${4\rho_n x}$ and $\gamma=1/2$.
{Using
\cref{eq:bd_smoothing_coefficients} and conditional
convexity for the centered sum
$\sum_i\varepsilon_i$,}
we obtain
\begin{align*}
&\widetilde W_{4\rho_n x}(X_T,\mathcal N(0,1))
\\
&\quad\le
\left\|\left(
\frac{|Z|}{2n}\sum_{i=1}^n\varepsilon_i
-\frac{{4}\rho_n x}{2}
\right)_+\right\|_2
\\
&\qquad+
\Bigg\|\Bigg(
\frac{\Lambda_1}{8\sqrt{2xn}}
\Bigg[
2\max\left\{\frac23,\frac{(-Z)_+^3}{3}\right\}
\\
&\hspace{36mm}
+\frac{\widetilde\Lambda_1-2}{2}
\left(
\frac23+\max\left\{\frac23,\frac{|Z|^3}{3}\right\}
\right)
\Bigg]
\\
&\hspace{12mm}
+\frac{\Lambda_1\sqrt{2x}}{n^{3/2}}
\sum_{i=1}^n\varepsilon_i
\max\Bigg\{
\frac Z2+\frac{\kappa^2}{8}
\max\left\{\frac23,\frac{(-Z)_+^3}{3}\right\},
\\
&\hspace{66mm}
-\frac Z2+\frac{\kappa^2}{8}
\max\left\{\frac23,\frac{Z_+^3}{3}\right\}
\Bigg\}
-\frac{4\rho_n x}{2}
\Bigg)_+\Bigg\|_2.
\end{align*}
By \cref{lem:bd_gaussian_comparisons}, we obtain
\begin{align*}
&\left\|\left(
\frac{|Z|}{2n}\sum_{i=1}^n\varepsilon_i
-\frac{4\rho_n x}{2}
\right)_+\right\|_2
\\
&=
\left(
\E\left[
\E\left[
\left(
\frac{|Z|}{2n}\sum_{i=1}^n\varepsilon_i
-\frac{4\rho_n x}{2}
\right)_+^2
\,\middle|\,Z
\right]
\right]
\right)^{1/2}
\\
&\le
\left\|\left(
|Z|\rho_nZ'-\frac{4\rho_n x}{2}
\right)_+\right\|_2
\\
&=
\left\|\left(
Z\rho_nZ'-\frac{4\rho_n x}{2}
\right)_+\right\|_2
\\
&\le
\left\|\left(
\rho_n\frac{Z^2+(Z')^2}{2}
-\frac{4\rho_n x}{2}
\right)_+\right\|_2.
\end{align*}
Also,
\begin{align*}
&2\max\left\{\frac23,\frac{(-Z)_+^3}{3}\right\}
+\frac{\widetilde\Lambda_1-2}{2}
\left(
\frac23+\max\left\{\frac23,\frac{|Z|^3}{3}\right\}
\right)
\\
&\qquad\le
\widetilde\Lambda_1
\max\left\{\frac23,\frac{|Z|^3}{3}\right\}.
\end{align*}
For the other norm, apply
\cref{lem:bd_gaussian_comparisons} conditionally on $Z$
to replace $\frac1n\sum_{i=1}^n\varepsilon_i$
by $2\rho_nZ'$ inside the expectation of the squared
positive part. Then use $Z'\le|Z'|$ and
\begin{align*}
0&\le
\max\Bigg\{
\frac Z2+\frac{\kappa^2}{8}
\max\left\{\frac23,\frac{(-Z)_+^3}{3}\right\},
-\frac Z2+\frac{\kappa^2}{8}
\max\left\{\frac23,\frac{Z_+^3}{3}\right\}
\Bigg\}
\\
&\le
\frac{|Z|}{2}
+\frac1{16x}
\max\left\{\frac23,\frac{|Z|^3}{3}\right\}.
\end{align*}
Consequently,
\begin{align*}
&\widetilde W_{4\rho_n x}(X_T,\mathcal N(0,1))
\\
&\quad\le
\left\|\left(
\rho_n\frac{Z^2+(Z')^2}{2}
-\frac{4\rho_n x}{2}
\right)_+\right\|_2
\\
&\qquad+
\Bigg\|\Bigg(
\frac{\Lambda_1\widetilde\Lambda_1}
     {8\sqrt{2x}\sqrt n}
\max\left\{\frac23,\frac{|Z|^3}{3}\right\}
\\
&\hspace{27mm}
+\frac{2\Lambda_1\sqrt{2x}\rho_n}{\sqrt n}|Z'|
\left(
\frac{|Z|}{2}
+\frac1{16x}
\max\left\{\frac23,\frac{|Z|^3}{3}\right\}
\right)
-\frac{4\rho_n x}{2}
\Bigg)_+\Bigg\|_2.
\end{align*}
Finally, let $B_n\sim\operatorname{Bin}(n,1/2)$
be independent of $Z$.
By \cref{lem:bd_binomial,lem:bd_gaussian_comparisons},
conditionally on $Z$,
\begin{align*}
&\widetilde W_{4\rho_n x}(S_n,X_T)
\\
&\quad\le
\left\|\left(
S_n(1-e^{-T})+\sqrt{1-e^{-2T}}Z-4\rho_n x
\right)_+\right\|_2
\\
&\quad\le
\left\|\left(
\frac{\Lambda_1}{\sqrt n}(2B_n-n)(1-e^{-T})
+\sqrt{1-e^{-2T}}Z-4\rho_n x
\right)_+\right\|_2
\\
&\quad\le
\left\|\left(
\Lambda_1\sqrt{2\pi}(1-e^{-T})Z'
+\sqrt{1-e^{-2T}}Z-4\rho_n x
\right)_+\right\|_2
\\
&\quad=
\left\|\left(
Z\sqrt{2\pi\Lambda_1^2(1-e^{-T})^2+1-e^{-2T}}
-4\rho_n x
\right)_+\right\|_2
\\
&\quad\le
\left\|\left(
Z\sqrt{\frac{2\Lambda_1^2x}{n}
+\frac{2\pi\Lambda_1^6x^2}{n^2}}
-4\rho_n x
\right)_+\right\|_2.
\end{align*}
{In the first inequality, symmetry of the
independent Gaussian allows $-Z$ to be replaced by $Z$.
The Gaussian comparison is used with the larger
standard deviation $\sqrt{2n\pi}$, which follows
from \cref{lem:bd_gaussian_comparisons} by convexity.}
The last inequality follows from
\cref{eq:bd_smoothing_coefficients}.
Combining the two bounds proves the result.
\end{proof}

\begin{lemma}\label{lem:bounded_differences_W}
Assume that $0<\rho_n\le1/2$.
For every $1/2\le x\le1/(2\rho_n^2)$,
\begin{equation}\label{eq:nonlinear-positive-part}
\widetilde W_{8\rho_nx}(S_n,\mathcal N(0,1))^2
\le
64\rho_n^2\frac{e^{-x}}{\sqrt{\pi x}}.
\end{equation}
\end{lemma}

\begin{proof}
Using \cref{lem:bd_positive_parts}, we see that
\begin{align*}
&\widetilde W_{8\rho_nx}(S_n,\mathcal N(0,1))
\\
&\quad\le
\rho_n
\left\|\left(
\frac{Z^2+(Z')^2}{2}-2x
\right)_+\right\|_2
\\
&\qquad+
\left\|\left(
Z\sqrt{\frac{2\Lambda_1^2x}{n}
+\frac{2\pi\Lambda_1^6x^2}{n^2}}
-4\rho_nx
\right)_+\right\|_2
\\
&\qquad+
\Bigg\|\Bigg(
\frac{\Lambda_1\widetilde\Lambda_1}
     {8\sqrt{2x}\sqrt n}
\max\left\{\frac23,\frac{|Z|^3}{3}\right\}
\\
&\hspace{28mm}
+\frac{2\Lambda_1\sqrt{2x}\rho_n}{\sqrt n}|Z'|
\left(
\frac{|Z|}{2}
+\frac1{16x}
\max\left\{\frac23,\frac{|Z|^3}{3}\right\}
\right)
-2\rho_nx
\Bigg)_+\Bigg\|_2.
\end{align*}
Since $(Z^2+(Z')^2)/2$ has density $e^{-u}$
on $(0,\infty)$,
\[
\left\|\left(
\frac{Z^2+(Z')^2}{2}-2x
\right)_+\right\|_2
=
\sqrt2\,e^{-x}.
\]
Moreover, $\Lambda_1\ge2$ and
$\rho_n\ge\Lambda_1^2/\sqrt n$ imply
\[
\frac{\Lambda_1^2}{n}\le\frac{\rho_n^2}{4},
\qquad
\frac{\Lambda_1^6}{n^2}\le\frac{\rho_n^4}{4},
\qquad
\Lambda_1\sqrt{\frac{2x}{n}}
\le
\rho_n\sqrt{\frac x2}
\le\frac12.
\]
Consequently,
\begin{align*}
\frac{2\Lambda_1^2x}{n}
+\frac{2\pi\Lambda_1^6x^2}{n^2}
&\le
\rho_n^2x
\left(
\frac12+\frac{\pi}{2}\rho_n^2x
\right)
\\
&\le
\rho_n^2x
\left(
\frac12+\frac{\pi}{4}
\right)
<2\rho_n^2x.
\end{align*}
Therefore
\begin{align*}
&\left\|\left(
Z\sqrt{\frac{2\Lambda_1^2x}{n}
+\frac{2\pi\Lambda_1^6x^2}{n^2}}
-4\rho_nx
\right)_+\right\|_2
\\
&\qquad\le
\rho_n
\left\|\left(
\sqrt{2x}Z-4x
\right)_+\right\|_2
\\
&\qquad\le
\rho_n
\left\|\left(
\sqrt{2x}Z-2x
\right)_+\right\|_2.
\end{align*}
Using $\widetilde\Lambda_1\le\Lambda_1$ and the
preceding coefficient bounds, we also have
\begin{align*}
&\frac1{\rho_n}
\Bigg[
\frac{\Lambda_1\widetilde\Lambda_1}
     {8\sqrt{2x}\sqrt n}
\max\left\{\frac23,\frac{|Z|^3}{3}\right\}
\\
&\hspace{20mm}
+\frac{2\Lambda_1\sqrt{2x}\rho_n}{\sqrt n}|Z'|
\left(
\frac{|Z|}{2}
+\frac1{16x}
\max\left\{\frac23,\frac{|Z|^3}{3}\right\}
\right)
\Bigg]
\\
&\qquad\le
|ZZ'|
+
\left(
\frac1{8\sqrt{2x}}+\frac{|Z'|}{8x}
\right)
\max\left\{\frac23,\frac{|Z|^3}{3}\right\}
\\
&\qquad\le
\frac16
+\frac7{12}\bigl(Z^2+(Z')^2\bigr)
+\frac{\bigl(Z^2+(Z')^2\bigr)^2}{24x},
\end{align*}
{where the last inequality is
\cref{lem:bd_polynomial}.}
Since $x\ge1/2$,
\[
2x-\frac16
\ge\frac53x
\ge\frac{41}{25}x.
\]
It follows that
\begin{align*}
&\widetilde W_{8\rho_nx}(S_n,\mathcal N(0,1))
\\
&\quad\le
\sqrt2\,\rho_ne^{-x}
+
\rho_n
\left\|\left(
\sqrt{2x}Z-2x
\right)_+\right\|_2
\\
&\qquad+
\rho_n
\left\|\left(
\frac7{12}\bigl(Z^2+(Z')^2\bigr)
+\frac{\bigl(Z^2+(Z')^2\bigr)^2}{24x}
-\frac{41x}{25}
\right)_+\right\|_2.
\end{align*}
For every $y>0$,
\[
\E(Z-y)_+^2
=
\frac{e^{-y^2/2}}{\sqrt{2\pi}}
\int_0^\infty v^2e^{-yv-v^2/2}\,dv
\le
\frac{2e^{-y^2/2}}{\sqrt{2\pi}\,y^3}.
\]
Taking $y=\sqrt{2x}$ gives
\[
\left\|\left(
\sqrt{2x}Z-2x
\right)_+\right\|_2
\le
(\pi x)^{-1/4}e^{-x/2}.
\]
Since $(Z^2+(Z')^2)/2$ is exponential with mean one,
and
\[
\frac76u+\frac{u^2}{6x}-\frac{41x}{25}
\]
is increasing for $u\ge0$ and vanishes at $u=6x/5$,
we have
\begin{align*}
&\left\|\left(
\frac7{12}\bigl(Z^2+(Z')^2\bigr)
+\frac{\bigl(Z^2+(Z')^2\bigr)^2}{24x}
-\frac{41x}{25}
\right)_+\right\|_2^2
\\
&\qquad=
e^{-6x/5}
\int_0^\infty
\left(
\frac{47v}{30}+\frac{v^2}{6x}
\right)^2e^{-v}\,dv
\\
&\qquad=
e^{-6x/5}
\left(
\frac{2209}{450}
+\frac{47}{15x}
+\frac2{3x^2}
\right).
\end{align*}
For $x\ge1/2$,
\[
\frac{2209}{450}
+\frac{47}{15x}
+\frac2{3x^2}
\le
\frac{6229}{450}
<
\left(\frac{15}{4}\right)^2.
\]
Furthermore,
\[
\sqrt2\,(\pi x)^{1/4}e^{-x/2}
\le
\left(\frac{2\pi}{e}\right)^{1/4}
<
\frac54,
\]
and
\[
(\pi x)^{1/4}e^{-x/10}
\le
\left(\frac{5\pi}{2e}\right)^{1/4}
<
\frac43.
\]
Hence
\begin{align*}
\widetilde W_{8\rho_nx}(S_n,\mathcal N(0,1))
&\le
\rho_n(\pi x)^{-1/4}e^{-x/2}
\left(
\frac54+1+\frac43\frac{15}{4}
\right)
\\
&=
\frac{29}{4}\rho_n(\pi x)^{-1/4}e^{-x/2}
\\
&<
8\rho_n(\pi x)^{-1/4}e^{-x/2}.
\end{align*}
Squaring proves \cref{eq:nonlinear-positive-part}.
\end{proof}

\begin{proof}[Proof of \cref{thm:bounded_differences}]
For $1/2\le t\le1/(2\rho_n^2)$,
\begin{align*}
\mathbb P\left(
S_n-G\ge8\rho_n(t+1)
\right)
&=
\mathbb P\left(
S_n-G-8\rho_nt\ge8\rho_n
\right)
\\
&\le
\frac{
\E\left(S_n-G-8\rho_nt\right)_+^2
}{
64\rho_n^2
}
\\
&=
\frac{
\widetilde W_{8\rho_nt}(S_n,\mathcal N(0,1))^2
}{
64\rho_n^2
}
\\
&\le
\frac{e^{-t}}{\sqrt{\pi t}}.
\end{align*}
{The second equality follows from
\cref{lem:tail_reduction}, since $(S_n,G)$ is the
quantile coupling; the last inequality is
\cref{lem:bounded_differences_W}.}
\end{proof}

\subsection{Auxiliary inequalities}

\begin{lemma}\label{lem:tanh_remainder}
For every $z\in\mathbb R$ and $r\in\mathbb R\setminus\{0\}$,
\[
\frac8{r^3}\Bigl[\Bigl(1+\frac{r^2}4\Bigr)\tanh\Bigl(\frac{rz}2+\frac{r^2}4\Bigr)
-\frac{rz}2-\frac{r^2}4\Bigr]
\le\max\Bigl\{\frac23,\frac{(-z)_+^3}3\Bigr\}.
\]
\end{lemma}

\begin{proof}
For \(a>0\), define
\[
h_a(v):=\frac{(1+a^2)\tanh(av)-av}{a^3}.
\]
We first establish that, for every \(v\ge0\),
\begin{equation}
\label{eq:tanh-auxiliary-bounds}
-\frac{(v-a)_+^3}{3}\le h_a(v)\le\frac23.
\end{equation}
Differentiation shows that \(h_a\) attains its maximum on
\([0,\infty)\) at \(v=a^{-1}\operatorname{arsinh}(a)\). Thus
\[
\sup_{v\ge0}h_a(v)
=
\frac{a\sqrt{1+a^2}-\operatorname{arsinh}(a)}{a^3}
=
\frac{2}{a^3}\int_0^a\frac{s^2}{\sqrt{1+s^2}}\,ds
\le\frac23.
\]

To prove the lower bound, fix \(v\ge0\) and set
\(s=av\) and \(y=a(v-a)_+\). Then \(0\le y\le s\) and
\(s-y\le a^2\). The function
\[
F_y(w):=(1+w-y)\tanh w-w,\qquad w\ge y,
\]
is nondecreasing, since
\[
F_y'(w)
=
(1-\tanh w)
\bigl[(1+w-y)(1+\tanh w)-1\bigr]
\ge0.
\]
Consequently,
\begin{align*}
a^3h_a(v)
&=(1+a^2)\tanh s-s\\
&\ge F_y(s)
\ge F_y(y)
=\tanh y-y\\
&=-\int_0^y\tanh^2 w\,dw
\ge-\frac{y^3}{3}.
\end{align*}
Dividing by \(a^3\) yields
\cref{eq:tanh-auxiliary-bounds}.

Now set \(a=|r|/2\) and \(u=z+r/2\). By oddness of
\(\tanh\),
\[
\frac{8}{r^3}
\left[
\left(1+\frac{r^2}{4}\right)
\tanh\left(\frac{rz}{2}+\frac{r^2}{4}\right)
-\frac{rz}{2}-\frac{r^2}{4}
\right]
=h_a(u).
\]
If \(u\ge0\), \cref{eq:tanh-auxiliary-bounds} gives
\(h_a(u)\le2/3\). If \(u<0\), oddness of \(h_a\) and
the same inequality give
\[
h_a(u)
=-h_a(-u)
\le\frac{(-u-a)_+^3}{3}
=\frac{(-z-r/2-|r|/2)_+^3}{3}
\le\frac{(-z)_+^3}{3}.
\]
The result follows.
\end{proof}

\begin{lemma}\label{lem:atom_uniform}
Let $c>0$, let $Y$ be a centered random variable with values in an interval of
length at most $c$, and let
\[
\varepsilon\sim\frac13\,\delta_{-c/2}+\frac23\,\mathrm{Unif}[-c/2,c].
\]
Then, for every $v\in\mathbb R$,
\[
\E(Y-v)_+^2\le\E(\varepsilon-v)_+^2 .
\]
\end{lemma}

\begin{proof}
Let $a\in[0,c]$ be such that the support of $Y$ is contained
in $[-a,c-a]$. By convexity of $y\mapsto(y-v)_+^2$ and
the identity $\mathbb EY=0$,
\[
\mathbb E(Y-v)_+^2
\le
\frac{c-a}{c}(-a-v)_+^2
+\frac{a}{c}(c-a-v)_+^2.
\]
Maximizing the right-hand side over $a\in[0,c]$ gives
\[
\sup_{0\le a\le c}
\left\{
\frac{c-a}{c}(-a-v)_+^2
+\frac{a}{c}(c-a-v)_+^2
\right\}
=
\begin{cases}
v^2+c^2/4,&v\le-c/2,\\[1mm]
\dfrac{4(c-v)_+^3}{27c},&v\ge-c/2.
\end{cases}
\]
Indeed, the maximum is attained at $a=c/2$ when
$v\le-c/2$, and at $a=(c-v)/3$ when $-c/2\le v\le c$;
the expression vanishes when $v\ge c$.

On the other hand, direct integration gives
\begin{align*}
\mathbb E({\varepsilon}-v)_+^2
&=
\frac13(-c/2-v)_+^2
+\frac{4}{9c}\int_{-c/2}^{c}(y-v)_+^2\,dy\\
&=
\begin{cases}
v^2+c^2/4,&v\le-c/2,\\[1mm]
\dfrac{4(c-v)_+^3}{27c},&v\ge-c/2.
\end{cases}
\end{align*}
Combining these identities proves the assertion.
\end{proof}

\begin{lemma}\label{lem:bd_binomial}
If $B_n\sim\operatorname{Bin}(n,1/2)$, then, for every
$x\in\mathbb R$,
\[
\E(S_n-x)_+^2\le\E\Bigl(\frac{\Lambda_1}{\sqrt n}(2B_n-n)-x\Bigr)_+^2 .
\]
\end{lemma}

\begin{proof} Introduce the filtration $\mathcal{F}_i=\sigma(X_1,\dots,X_i)$ and
consider the Doob martingale differences
\[
D_i
=
\mathbb E[S_n\mid \mathcal{F}_i]
-
\mathbb E[S_n\mid  \mathcal{F}_{i-1}],
\qquad i=1,\ldots,n,
\]
Then
\[
S_n=\sum_{i=1}^nD_i,
\qquad
\mathbb E[D_i\mid{\mathcal F_{i-1}}]=0.
\]
Moreover we have that
\[
D_i=\mathbb E[\Delta_i\mid \mathcal{F}_i],
\qquad
|D_i|\le \frac{{\Lambda_1}}{\sqrt n}
\quad\text{almost surely}.
\]

For any finite convex function $\varphi:\mathbb R\to\mathbb R$, any $i\in \mathbb{N}$ and any $y\in \mathbb R$ we have
\begin{align*}
\varphi(y+D_i)
&\le
\left(\frac12-\frac{\sqrt n\,D_i}{2{\Lambda_1}}\right)
\varphi\left(y-\frac{{\Lambda_1}}{\sqrt n}\right)\\
&\quad+
\left(\frac12+\frac{\sqrt n\,D_i}{2{\Lambda_1}}\right)
\varphi\left(y+\frac{{\Lambda_1}}{\sqrt n}\right).
\end{align*}
Taking conditional expectations therefore gives
\begin{align*}
&\mathbb E\left[
\left(\sum_{i\le n-1}D_i+D_n-x\right)_+^2
\,\middle|\,\mathcal F_{n-1}\right]
\\
&\quad\le
\frac12\left(\sum_{i\le n-1}D_i-\frac{\Lambda_1}{\sqrt n}-x\right)_+^2
+\frac12\left(\sum_{i\le n-1}D_i+\frac{\Lambda_1}{\sqrt n}-x\right)_+^2.
\end{align*}

Applying this inequality
iteratively for $i=n-1,\ldots,1$ gives us the desired result.

\end{proof}

\begin{lemma}\label{lem:bd_gaussian_comparisons}
Let $\varepsilon_1,\ldots,\varepsilon_n$ be as in
\cref{lem:bd_score_t}, let $Z'$ be standard Gaussian,
and put
$\rho_n:=\Lambda_1^2/\sqrt n+\Lambda_1\Lambda_2$.
For every convex function $\phi$,
\begin{equation}\label{eq:bd_epsilon_comparison}
\E\phi\left(\frac1n\sum_{i=1}^n\varepsilon_i\right)
\le \E\phi(2\rho_nZ').
\end{equation}
Moreover, if $B_n\sim\operatorname{Bin}(n,1/2)$,
\[
\E\phi(2B_n-n)
\le
\E\phi\left(
{\sqrt{\frac{n\pi}{2}}}\,Z'
\right).
\]
\end{lemma}

\begin{proof}
First note that if $Y$ is any random variable such
that $\E Y=0$ and $|Y|\le b$, convexity gives
\[
\E\phi(Y)
\le \frac{\phi(-b)+\phi(b)}2
\overset{(a)}{\le}
\E\phi\left(\sqrt{\frac\pi2}\,bZ'\right),
\]
where (a) follows from Jensen's inequality and
\[
\E\left[
\sqrt{\frac\pi2}\,Z'
\,\middle|\,\operatorname{sgn}(Z')
\right]
=\operatorname{sgn}(Z').
\]
The random variables $\varepsilon_i$ are centered,
independent, and satisfy $|\varepsilon_i|\le c_{n,i}$.
Applying the comparison successively gives
\[
{
\E\phi\left(\frac1n\sum_{i=1}^n\varepsilon_i\right)
\le
\E\phi\left(
\frac{\sqrt{\pi/2}}{n}
\left(\sum_{i=1}^n c_{n,i}^2\right)^{1/2}Z'
\right).
}
\]
Now
\[
\frac{\sqrt{\pi/2}}{n}
\left(\sum_{i=1}^n c_{n,i}^2\right)^{1/2}
\le
\sqrt{\frac\pi2}
\left(
\frac{\Lambda_1^2}{\sqrt n}
+\frac32\Lambda_1\Lambda_2
\right)
\le2\rho_n.
\]
{Adding an independent centered Gaussian
and applying Jensen's inequality} therefore gives
\[
\E\phi\left(\frac1n\sum_{i=1}^n\varepsilon_i\right)
\le \E\phi(2\rho_nZ').
\]

Similarly, if $b_1,\ldots,b_n$ are independent
$\operatorname{Bernoulli}(1/2)$ variables, then
\[
{
2B_n-n=\sum_{i=1}^n(2b_i-1),
\qquad
\E\phi(2B_n-n)
\le
\E\phi\left(\sqrt{\frac{n\pi}{2}}\,Z'\right).
}
\]
\end{proof}

\begin{lemma}\label{lem:bd_polynomial}
For all $z,z'\in\mathbb R$ and $t\ge\frac12$,
\[
|zz'|
+\left(
\frac1{8\sqrt{2t}}+\frac{|z'|}{8t}
\right)
\max\left\{\frac23,\frac{|z|^3}{3}\right\}
\le
\frac16+\frac7{12}(z^2+z'^2)
+\frac{(z^2+z'^2)^2}{24t}.
\]
\end{lemma}

\begin{proof}
We have
\[
\max\left\{\frac23,\frac{|z|^3}{3}\right\}
\le\frac23+\frac{|z|^3}{3},
\]
and
\[
|zz'|\le\frac{z^2+z'^2}{2},
\qquad
\frac{|z|^3}{\sqrt{2t}}
\le\frac{z^2}{2}+\frac{z^4}{4t}.
\]
Since $t\ge1/2$,
\[
{
\frac{|z'|}{12t}
\le\frac{|z'|}{6}
\le\frac{1+z'^2}{12},
}
\qquad
|z'||z|^3\le\frac{3z^4+z'^4}{4}.
\]
Consequently,
\begin{align*}
&|zz'|
+\left(
\frac1{8\sqrt{2t}}+\frac{|z'|}{8t}
\right)
\max\left\{\frac23,\frac{|z|^3}{3}\right\}
\\
&\le
|zz'|+\frac1{12}
+\frac{|z|^3}{24\sqrt{2t}}
+\frac{|z'|}{12t}
+\frac{|z'||z|^3}{24t}
\\
&\le
\frac16+\frac{25}{48}z^2+\frac7{12}z'^2
+\frac{z^4}{24t}+\frac{z'^4}{96t}
\\
&\le
\frac16+\frac7{12}(z^2+z'^2)
+\frac{(z^2+z'^2)^2}{24t}.
\end{align*}
\end{proof}

\endgroup

\section{Efficient concentration inequalities and numerical comparisons}

\subsection{Proofs of the tail bounds}
\label{app:efficient_proofs}

\begin{proof}[Proof of \cref{thm:smoothed_tail}] 
The proof of \cref{thm:smoothed_quantile} gives,
for every $\alpha\in(0,1)$,
\[
\mathbb P(S_n\ge t)\ge\alpha
\quad\Longrightarrow\quad
u_{T,x}(t,\alpha)
\le\widetilde W_x(X_T,\mathcal N(0,1))^2.
\]
Consequently,
\[
u_{T,x}(t,\alpha)>
\widetilde W_x(X_T,\mathcal N(0,1))^2
\quad\Longrightarrow\quad
\mathbb P(S_n\ge t)<\alpha.
\]
Taking the infimum over these $\alpha$ gives the
assertion.

\end{proof}

\subsection{Comparison bounds with known variance}
\label{app:numerical_comparators}

We give the Maurer and projection--Cantelli bounds
used in \cref{sec:numerical_known_variance}.
Their application under our difference assumptions
is justified in \cref{lem:comparator_variances}.

For $V>0$, let
\[
B_{n,V}:=
\frac{(\Lambda_1^2+V)K-nV}{\Lambda_1\sqrt n},
\qquad
K\sim\operatorname{Bin}
\left(n,\frac{V}{\Lambda_1^2+V}\right),
\]
and define
\[
Q_{\mathrm B}(p;V):=
\inf_{a\in\mathbb R}
\left\{
a+\sqrt{\frac{\E(B_{n,V}-a)_+^2}{p}}
\right\},
\qquad p\in(0,1).
\]
By \cite[equation~(3.12)]{Bentkus2004},
$Q_{\mathrm B}(p;V)$ bounds the upper $p$-quantile
of a sum of $n$ independent centered variables,
each bounded above by $\Lambda_1/\sqrt n$,
provided that the variance of the sum is at most $V$.

For independent centered variables $Y_1,\dots,Y_n$
such that $Y_i\le\Lambda_1/\sqrt n$ almost surely
and $\sum_i\Var(Y_i)\le V$,
\cite[equation~(3.12)]{Bentkus2004} gives
\[
\mathbb P\left(\sum_{i=1}^nY_i\ge t\right)
\le
\inf_{a<t}
\frac{\E(B_{n,V}-a)_+^2}{(t-a)^2}.
\]
If $t>Q_{\mathrm B}(p;V)$, there exists $a<t$
such that
\[
a+\sqrt{\frac{\E(B_{n,V}-a)_+^2}{p}}<t,
\]
so the preceding probability is strictly less
than $p$. By the definition of the upper quantile,
\[
\overline F_{\sum_{i=1}^nY_i}^{-1}(p)
\le Q_{\mathrm B}(p;V).
\]

\paragraph*{Maurer bound}
Define
\[
L:=\log(1/\alpha),\qquad
j_n:=\Lambda_2\sqrt{\frac n{n-1}},
\]
and
\[
A_n:=\min\left\{
\frac{\Lambda_1^2}{4},\
1+\frac{j_n^2}{16}
\right\},
\qquad
c_n:=\frac{2\Lambda_1}{3\sqrt n}+j_n.
\]
The specialization of
\cite[Theorem~3]{Maurer2019} used here is
\[
\mathbb P(S_n\ge t)
\le
\exp\left\{-\frac{t^2}{2A_n+c_nt}\right\},
\qquad t>0.
\]
Its upper quantile bound is
\begin{equation}\label{eq:comparator_maurer}
\frac{c_nL}{2}
+\sqrt{2A_nL+\frac{c_n^2L^2}{4}}.
\end{equation}

\paragraph*{Projection--Cantelli bound}
For
\[
H_n:=\sum_{i=1}^n\E[S_n\mid X_i],
\qquad R_n:=S_n-H_n,
\]
we use the Bentkus bound
\cite[Theorem~2.2]{Bentkus2004} for $H_n$ with
total variance budget one, and Cantelli's inequality
for $R_n$ with variance bound
\[
v_n:=\min\left\{
1,\frac{n\Lambda_2^2}{16(n-1)}
\right\}.
\]
The resulting comparator is
\begin{equation}\label{eq:comparator_projection}
\inf_{0<\beta<\alpha}
\left\{
Q_{\mathrm B}(\alpha-\beta;1)
+\sqrt{\frac{v_n(1-\beta)}{\beta}}
\right\}.
\end{equation}

\begin{lemma}\label{lem:comparator_variances}
We have
\[
\E\sum_{i=1}^n
\Var(S_n\mid(X_j)_{j\ne i})
\le A_n,
\qquad
\Var(R_n)\le v_n.
\]
Moreover, the independent summands of $H_n$
are centered, bounded above by
$\Lambda_1/\sqrt n$, and have total variance
at most one.
\end{lemma}

\begin{proof}\
Use the orthogonal Hoeffding decomposition
\[
S_n=
\sum_{\varnothing\ne B\subseteq\{1,\dots,n\}}
f_B(\mathbf X_B),
\]
where each $f_B$ is centered in every argument.
Then
\[
\E\sum_i\Var(S_n\mid(X_j)_{j\ne i})
=
\sum_{B\ne\varnothing}|B|\E f_B^2,
\qquad
\Var(R_n)=\sum_{|B|\ge2}\E f_B^2.
\]
Write $\Delta_{i,j}$ for the second difference
in \cref{sec:bounded_differences}.
Orthogonality gives
\[
\sum_{i<j}\E(\Delta_{i,j})^2
=
4\sum_{B\ne\varnothing}
\binom{|B|}{2}\E f_B^2.
\]
Conditionally on $(X_k)_{k\ne i}$ and
$\widetilde X_j$, the second difference is
the difference of two independent copies
of a variable with range at most $\Lambda_2/(n-1)$.
Thus
\[
\E(\Delta_{i,j})^2
\le\frac{\Lambda_2^2}{2(n-1)^2},
\qquad
\frac14\sum_{i<j}\E(\Delta_{i,j})^2
\le\frac{n\Lambda_2^2}{16(n-1)}.
\]
Using
$|B|-1\le\binom{|B|}{2}$
and
$\mathbf1_{\{|B|\ge2\}}\le\binom{|B|}{2}$
proves the asserted interaction bounds.
The alternatives
\[
\E\sum_i\Var(S_n\mid(X_j)_{j\ne i})
\le \Lambda_1^2/4,
\qquad
\Var(R_n)\le1
\]
follow from Popoviciu's inequality and
orthogonality, respectively.

Finally, $\E[S_n\mid X_i]$ has mean zero
and range at most $\Lambda_1/\sqrt n$, so it is bounded
above by $\Lambda_1/\sqrt n$.
Its independence across $i$ and the bound
$\Var(H_n)\le1$ follow from the Hoeffding
decomposition.
\end{proof}

The expected conditional-variance bound gives
the stated specialization of
\cite[Theorem~3]{Maurer2019}, since its
interaction functional is at most $j_n$.
The remaining assertions justify the variance
and summand bounds used in the
projection--Cantelli comparator.

\subsection{Variance estimation}
\label{app:variance_estimation}
\begin{proof}[Proof of \cref{prop:estimated_variance}]

On $\{\widehat\sigma_L\le\sigma\le\widehat\sigma_U\}$,
\[
\sup_{\substack{
\widehat\sigma_L\le s\le\widehat\sigma_U\\s>0}}
s\,q_{\alpha-\delta}\left(
\frac{\Lambda_1}{s},\frac{\Lambda_2}{s}
\right)
\ge
\sigma q_{\alpha-\delta}\left(
\frac{\Lambda_1}{\sigma},\frac{\Lambda_2}{\sigma}
\right).
\]
Consequently,
\begin{align*}
&\mathbb P\left(
S_n>
\sup_{\substack{
\widehat\sigma_L\le s\le\widehat\sigma_U\\s>0}}
s\,q_{\alpha-\delta}\left(
\frac{\Lambda_1}{s},\frac{\Lambda_2}{s}
\right)\right)\\
&\qquad\le
\delta+
\mathbb P\left(
\frac{S_n}{\sigma}>
q_{\alpha-\delta}\left(
\frac{\Lambda_1}{\sigma},\frac{\Lambda_2}{\sigma}
\right)\right)
\le\delta+(\alpha-\delta)=\alpha,
\end{align*}
where the last inequality follows from
\cref{cor:computable_concentration} applied to
$S_n/\sigma$.
\end{proof}

For the numerical comparison, we also use Cantelli's
inequality before taking the supremum. Under the assumptions
of \cref{prop:estimated_variance},
\begin{equation}\label{eq:empirical_cantelli_refinement}
\mathbb P\left(
S_n>
\sup_{\widehat\sigma_L\le s\le\widehat\sigma_U,\ s>0}
s\min\left\{
q_{\alpha-\delta}\left(
\frac{\Lambda_1}{s},\frac{\Lambda_2}{s}
\right),
\sqrt{\frac{1-\alpha+\delta}{\alpha-\delta}}
\right\}
\right)\le\alpha.
\end{equation}
Indeed, Cantelli's inequality
\cite[p.~53]{Cantelli1928} gives
\[
\mathbb P\left(
S_n>\sigma\sqrt{\frac{1-\alpha+\delta}{\alpha-\delta}}
\right)\le\alpha-\delta.
\]
Both this threshold and
$\sigma q_{\alpha-\delta}(\Lambda_1/\sigma,\Lambda_2/\sigma)$
are deterministic, so their minimum also has tail probability
at most $\alpha-\delta$. The preceding proof then applies
unchanged. In the experiments we take $\widehat\sigma_L=0$;
the threshold in \cref{eq:empirical_cantelli_refinement}
is bounded above by
$\widehat\sigma_U\sqrt{(1-\alpha+\delta)/(\alpha-\delta)}$.

\subsection{A variance interval for symmetric statistics}
\label{app:score_interval}

We estimate the variance using the replacement
differences
$d_i=h_n(\mathbf X)-h_n(\mathbf X^{i\leftarrow0})$
and their centered sum of squares $\widehat v$,
defined in \cref{sec:unknown_variance}.
As there, we assume that $h_n$ is symmetric in its arguments.

\begin{lemma}\label{lem:score_interval}
Let $n\ge2$, let $X_1,\dots,X_n$ be i.i.d., and let
$h_n$ be symmetric in its arguments. Set
$f_n=h_n-\E h_n(\mathbf X)$.
Suppose that $h_n$ satisfies
\cref{eq:unnormalized_difference_bounds}.
Suppose that \(0\) belongs to the input space, and define $d_i$ and
$\widehat v$ as in \cref{sec:unknown_variance}.

For $\gamma,\eta\in(0,1)$, let $k_\eta$ be the upper
$\eta$-quantile of the unscaled two-sided 
Kolmogorov--Smirnov statistic for $n$ independent uniform
variables, and put
\[
e_\gamma
=\Lambda_2\sqrt{\frac{n y_\gamma}{8(n-1)}},
\qquad
y_\gamma-1-\log y_\gamma=2\log(1/\gamma),
\quad y_\gamma>1.
\]
Define the nonnegative endpoints $\widehat\sigma_L,\widehat\sigma_U$ by
\[
\begin{aligned}
\widehat\sigma_L^2
&=
\left[
(\sqrt{\widehat v}-e_\gamma)_+^2
-\Lambda_1^2k_\eta
\right]_+,\\
\widehat\sigma_U^2
&=
(\sqrt{\widehat v}+e_\gamma)^2
+\Lambda_1^2k_\eta
+\frac{n\Lambda_2^2}{16(n-1)}.
\end{aligned}
\]
Then
$\mathbb P(\widehat\sigma_L\le\sigma\le\widehat\sigma_U)
\ge1-\gamma-\eta$, where
$\sigma^2=\Var(f_n(\mathbf X))$.
The same conclusion holds with $\widehat\sigma_U$ replaced by
$\min\{\widehat\sigma_U,\Lambda_1/2\}$.
\end{lemma}

\begin{proof}
Let $g(x)=\E f_n(x,X_2,\dots,X_n)$ and
$\bar g=n^{-1}\sum_i g(X_i)$.
By orthogonality and \cref{lem:comparator_variances},
\begin{equation}\label{eq:score_projection_variance}
n\Var(g(X_1))
\le \sigma^2
\le n\Var(g(X_1))
+\frac{n\Lambda_2^2}{16(n-1)}.
\end{equation}
Since centering leaves differences unchanged,
$d_i=f_n(\mathbf X)-f_n(\mathbf X^{i\leftarrow 0})$.
Put $e_i=g(X_i)-d_i$ and $\bar e=n^{-1}\sum_i e_i$.
Then
\begin{equation}\label{eq:score_triangle}
\left|
\sqrt{\widehat v}
-\left(\sum_i(g(X_i)-\bar g)^2\right)^{1/2}
\right|
\le
\left(\sum_i(e_i-\bar e)^2\right)^{1/2},
\end{equation}
and
\[
\sum_i(e_i-\bar e)^2
=\frac1n\sum_{i<j}(e_i-e_j)^2.
\]

Fix $i\ne j$. By symmetry,
\[
\E[e_i-e_j\mid X_i,X_j]=b(X_i)-b(X_j),
\qquad
b(x):=g(x)-\E f_n(x,0,X_3,\dots,X_n).
\]
The second-difference bound gives
$|b(x)-b(y)|\le\Lambda_2/(n-1)$.
Conditional on $X_i,X_j$, each of the other $n-2$
coordinates changes $e_i-e_j$ by at most
$\Lambda_2/(n-1)$.
The bounded-differences exponential estimate
\cite{McDiarmid1989} and Hoeffding's lemma
\cite{Hoeffding1963} therefore give, for $\lambda\in\mathbb R$,
\begin{align*}
\E e^{\lambda(e_i-e_j)}
&\le
\exp\left\{
\frac{(n-2)\lambda^2\Lambda_2^2}{8(n-1)^2}
\right\}
\E e^{\lambda(b(X_i)-b(X_j))}\\
&\le
\exp\left\{
\frac{n\lambda^2\Lambda_2^2}{8(n-1)^2}
\right\}.
\end{align*}
For $\Lambda_2>0$, the identity
$e^{cy^2}=\E e^{\sqrt{2c}\,Gy}$,
$G\sim\mathcal N(0,1)$, implies
\[
\E e^{c(e_i-e_j)^2}
\le
\left(1-\frac{n\Lambda_2^2c}{2(n-1)^2}\right)^{-1/2},
\qquad
0<c<\frac{2(n-1)^2}{n\Lambda_2^2}.
\]
Hence, by Jensen's inequality,
\begin{align*}
\E\exp\left\{\lambda\sum_i(e_i-\bar e)^2\right\}
&\le
\binom n2^{-1}\sum_{i<j}
\E\exp\left\{\frac{\lambda(n-1)}2(e_i-e_j)^2\right\}\\
&\le
\left(1-\frac{n\Lambda_2^2\lambda}{4(n-1)}\right)^{-1/2},
\qquad
0<\lambda<\frac{4(n-1)}{n\Lambda_2^2}.
\end{align*}
Taking
$\lambda=\frac{4(n-1)}{n\Lambda_2^2}(1-y_\gamma^{-1})$
in Markov's inequality gives
\begin{equation}\label{eq:score_approximation_probability}
\mathbb P\left(\sum_i(e_i-\bar e)^2>e_\gamma^2\right)
\le
\sqrt{y_\gamma}\,e^{-(y_\gamma-1)/2}
=\gamma.
\end{equation}
For $\Lambda_2=0$, the exponential bound gives
$e_i=e_j$ almost surely, so
\cref{eq:score_approximation_probability} also holds.

The i.i.d.\ variables $g(X_i)$ lie in an interval of
length at most $\Lambda_1/\sqrt n$.
For distribution functions $F,\widehat F$ supported on
$[a,b]$, with means $\mu,\widehat\mu$,
\begin{align*}
|\Var(F)-\Var(\widehat F)|
&=
\left|\int_a^b
(2x-\mu-\widehat\mu)(\widehat F(x)-F(x))\,dx\right|\\
&\le (b-a)^2\|F-\widehat F\|_\infty.
\end{align*}
Applying this to the law and empirical distribution of
$g(X_i)$ gives, with probability at least $1-\eta$,
\begin{equation}\label{eq:score_sampling_probability}
\left|
n\Var(g(X_1))-\sum_i(g(X_i)-\bar g)^2
\right|
\le\Lambda_1^2k_\eta.
\end{equation}
Here the Kolmogorov--Smirnov bound follows by representing
the sample through independent uniform variables; continuity
of the law of $g(X_1)$ is not required.

By \cref{eq:score_triangle,eq:score_approximation_probability},
with probability at least $1-\gamma$,
\[
(\sqrt{\widehat v}-e_\gamma)_+^2
\le \sum_i(g(X_i)-\bar g)^2
\le(\sqrt{\widehat v}+e_\gamma)^2.
\]
Combining this with
\cref{eq:score_projection_variance,eq:score_sampling_probability}
gives $\widehat\sigma_L^2\le\sigma^2\le\widehat\sigma_U^2$
with probability at least $1-\gamma-\eta$.
The cap follows from the Efron--Stein bound
$\sigma^2\le\Lambda_1^2/4$.
\end{proof}

The upper endpoint can also be optimized over the allocation
of the error probability. This is the endpoint used in the
numerical comparison.

\begin{lemma}\label{lem:optimized_variance_upper}
Under the assumptions of \cref{lem:score_interval},
let $\delta\in(0,1)$ and define
\begin{equation}\label{eq:optimized_variance_upper}
\widehat\sigma_U^2
=
\min\left\{
\frac{\Lambda_1^2}{4},
\inf_{0<\gamma<\delta}
\left[
(\sqrt{\widehat v}+e_\gamma)^2
+\Lambda_1^2k_{\delta-\gamma}
+\frac{n\Lambda_2^2}{16(n-1)}
\right]
\right\}.
\end{equation}
Then $\mathbb P(\sigma\le\widehat\sigma_U)\ge1-\delta$.
\end{lemma}

\begin{proof}
For every fixed $\gamma\in(0,\delta)$,
\cref{lem:score_interval} gives
\[
\mathbb P\left(
\sigma^2>
(\sqrt{\widehat v}+e_\gamma)^2
+\Lambda_1^2k_{\delta-\gamma}
+\frac{n\Lambda_2^2}{16(n-1)}
\right)\le\delta.
\]
Each event in this display is of the form
$\{\widehat v<a\}$ for a deterministic $a$, or is empty.
They are therefore nested, and their union has probability
at most $\delta$. This proves the assertion for the infimum.
The cap follows from $\sigma^2\le\Lambda_1^2/4$.
\end{proof}

\subsection{Comparison bounds with estimated variance}
\label{app:empirical_comparators}

We now apply the two comparison bounds of
\cref{app:numerical_comparators} when the variance is unknown.
Throughout, $\Lambda_1,\Lambda_2$ satisfy
\cref{eq:unnormalized_difference_bounds}.
Fix $0<\delta<\alpha$ and use the upper endpoint
$\widehat\sigma_U$ of \cref{lem:optimized_variance_upper}.

The variance estimates in \cref{lem:comparator_variances}
hold in the original scale after rescaling by $\sigma$.
On $\{\sigma\le\widehat\sigma_U\}$,
we may replace $\sigma$ in these estimates by $\widehat\sigma_U$.
Since the thresholds in
\cref{eq:comparator_maurer,eq:comparator_projection}
are nondecreasing in their variance parameters, evaluating
them at level $\alpha-\delta$ gives two upper thresholds
on this same event. Their minimum therefore satisfies
the probability bound at level $\alpha$, by the argument
used to prove \cref{prop:estimated_variance}.
No further division of the confidence budget is needed.

\paragraph*{Maurer bound}
Maurer's inequality uses the variance proxy
\[
A=
\E\sum_{i=1}^n
\Var(S_n\mid(X_j)_{j\ne i}),
\]
rather than $\sigma^2$ itself.
By \cref{lem:comparator_variances},
$A\le\min\{\Lambda_1^2/4,\sigma^2+j_n^2/16\}$,
where $j_n=\Lambda_2\sqrt{n/(n-1)}$.
On the same confidence event, we may therefore use
$A_U=\min\{\Lambda_1^2/4,\widehat\sigma_U^2+j_n^2/16\}$.
With $c_n=2\Lambda_1/(3\sqrt n)+j_n$ and
$L=\log(1/(\alpha-\delta))$, the threshold is
\begin{equation}\label{eq:empirical_maurer}
\frac{c_nL}{2}
+\sqrt{2A_UL+\frac{c_n^2L^2}{4}}.
\end{equation}

\paragraph*{Projection--Cantelli bound}
The first-order projection has variance at most
$\sigma^2$, while the remainder has variance at most
$\min\{\sigma^2,n\Lambda_2^2/(16(n-1))\}$.
We consequently use $\widehat\sigma_U^2$ for the projection
and
$v_U=\min\{\widehat\sigma_U^2,n\Lambda_2^2/(16(n-1))\}$
for the remainder.
Allocating the remaining tail probability between
the two terms gives
\begin{equation}\label{eq:empirical_projection}
\inf_{0<\beta<\alpha-\delta}
\left\{
Q_{\mathrm B}(\alpha-\delta-\beta;\widehat\sigma_U^2)
+\sqrt{\frac{v_U(1-\beta)}{\beta}}
\right\}.
\end{equation}

\section{Proofs for the examples}
\label{app:examples}

\subsection{Leave-one-out softmax}
\label{app:softmax_bounds}

\begin{proof}[Proof of the bounds in \cref{ex:softmax}]
Centering does not change the differences, so it suffices
to consider $W_n$. Write $\lambda=\lambda_n$,
$Y_i=(X_{ij})_{j\ne r}$, and
\[
p_j(u)=
\frac{e^{-\lambda u_j}}
{\sum_{\ell\ne r}e^{-\lambda u_\ell}},
\qquad j\ne r.
\]
Throughout the proof, $\bar X^{(-i)}$ denotes the vector
of leave-one-out averages indexed by $j\ne r$.

Write $\langle a,b\rangle=\sum_{j\ne r}a_jb_j$.
For a direction $v$, put
$\widetilde v_j=v_j-\langle p(u),v\rangle$,
and denote differentiation in direction $v$ by
$\partial_v$. Differentiation and the chain rule give

\begin{align*}
\partial_vp_j
&=-\lambda p_j\widetilde v_j,\\
\partial_w\partial_vp_j
&=\lambda^2p_j
\bigl(
\widetilde w_j\widetilde v_j
-\langle p,\widetilde w\widetilde v\rangle
\bigr),\\
\partial_g\partial_w\partial_vp_j
&=-\lambda^3p_j\bigl(
\widetilde g_j\widetilde w_j\widetilde v_j
-\langle p,\widetilde g\widetilde w\widetilde v\rangle\\
&\hspace{32mm}
-\widetilde g_j\langle p,\widetilde w\widetilde v\rangle
-\widetilde w_j\langle p,\widetilde g\widetilde v\rangle
-\widetilde v_j\langle p,\widetilde g\widetilde w\rangle
\bigr).
\end{align*}
All quantities on the right are evaluated at $u$, and
products of vectors are coordinatewise. Since
$\langle p,\widetilde v^2\rangle\le\|v\|_\infty^2$
and $|\widetilde v_j|\le2\|v\|_\infty$,
Cauchy--Schwarz gives 

\begin{equation}\label{eq:softmax_derivatives}
\begin{aligned}
\|\partial_vp\|_1
&\le\lambda\|v\|_\infty,\\
\|\partial_w\partial_vp\|_1
&\le2\lambda^2\|w\|_\infty\|v\|_\infty,\\
\|\partial_g\partial_w\partial_vp\|_1
&\le7\lambda^3
\|g\|_\infty\|w\|_\infty\|v\|_\infty.
\end{aligned}
\end{equation}
For the last inequality, the first two terms contribute
at most $4\|g\|_\infty\|w\|_\infty\|v\|_\infty$,
and each of the remaining three contributes at most
$\|g\|_\infty\|w\|_\infty\|v\|_\infty$.

Also,
$\lambda(u_j-\min_{\ell\ne r}u_\ell)\le-\log p_j(u)$,
so
\begin{equation}\label{eq:softmax_entropy}
\lambda\left\langle p(u),
u-\min_{\ell\ne r}u_\ell\right\rangle
\le-\sum_{j\ne r}p_j(u)\log p_j(u)
\le\log(k-1).
\end{equation}
Every derivative of $p$ has coordinates summing to zero.
Subtracting $\min_{\ell\ne r}u_\ell$ from $u$ in the
inner products and using the derivative formulas therefore
gives
\[
\begin{aligned}
|\langle\partial_vp(u),u\rangle|
&\le2\|v\|_\infty\log(k-1),\\
|\langle\partial_w\partial_vp(u),u\rangle|
&\le5\lambda\|w\|_\infty\|v\|_\infty\log(k-1).
\end{aligned}
\]
We will also use
$|\langle d,y\rangle|\le\|d\|_1/2$
whenever $\sum_jd_j=0$ and $y\in[0,1]^{k-1}$.

For the first difference, replace $X_a$ by
$\widetilde X_a$ and put
$v=(\widetilde Y_a-Y_a)/(n-1)$ and
$U=\bar X^{(-a)}$.
The summand with index $a$ changes by at most $2$, whence
\[
\sqrt n\,|W_n(\mathbf X)-W_n(\mathbf X^{(a)})|
\le2+
\left|
\sum_{i\ne a}
\left\langle
p(\bar X^{(-i)}+v)-p(\bar X^{(-i)}),Y_i
\right\rangle
\right|.
\]
For $i\ne a$, we have
$\|v\|_\infty\le1/(n-1)$ and
$\|\bar X^{(-i)}-U\|_\infty\le1/(n-1)$.
By \cref{eq:softmax_derivatives},
\[
\begin{aligned}
&\bigl\|
p(\bar X^{(-i)}+v)-p(\bar X^{(-i)})
-p(U+v)+p(U)
\bigr\|_1\\
&\qquad\le
2\lambda^2\|v\|_\infty
\|\bar X^{(-i)}-U\|_\infty
\le\frac{2\lambda^2}{(n-1)^2}.
\end{aligned}
\]
Since $\sum_{i\ne a}Y_i=(n-1)U$, it follows that
\begin{align*}
&\left|
\sum_{i\ne a}
\left\langle
p(\bar X^{(-i)}+v)-p(\bar X^{(-i)}),Y_i
\right\rangle
\right|\\
&\qquad\le
\frac{\lambda^2}{n-1}
+(n-1)\left|
\int_0^1\langle\partial_vp(U+tv),U\rangle\,dt
\right|\\
&\qquad\le
\frac{\lambda^2}{n-1}
+2(n-1)\|v\|_\infty\log(k-1)
+(n-1)\lambda\|v\|_\infty^2\\
&\qquad\le2+2\log(k-1).
\end{align*}
Here the second inequality uses $U=(U+tv)-tv$,
and the last uses $1\le\lambda\le\sqrt{n-1}$.
Thus
$\Lambda_1\le4+2\log(k-1)\le4(1+\log(k-1))$.

For the second difference, replace also $X_b$, $b\ne a$,
and put $w=(\widetilde Y_b-Y_b)/(n-1)$.
The contribution from the summand with index $a$ has
absolute value at most
\[
\bigl\|p(\bar X^{(-a)}+w)-p(\bar X^{(-a)})\bigr\|_1
\|\widetilde Y_a-Y_a\|_\infty
\le\frac{\lambda}{n-1},
\]
and the same bound holds for index $b$.
When $n=2$, these are the only contributions, and the
claimed bound follows. Suppose now that $n\ge3$.

For $i\notin\{a,b\}$, the contribution to the second
difference of $\sqrt n\,W_n$ is
$-\langle d_i,Y_i\rangle$, where
\[
d_i=
\int_0^1\int_0^1
\partial_w\partial_vp(\bar X^{(-i)}+sv+tw)
\,ds\,dt.
\]
Put
\[
V=\frac1{n-2}\sum_{i\notin\{a,b\}}Y_i,
\qquad
d=\int_0^1\int_0^1
\partial_w\partial_vp(V+sv+tw)\,ds\,dt.
\]
For $i\notin\{a,b\}$,
\[
\bar X^{(-i)}-V
=\frac{Y_a+Y_b-Y_i-V}{n-1},
\qquad
\|\bar X^{(-i)}-V\|_\infty\le\frac2{n-1}.
\]
The third derivative bound in
\cref{eq:softmax_derivatives} therefore gives
\[
\|d_i-d\|_1
\le
7\lambda^3\|v\|_\infty\|w\|_\infty
\|\bar X^{(-i)}-V\|_\infty
\le\frac{14\lambda^3}{(n-1)^3}.
\]
Consequently,
\begin{align*}
\left|
\sum_{i\notin\{a,b\}}\langle d_i,Y_i\rangle
\right|
&\le
(n-2)|\langle d,V\rangle|
+\frac{7(n-2)\lambda^3}{(n-1)^3}\\
&\le
(n-2)|\langle d,V\rangle|
+\frac{7\lambda}{n-1}.
\end{align*}

For $z=V+sv+tw$, write $V=z-(sv+tw)$. The preceding
weighted derivative bound and
\cref{eq:softmax_derivatives} give
\begin{align*}
|\langle\partial_w\partial_vp(z),V\rangle|
&\le
5\lambda\|w\|_\infty\|v\|_\infty\log(k-1)\\
&\quad+
2\lambda^2\|w\|_\infty\|v\|_\infty
\bigl(\|v\|_\infty+\|w\|_\infty\bigr)\\
&\le
\frac{5\lambda\log(k-1)}{(n-1)^2}
+\frac{4\lambda^2}{(n-1)^3}.
\end{align*}
Integrating over $s,t\in[0,1]$ yields
\[
(n-2)|\langle d,V\rangle|
\le
\frac{(5\log(k-1)+4)\lambda}{n-1}.
\]
Adding the contributions gives
\[
\sqrt n\,|\Delta_{a,b}W_n|
\le
\frac{(13+5\log(k-1))\lambda}{n-1},
\]
and hence
\[
\Lambda_2
\le
\frac{(13+5\log(k-1))\lambda}{\sqrt n}
\le
\frac{20\lambda(1+\log(k-1))}{\sqrt n}.
\]
\end{proof}

\subsection{Free energy of the Curie--Weiss model}
\label{app:curie_weiss_bounds}

\begin{proof}[Proof of the bounds in \cref{ex:curie_weiss}]
For fixed external fields $h=(h_1,\ldots,h_n)$, write
\[
Z(h)=
\sum_{s\in\{-1,1\}^n}
\exp\left\{
\frac{\beta}{2n}\left(\sum_{i=1}^n s_i\right)^2
+\sum_{i=1}^n h_i s_i
\right\},
\]
and let $\langle\cdot\rangle_h$ denote expectation
under the corresponding Gibbs measure.
Differentiating gives
\[
\partial_i\log Z(h)=\langle s_i\rangle_h,
\qquad
\partial_i\partial_j\log Z(h)
=\operatorname{Cov}_h(s_i,s_j).
\]
Since $F_n(h)=n^{-1/2}\log Z(h)$ and
$|\langle s_i\rangle_h|\le1$, replacing $h_i$ by
$\widetilde h_i\in[-R,R]$ gives
\[
|F_n(h)-F_n(h^{i\leftarrow\widetilde h_i})|
\le
\frac{|h_i-\widetilde h_i|}{\sqrt n}
\le\frac{2R}{\sqrt n}.
\]
Centering does not change the differences, so
$\Lambda_1\le2R$.

To bound the second differences of $F_n$, we use
$\partial_i\partial_jF_n(h)
=n^{-1/2}\operatorname{Cov}_h(s_i,s_j)$
and bound this covariance uniformly in $h$ for
$i\ne j$. The Gaussian identity
\[
\exp\left\{\frac{\beta}{2n}
\left(\sum_i s_i\right)^2\right\}
=
\sqrt{\frac{n}{2\pi\beta}}
\int_{\mathbb R}
\exp\left\{-\frac{nz^2}{2\beta}
+z\sum_i s_i\right\}\,dz
\]
shows that the spin distribution is the marginal of the
joint distribution on $(s,z)$ proportional to
\[
\exp\left\{-\frac{nz^2}{2\beta}
+\sum_i(h_i+z)s_i\right\}.
\]
Given $z$, the spins are independent, with means
$\tanh(h_i+z)$. The marginal distribution $\nu_h$
of $z$ has density proportional to
\[
\exp\left\{
-\frac{nz^2}{2\beta}
+\sum_{\ell=1}^n\log\cosh(h_\ell+z)
\right\}.
\]
Consequently, for $i\ne j$,
\[
\operatorname{Cov}_h(s_i,s_j)
=
\operatorname{Cov}_{\nu_h}
\bigl(\tanh(h_i+z),\tanh(h_j+z)\bigr).
\]

The second derivative of the negative log-density is
\[
\frac n\beta
-\sum_{\ell=1}^n\frac1{\cosh^2(h_\ell+z)}
\ge\frac{n(1-\beta)}{\beta}.
\]
The Brascamp--Lieb inequality
\cite[equation~(23)]{Saumard2019} therefore yields
\[
\operatorname{Var}_{\nu_h}\bigl(\tanh(h_i+z)\bigr)
\le
\frac{\beta}{n(1-\beta)}
\int_{\mathbb R}\frac{\nu_h(dz)}{\cosh^4(h_i+z)}
\le\frac{\beta}{n(1-\beta)}.
\]
By Cauchy--Schwarz,
\[
|\operatorname{Cov}_h(s_i,s_j)|
\le
\sqrt{
\operatorname{Var}_{\nu_h}(\tanh(h_i+z))
\operatorname{Var}_{\nu_h}(\tanh(h_j+z))
}
\le\frac{\beta}{n(1-\beta)}.
\]
This bound holds for every $h$. Integrating
$\partial_i\partial_jF_n$ over the two replacement
intervals gives
\[
|\Delta_{i,j}F_n|
\le
(2R)^2
\sup_h|\partial_i\partial_jF_n(h)|
\le
\frac{4R^2\beta}{n^{3/2}(1-\beta)}.
\]
Hence
\[
\Lambda_2
\le
\frac{4R^2\beta(n-1)}{n^{3/2}(1-\beta)}
\le
\frac{4R^2\beta}{(1-\beta)\sqrt n}.
\]
\end{proof}

\subsection{Linear eigenvalue statistics}
\label{app:matrix_examples}

We first construct a Stein kernel for a smooth function of
independent strongly log-concave variables, and then apply
\cref{thm:first_order_tail}(A) to the statistic in
\cref{ex:wigner_first_order}.
For gradients we use the Euclidean norm, and for Hessians
its induced operator norm; $\|\cdot\|_\infty$ denotes the
supremum over the argument.

\begin{lemma}\label{lem:product_resolvent}
Let $\xi=(\xi_1,\ldots,\xi_d)$ have independent coordinates
with common density proportional to $e^{-V}$, where
$V\in C^3(\mathbb R)$, $V''\ge c>0$ and
$\|V'''\|_\infty\le B$.
Let $g\in C^2(\mathbb R^d)$ satisfy $\E g(\xi)=0$, and put
\[
a_1=\|\nabla g\|_\infty,\qquad
a_2=\|\nabla^2g\|_\infty,\qquad
b=\max_i\|\partial_i g\|_\infty.
\]
Suppose these quantities are finite.
There is a function $u\in C^2(\mathbb R^d)$ such that
\begin{equation}\label{eq:product_integration_parts}
\E[g(\xi)h(\xi)]
=\E\langle\nabla u(\xi),\nabla h(\xi)\rangle
\end{equation}
for every $h\in C^1(\mathbb R^d)$ with bounded gradient.
Moreover,
\begin{align}
\|\nabla u\|_\infty&\le\frac{a_1}{c},
&\max_i\|\partial_i u\|_\infty&\le\frac bc,
\label{eq:product_resolvent_gradient}\\
\|\nabla^2u\|_\infty
&\le\frac{a_2}{2c}+\frac{Bb}{2c^2}.
\label{eq:product_resolvent_hessian}
\end{align}
\end{lemma}

\begin{proof}
For $x\in\mathbb R^d$, let $Y_t^x$ solve
\[
dY_{t,i}^x=-V'(Y_{t,i}^x)\,dt+\sqrt2\,dB_{t,i},
\qquad Y_{0,i}^x=x_i,
\]
where $B_{t,1},\ldots,B_{t,d}$ are independent standard
Brownian motions, independent of $\xi$.
By \cite[Lemma~3.1]{MackeyGorham2016},
$Y_t^\xi\overset d=\xi$ for every $t\ge0$.

For two initial values driven by the same Brownian motions,
\begin{align*}
\frac d{dt}|Y_t^x-Y_t^y|^2
&=-2\sum_{i=1}^d
(Y_{t,i}^x-Y_{t,i}^y)
\bigl(V'(Y_{t,i}^x)-V'(Y_{t,i}^y)\bigr)\\
&\le-2c|Y_t^x-Y_t^y|^2.
\end{align*}
Thus $|Y_t^x-Y_t^y|\le e^{-ct}|x-y|$.
Using $Y_t^\xi\overset d=\xi$ and $\E g(\xi)=0$,
\begin{align*}
|\E g(Y_t^x)|
&=\left|\E\bigl[g(Y_t^x)-g(Y_t^\xi)\bigr]\right|\\
&\le a_1\E|Y_t^x-Y_t^\xi|
\le a_1e^{-ct}\E|x-\xi|.
\end{align*}
Hence $u(x):=\int_0^\infty\E g(Y_t^x)\,dt$ is well defined.

Each $Y_{t,i}^x$ depends only on $x_i$. Differentiating
with respect to $x_i$ gives
\begin{align*}
\partial_iY_{t,i}^x
&=\exp\left(-\int_0^tV''(Y_{s,i}^x)\,ds\right)
\le e^{-ct},\\
\partial_i^2Y_{t,i}^x
&=-\int_0^t
\exp\left(-\int_s^tV''(Y_{r,i}^x)\,dr\right)
V'''(Y_{s,i}^x)(\partial_iY_{s,i}^x)^2\,ds.
\end{align*}
Consequently,
\[
|\partial_i^2Y_{t,i}^x|
\le B\int_0^t e^{-c(t-s)}e^{-2cs}\,ds
=\frac Bc e^{-ct}(1-e^{-ct}).
\]
The chain rule gives
\begin{align*}
\partial_i\E g(Y_t^x)
&=\E\bigl[\partial_i g(Y_t^x)\partial_iY_{t,i}^x\bigr],\\
\partial_i\partial_j\E g(Y_t^x)
&=\E\bigl[\partial_i\partial_jg(Y_t^x)
\partial_iY_{t,i}^x\partial_jY_{t,j}^x\bigr]\\
&\quad+\mathbf1_{\{i=j\}}
\E\bigl[\partial_i g(Y_t^x)\partial_i^2Y_{t,i}^x\bigr].
\end{align*}
It follows that
\begin{align*}
\|\nabla\E g(Y_t^{\cdot})\|_\infty
&\le a_1e^{-ct},
&\max_i\|\partial_i\E g(Y_t^{\cdot})\|_\infty
&\le be^{-ct},\\
\|\nabla^2\E g(Y_t^{\cdot})\|_\infty
&\le a_2e^{-2ct}+\frac{Bb}{c}e^{-ct}(1-e^{-ct}).
\end{align*}
These integrable bounds justify differentiation under
$\int_0^\infty dt$, and yield
\begin{align*}
\|\nabla u\|_\infty
&\le a_1\int_0^\infty e^{-ct}\,dt=\frac{a_1}{c},
&\max_i\|\partial_i u\|_\infty&\le\frac bc,\\
\|\nabla^2u\|_\infty
&\le\int_0^\infty
\left(a_2e^{-2ct}+\frac{Bb}{c}e^{-ct}(1-e^{-ct})\right)dt\\
&=\frac{a_2}{2c}+\frac{Bb}{2c^2}.
\end{align*}

The backward equation for $Y_t^x$ is
\[
\partial_t\E g(Y_t^x)
=\sum_{i=1}^d
\bigl(\partial_i^2-V'(x_i)\partial_i\bigr)
\E g(Y_t^x);
\]
see \cite[Section~3.4]{MackeyGorham2016}.
Integrating over $t$ and using $\E g(Y_t^x)\to0$ gives
\[
\sum_{i=1}^d
\bigl(V'(x_i)\partial_i u(x)-\partial_i^2u(x)\bigr)
=-\int_0^\infty\partial_t\E g(Y_t^x)\,dt
=g(x).
\]
For compactly supported $h\in C^1(\mathbb R^d)$,
integration by parts against the density proportional to
$\exp(-\sum_iV(x_i))$ now gives
\begin{align*}
\E[g(\xi)h(\xi)]
&=\sum_{i=1}^d\E\left[
h(\xi)\bigl(V'(\xi_i)\partial_i u(\xi)
-\partial_i^2u(\xi)\bigr)\right]\\
&=\sum_{i=1}^d\E[\partial_i h(\xi)\partial_i u(\xi)].
\end{align*}
Since $\nabla u$ is bounded and $\E|\xi|^2<\infty$,
a cutoff approximation extends this identity to every
$h\in C^1(\mathbb R^d)$ with bounded gradient.
\end{proof}

\begin{lemma}\label{lem:product_stein_kernels}
Under the assumptions of \cref{lem:product_resolvent},
suppose also that $W=g(\xi)$ has variance one.
Then $W$ admits a Stein kernel $\tau_W$ satisfying
\begin{equation}\label{eq:product_first_kernel_mgf}
\E e^{\lambda(\tau_W-1)}\le e^{\lambda^2\ell_1^2/2},
\qquad \lambda\in\mathbb R,
\qquad
\ell_1:=\frac{3a_1a_2}{2c^{3/2}}+\frac{Ba_1b}{2c^{5/2}}.
\end{equation}
\end{lemma}

\begin{proof}
Let $u$ be as in \cref{lem:product_resolvent}. The
Stein-kernel representation of
\cite[Remark~5.4]{LedouxNourdinPeccati2015} is
\[
\tau_W
=\E\bigl[
\langle\nabla g(\xi),\nabla u(\xi)\rangle
\mid W\bigr].
\]
Indeed, taking $h=\psi\circ g$ in
\cref{eq:product_integration_parts}, for $\psi\in C^1$
with bounded derivative, gives
\[
\E[W\psi(W)]
=\E\bigl[
\psi'(W)\langle\nabla g(\xi),\nabla u(\xi)\rangle
\bigr]
=\E[\tau_W\psi'(W)].
\]
In particular,
$\E\langle\nabla g(\xi),\nabla u(\xi)\rangle
=\E W^2=1$.

By \cref{lem:product_resolvent},
\begin{align*}
\bigl\|\nabla\langle\nabla g,\nabla u\rangle\bigr\|_\infty
&\le
\|\nabla^2g\|_\infty\|\nabla u\|_\infty
+\|\nabla^2u\|_\infty\|\nabla g\|_\infty\\
&\le
\frac{a_1a_2}{c}
+a_1\left(\frac{a_2}{2c}+\frac{Bb}{2c^2}\right)
=\sqrt c\,\ell_1.
\end{align*}
Since $V''\ge c$, Gaussian concentration for the
product law of $\xi$ gives, for every
$\lambda\in\mathbb R$,
\begin{align*}
&\E\exp\left\{
\lambda\bigl(
\langle\nabla g(\xi),\nabla u(\xi)\rangle-1
\bigr)\right\}\\
&\qquad\le
\exp\left\{
\frac{\lambda^2}{2c}
\bigl\|\nabla\langle\nabla g,\nabla u\rangle
\bigr\|_\infty^2
\right\}
\le e^{\lambda^2\ell_1^2/2};
\end{align*}
see \cite[Section~2]{Ledoux2014HeatFlows} and
\cite[Chapter~5]{BoucheronLugosiMassart2013}.
Conditional Jensen's inequality now yields
\[
\E e^{\lambda(\tau_W-1)}
\le
\E\exp\left\{
\lambda\bigl(
\langle\nabla g(\xi),\nabla u(\xi)\rangle-1
\bigr)\right\}
\le e^{\lambda^2\ell_1^2/2}.
\]
\end{proof}

\begin{lemma}\label{lem:wigner_derivatives}
Let $X(\xi)$ be the symmetric $n\times n$ matrix with
upper-triangular entries $\xi=(\xi_{ij})_{i\le j}$, and put
$F(\xi)=\operatorname{Tr}f(n^{-1/2}X(\xi))$.
Write $\partial_{ij}:=\partial/\partial\xi_{ij}$.
If $f\in C^2(\mathbb R)$ with $f',f''$ bounded, then
\begin{align}
\|\nabla F\|_\infty
&\le\sqrt2\|f'\|_\infty,
&
\max_{i\le j}\|\partial_{ij}F\|_\infty
&\le\frac{2\|f'\|_\infty}{\sqrt n},
\label{eq:wigner_first_derivatives}\\
\|\nabla^2F\|_\infty
&\le\frac{2\|f''\|_\infty}{n}.
\label{eq:wigner_second_derivative}
\end{align}
\end{lemma}

\begin{proof}
For symmetric matrices $A,H,K$, the differentiation
formulas in
\cite[Theorem~6.9, equations~(33), (45), and
Corollary~6.10]{Sendov2007} give
\[
D(\operatorname{Tr}f)(A)[H]
=\operatorname{Tr}(f'(A)H),
\qquad
|D^2(\operatorname{Tr}f)(A)[H,K]|
\le\|f''\|_\infty\|H\|_{HS}\|K\|_{HS},
\]
where $\|H\|_{HS}^2=\operatorname{Tr}(H^2)$.
Put $A=n^{-1/2}X(\xi)$. For a vector
$u=(u_{ij})_{i\le j}$,
\[
\|X(u)\|_{HS}^2
=\sum_i u_{ii}^2+2\sum_{i<j}u_{ij}^2
\le2|u|^2,
\qquad
\|f'(A)\|_{HS}\le\sqrt n\,\|f'\|_\infty.
\]
Consequently,
\begin{align*}
|DF(\xi)[u]|
&=\frac1{\sqrt n}
\bigl|\operatorname{Tr}(f'(A)X(u))\bigr|
\le\sqrt2\|f'\|_\infty|u|,\\
|D^2F(\xi)[u,v]|
&\le\frac{\|f''\|_\infty}{n}
\|X(u)\|_{HS}\|X(v)\|_{HS}
\le\frac{2\|f''\|_\infty}{n}|u||v|.
\end{align*}
Taking the supremum over unit vectors gives the
gradient and Hessian bounds. Finally,
\[
\partial_{ii}F=\frac{f'(A)_{ii}}{\sqrt n},
\qquad
\partial_{ij}F=\frac{2f'(A)_{ij}}{\sqrt n}
\quad(i<j),
\]
and the coordinate bound follows from
$|f'(A)_{ij}|\le\|f'(A)\|_{\mathrm{op}}
\le\|f'\|_\infty$.
\end{proof}

\begin{proof}[Proof of \cref{ex:wigner_first_order}]
With $F$ as in \cref{lem:wigner_derivatives}, set
$g=(F-\E F(\xi))/\sigma_{f,n}$, so that $W=g(\xi)$.
Then
\[
a_1\le\frac{\sqrt2\|f'\|_\infty}{\sigma_{f,n}},
\qquad
a_2\le\frac{2\|f''\|_\infty}{n\sigma_{f,n}},
\qquad
b\le\frac{2\|f'\|_\infty}{\sqrt n\,\sigma_{f,n}}.
\]
Substituting into \cref{eq:product_first_kernel_mgf}
gives
\[
\ell_1
\le
\frac{\sqrt2}{\sigma_{f,n}^2}
\left(
\frac{3\|f'\|_\infty\|f''\|_\infty}{c^{3/2}n}
+
\frac{B\|f'\|_\infty^2}{c^{5/2}\sqrt n}
\right)
=\ell_n,
\]
and hence
$\E e^{\lambda(\tau_W-1)}
\le e^{\lambda^2\ell_n^2/2}$ for every
$\lambda\in\mathbb R$.

Suppose $\ell_n>0$. Apply \cref{thm:first_order_tail}(A)
with $n=1$ in that theorem and
\[
\mathcal F_0=\{\varnothing,\Omega\},
\qquad
\mathcal F_1=\sigma(W,\tau_W),
\qquad
D_1=\tau_W-1.
\]
Since $\E\tau_W=1$, this gives
\begin{equation}\label{eq:wigner_coupling_first}
\mathbb P(W-G\ge\ell_nt)
\le\frac{e^{5/2}}{\sqrt\pi}\frac{e^{-t}}{\sqrt t},
\qquad t>0.
\end{equation}
\end{proof}

\section{Proof of the explicit tail bound}\label{lkast}

The first two bounds in \cref{cor:computable_concentration} follow from \cref{thm:smoothed_tail,thm:smoothed_quantile}, since $\widetilde W_x(X_T,\mathcal N(0,1))\le\omega^T_{\Lambda_1,\Lambda_2}(n,x)$ by \cref{lem:bd_smoothed}. It remains to prove \cref{eq:computable-tail-main}. Throughout, we assume the conditions of \cref{cor:computable_concentration}.

\begin{lemma}
\label{lem:smoothed_budget_finite_sample}
Let $L\ge\tfrac12$, $\kappa=(2L)^{-1/2}$ and
\[
 T=\frac12\log\left(1+\frac{2\Lambda_1^2L}{n}\right).
\]
Then
\begin{equation*}
 \widetilde W_{4\rho_nL}(X_T,\mathcal N(0,1))^2
 \le \bigl[\omega_{\Lambda_1,\Lambda_2}^{T}(n,4\rho_nL)\bigr]^2
 \le36\rho_n^2e^{-L}.
 \label{eq:smoothed_budget_finite_sample}
\end{equation*}
\end{lemma}

\begin{proof}
Let $Z,Z'$ be independent standard Gaussians.  We will use the notations in \cref{app:bounded_differences}.  We first remark that 
\[
 0\le\frac{m(T)}{q_T^2}\le\ell(T)\le1,
 \qquad
 \frac{m(T)}{q_T^2}\le\Lambda_1\sqrt{\frac{2L}{n}},
\]
\[
 \frac{\Lambda_1m(T)}{16Lq_T^2}
 \le\frac{\Lambda_1^2}{8\sqrt{2Ln}}
 \le\frac{\rho_n}{8\sqrt{2L}}.
\]
Since $2\le\widetilde\Lambda_1\le\Lambda_1$, for every $z\in\mathbb R$,
\begin{align*}
 &2\max\left\{\frac23,\frac{(-z)_+^3}{3}\right\}
 +\frac{\widetilde\Lambda_1-2}{2}
  \left(\frac23+\max\left\{\frac23,\frac{|z|^3}{3}\right\}\right)
 \\
 &\qquad\le\Lambda_1\max\left\{\frac23,\frac{|z|^3}{3}\right\},\\&
 \rm{and}\\&0\le\max\left\{
 \begin{aligned}
 &\frac z2+\frac1{16L}\max\left\{\frac23,\frac{(-z)_+^3}{3}\right\},\\
 &-\frac z2+\frac1{16L}\max\left\{\frac23,\frac{z_+^3}{3}\right\}
 \end{aligned}
 \right\}
 \le\frac{|z|}{2}+\frac1{16L}
       \max\left\{\frac23,\frac{|z|^3}{3}\right\}.
\end{align*}
Take $x=4\rho_nL$ and $\gamma=1/2$. Using \cref{lem:bd_gaussian_comparisons} we therefore obtain that 
\begin{align*}
 \omega_{\Lambda_1,\Lambda_2}^{T}(n,4\rho_nL)
 \le{}&
 \left(\ell(T)-\frac{m(T)}{q_T^2}\right)
 \left\|\left(\rho_n|Z|Z'-\frac{2\rho_nL}{\ell(T)}\right)_+\right\|_2\\
 &+\Bigg\|\Bigg(
 \frac{\Lambda_1m(T)}{16Lq_T^2}
             \max\left\{\frac23,\frac{|Z|^3}{3}\right\}\\
 &\qquad
 +\frac{2\rho_nm(T)}{q_T^2}|Z'|
       \left(\frac{|Z|}{2}+\frac1{16L}
             \max\left\{\frac23,\frac{|Z|^3}{3}\right\}\right)
  \\ &\qquad-2\rho_nL-\frac{2\rho_nLm(T)}{q_T^2\ell(T)}
 \Bigg)_+\Bigg\|_2\\
 \le{}&\rho_n\|(|ZZ'|-2L)_+\|_2\\
 &+\rho_n\left\|\left[
 |ZZ'|+\left(\frac1{8\sqrt{2L}}+\frac{|Z'|}{8L}\right)
              \max\left\{\frac23,\frac{|Z|^3}{3}\right\}
 -2L\right]_+\right\|_2.
\end{align*}

Set $U=(Z^2+(Z')^2)/2$. It is easy to see that $U$ is an exponential random variable with mean one.
Moreover we note that $|ZZ'|\le U$, and hence using \cref{lem:bd_polynomial} we obtain that
\[
 |ZZ'|+\left(\frac1{8\sqrt{2L}}+\frac{|Z'|}{8L}\right)
              \max\left\{\frac23,\frac{|Z|^3}{3}\right\}
 \le\frac16+\frac76U+\frac{U^2}{6L}.
\]
Since $2L-1/6\ge41L/25$, we obtain
\[
 \omega_{\Lambda_1,\Lambda_2}^{T}(n,4\rho_nL)
 \le\rho_n\|(U-2L)_+\|_2
 +\rho_n\left\|\left(
       \frac76U+\frac{U^2}{6L}-\frac{41L}{25}\right)_+\right\|_2.
\] We first remark that $$ \|(U-2L)_+\|_2^2=2e^{-2L}.$$
Moreover we also note that $u\rightarrow \frac76u+\frac{u^2}{6L}-\frac{41L}{25}$ is increasing on $[0,\infty)$ and  is negative for all $u<6L/5$. Thus
\begin{align*}
 \mathbb E\left(\frac76U+\frac{U^2}{6L}-\frac{41L}{25}\right)_+^2
 &=e^{-6L/5}\int_0^\infty
       \left(\frac{47v}{30}+\frac{v^2}{6L}\right)^2e^{-v}\,dv\\
 &=e^{-6L/5}\left(\frac{2209}{450}+\frac{47}{15L}
                         +\frac{2}{3L^2}\right)
 \le\frac{225}{16}e^{-6L/5}.
\end{align*}
Consequently,
\[
 \omega_{\Lambda_1,\Lambda_2}^{T}(n,4\rho_nL)
 \le\rho_n\left(\sqrt2e^{-L}+\frac{15}{4}e^{-3L/5}\right)
 <6\rho_ne^{-L/2}.
\]
\end{proof}

\begin{proposition}
\label{prop:finite_sample_tail_explicit}
Suppose $0<\rho_n<1$. For $t\ge0$, set
\[
 L=\log\frac{2}{\rho_n\varphi(t)}.
\]
Then
\begin{equation}\label{set}
 \mathbb P(S_n\ge t)
 \le\Phi^c\left(
 \frac{t-2\Lambda_1L/\sqrt n}{\sqrt{1+2\Lambda_1^2L/n}}
 -\rho_n(4L+6)\right)+\rho_n\varphi(t).
\end{equation}
\end{proposition}

\begin{proof}Set $\kappa=(2L)^{-1/2}$ and 
$T=\frac12\log(1+2\Lambda_1^2L/n)$. 
For ease of notation we write 
\[
 v=e^{-T}t-\sqrt{2(1-e^{-2T})L}-\rho_n(4L+6).
\]

We first note that \cref{set} is vacuous if $\Phi^c(v)+2e^{-L}\ge 1$. Hence we can assume without loss of generality that $\Phi^c(v)+2e^{-L}<1$.

Fix $\alpha\in(\Phi^c(v)+2e^{-L},1)$. Suppose by contradiction that $\mathbb{P}(S_n\ge t)\ge\alpha$. For every \(u\in(\Phi^c(v),\alpha(1-e^{-L}))\), we have

\[
 \Phi^{-1}(1-u)\le v,
 \qquad
 \Phi^{-1}(1-u/\alpha)\ge\Phi^{-1}(e^{-L})\ge-\sqrt{2L}.
\]
Hence,
\begin{align*}
 &\int_0^\alpha\Bigl(
 e^{-T}t+\sqrt{1-e^{-2T}}\Phi^{-1}(1-u/\alpha)
 -\Phi^{-1}(1-u)-4\rho_nL\Bigr)_+^2\,du\\
 &\qquad\ge36\rho_n^2
       \bigl[\alpha(1-e^{-L})-\Phi^c(v)\bigr]\\
 &\qquad>36\rho_n^2(2-\alpha)e^{-L}
 >36\rho_n^2e^{-L}
 \overset{(a)}{\ge}\bigl[\omega_{\Lambda_1,\Lambda_2}^{T}(n,4\rho_nL)\bigr]^2,
\end{align*} where (a) follows from \cref{lem:smoothed_budget_finite_sample}, which applies because
$L\ge\log(2\sqrt{2\pi})>1/2$.

Moreover we know that if $S_n\ge t$ and $Z\ge \Phi^{-1}(1-u/\alpha)$ for $0<u<\alpha$ then \[
X_T\ge e^{-T}t+\sqrt{1-e^{-2T}}\Phi^{-1}(1-u/\alpha).
\] Hence, as in the proof of \cref{thm:smoothed_quantile},
\[
 \overline F_{X_T}^{-1}(u)
 \ge e^{-T}t+\sqrt{1-e^{-2T}}\Phi^{-1}(1-u/\alpha).
\]This in turn implies that \begin{align*}
 &\int_0^\alpha\Bigl(
 e^{-T}t+\sqrt{1-e^{-2T}}\Phi^{-1}(1-u/\alpha)
 -\Phi^{-1}(1-u)-4\rho_nL\Bigr)_+^2\,du\\
 &\qquad\le\int_0^\alpha\Bigl(
  \overline F_{X_T}^{-1}(u)
 -\Phi^{-1}(1-u)-4\rho_nL\Bigr)_+^2\,du
  \le\widetilde W_{4\rho_nL}(X_T,\mathcal N(0,1))^2,
\end{align*}
by \cref{qt_representation}. There is hence a contradiction, and $\mathbb P(S_n\ge t)<\alpha$. This proves the desired result.
\end{proof}

\section{Further numerical comparisons}
\label{app:further_numerics}
\begin{figure}[h]
\centering
\includegraphics[width=0.95\textwidth]
{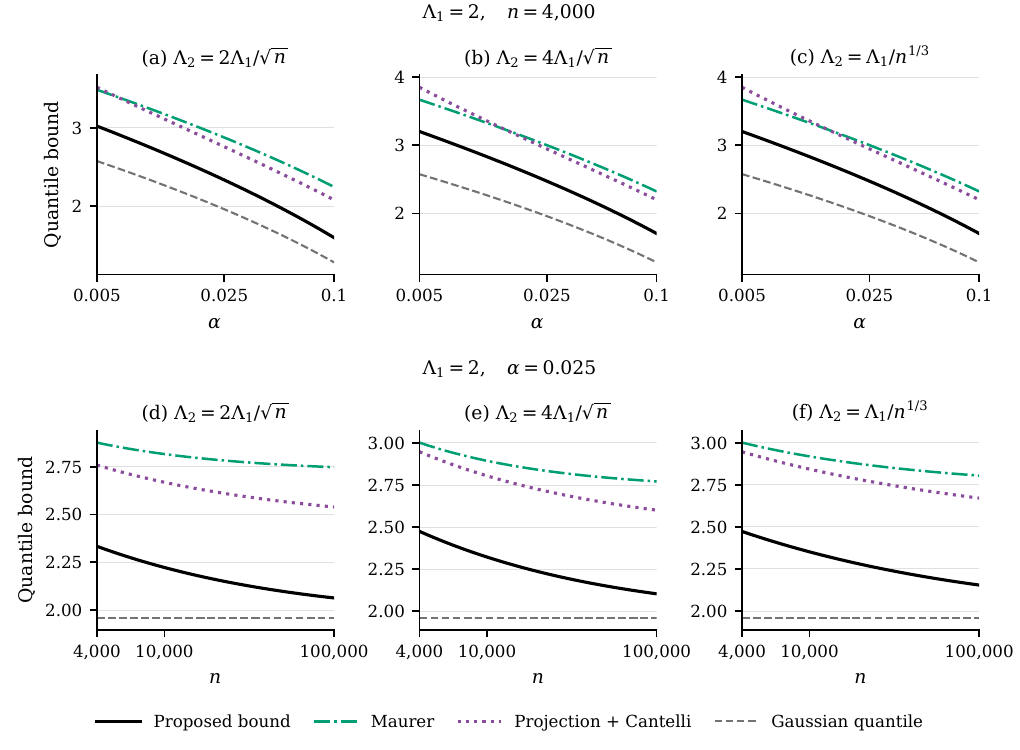}
\caption{Upper quantile bounds for $\Lambda_1=2$.
Same layout as Figure~\ref{fig:quantile_comparison}.}
\label{fig:known_variance_L1_2}
\end{figure}

\begin{figure}[tbp]
\centering
\includegraphics[width=0.95\textwidth]
{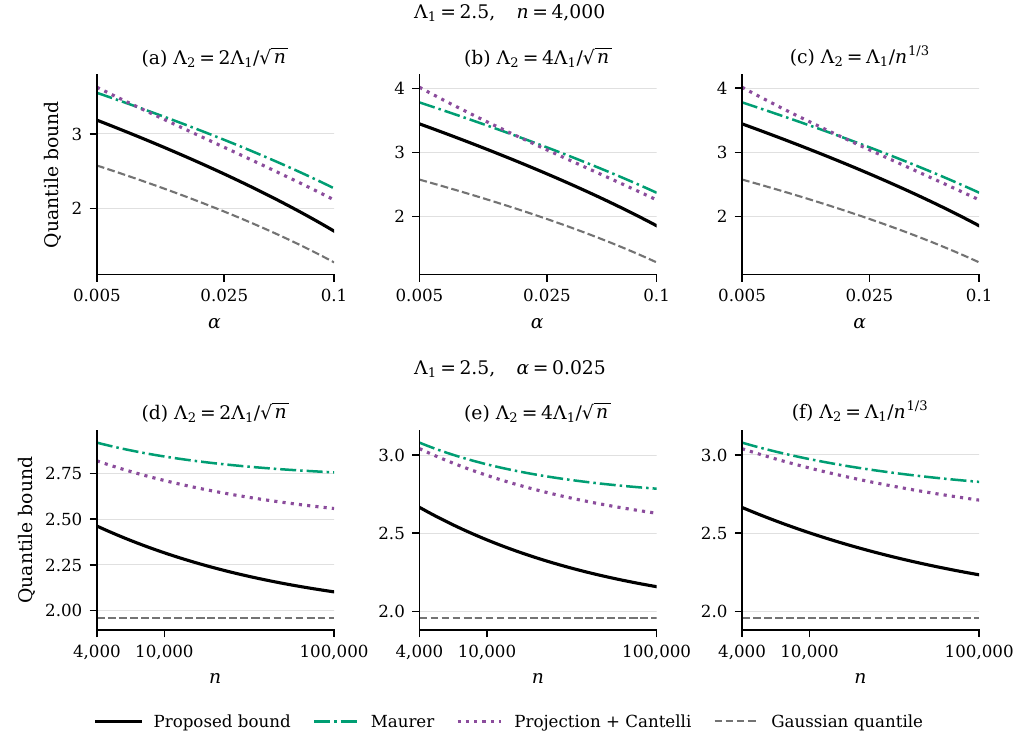}
\caption{Upper quantile bounds for $\Lambda_1=2.5$.
Same layout as Figure~\ref{fig:quantile_comparison}.}
\label{fig:known_variance_L1_2.5}
\end{figure}

\begin{figure}[tbp]
\centering
\includegraphics[width=0.95\textwidth]
{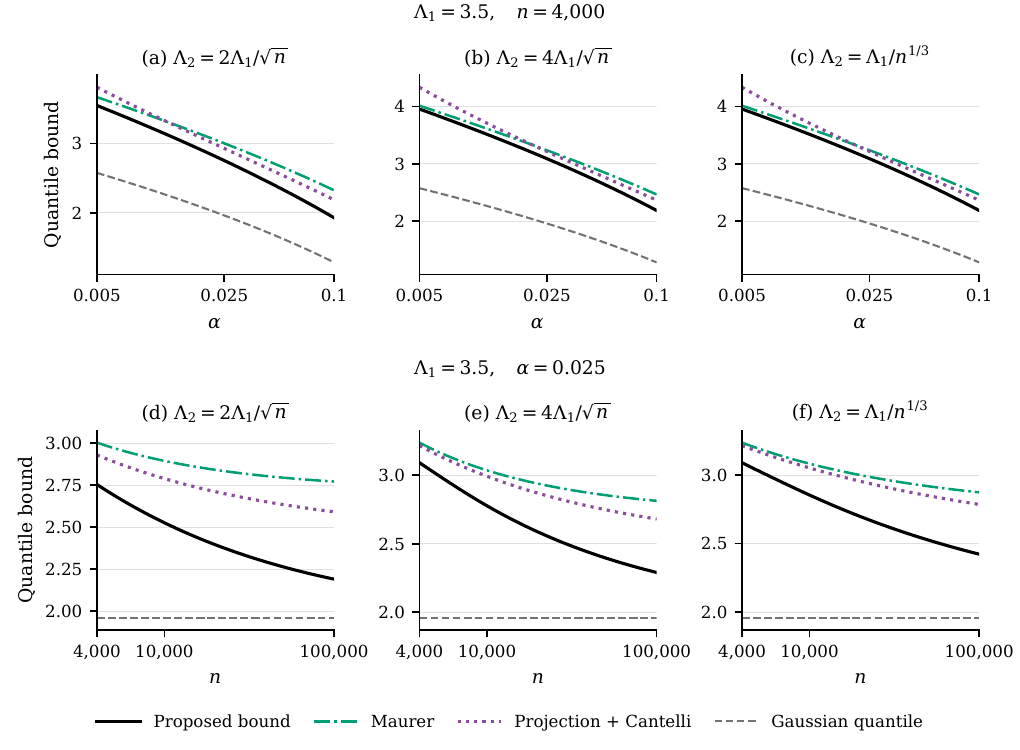}
\caption{Upper quantile bounds for $\Lambda_1=3.5$.
Same layout as Figure~\ref{fig:quantile_comparison}.}
\label{fig:known_variance_L1_3.5}
\end{figure}

\begin{figure}[tbp]
\centering
\includegraphics[width=0.95\textwidth]
{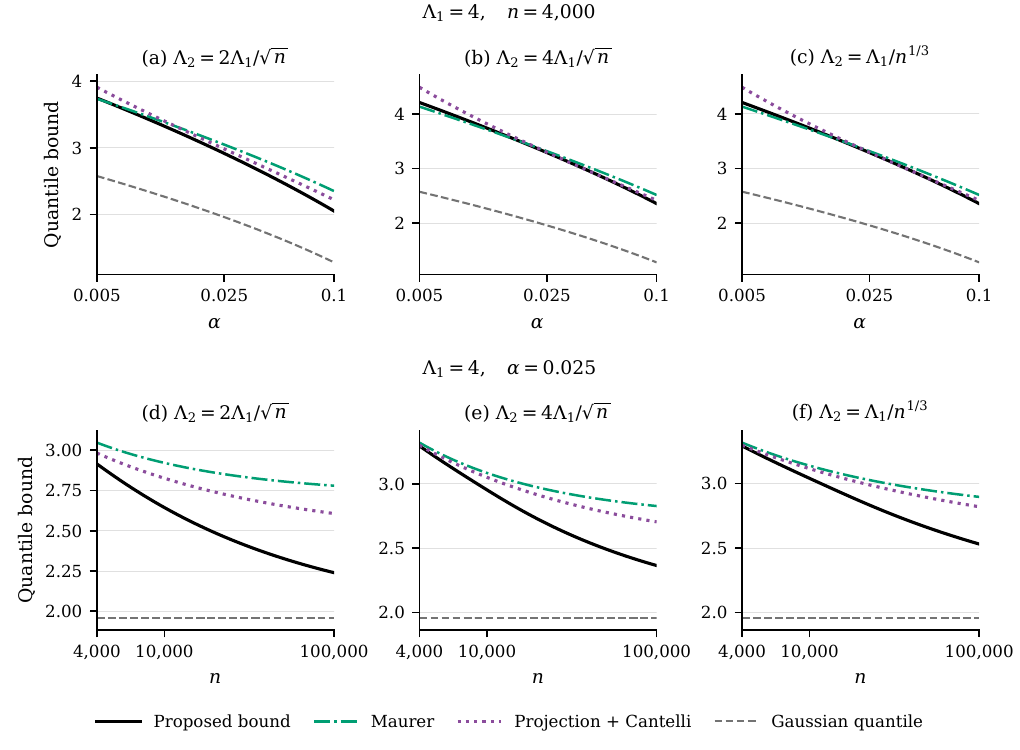}
\caption{Upper quantile bounds for $\Lambda_1=4$.
Same layout as Figure~\ref{fig:quantile_comparison}.}
\label{fig:known_variance_L1_4}
\end{figure}

\begin{figure}[tbp]
\centering
\includegraphics[width=0.95\textwidth]
{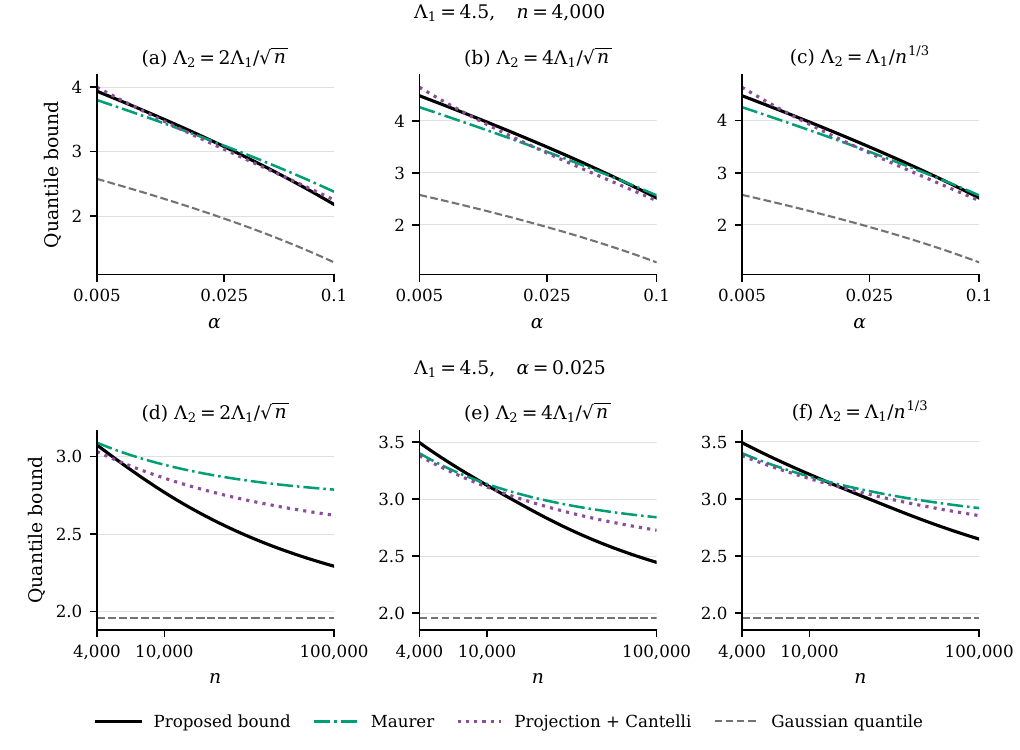}
\caption{Upper quantile bounds for $\Lambda_1=4.5$.
Same layout as Figure~\ref{fig:quantile_comparison}.}
\label{fig:known_variance_L1_4.5}
\end{figure}

\begin{figure}[tbp]
\centering
\includegraphics[width=0.95\textwidth]
{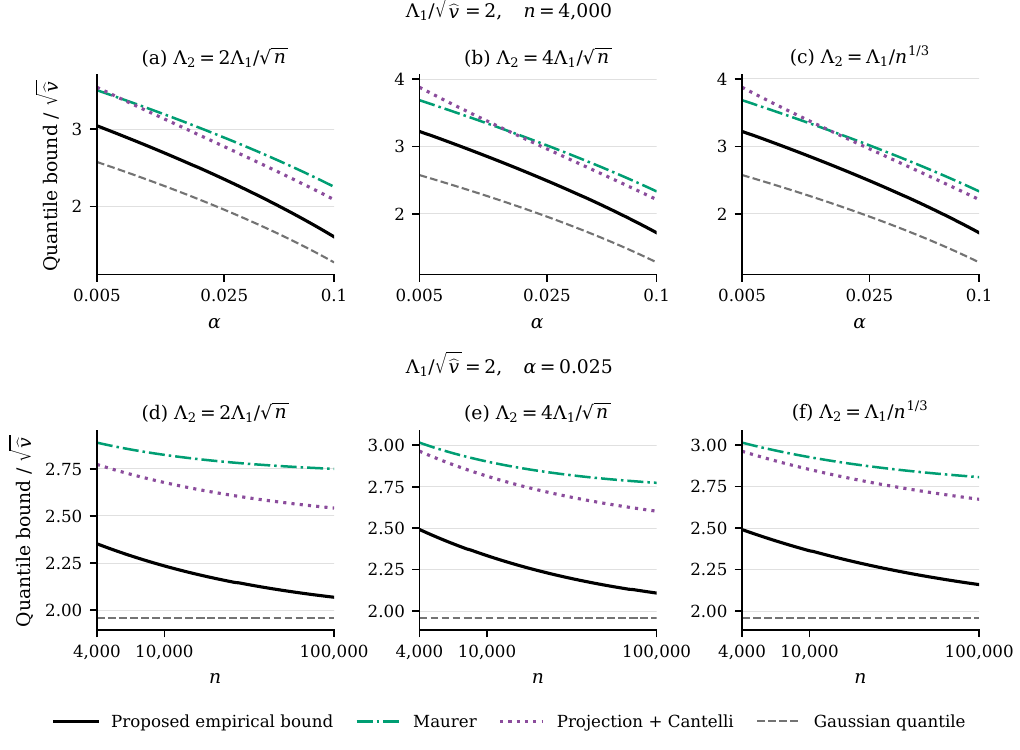}
\caption{Upper quantile bounds with estimated variance, for $\Lambda_1/\sqrt{\widehat v}=2$.
Same layout as Figure~\ref{fig:empirical_variance_comparison}.}
\label{fig:empirical_variance_L1_2}
\end{figure}

\begin{figure}[tbp]
\centering
\includegraphics[width=0.95\textwidth]
{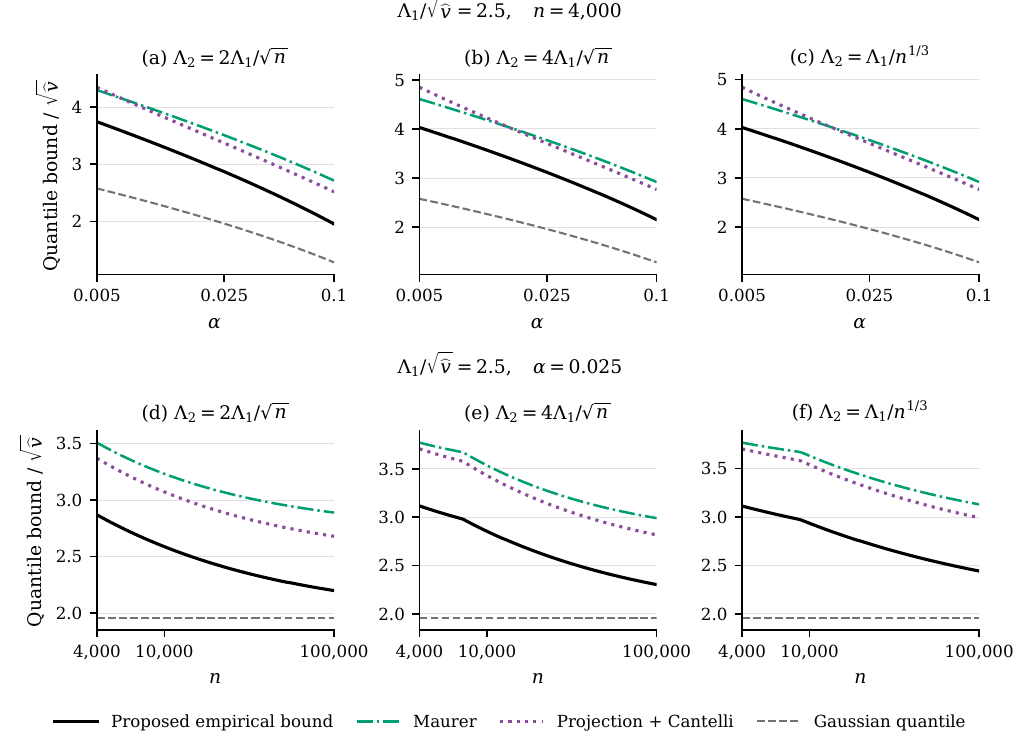}
\caption{Upper quantile bounds with estimated variance, for $\Lambda_1/\sqrt{\widehat v}=2.5$.
Same layout as Figure~\ref{fig:empirical_variance_comparison}.}
\label{fig:empirical_variance_L1_2.5}
\end{figure}

\begin{figure}[tbp]
\centering
\includegraphics[width=0.95\textwidth]
{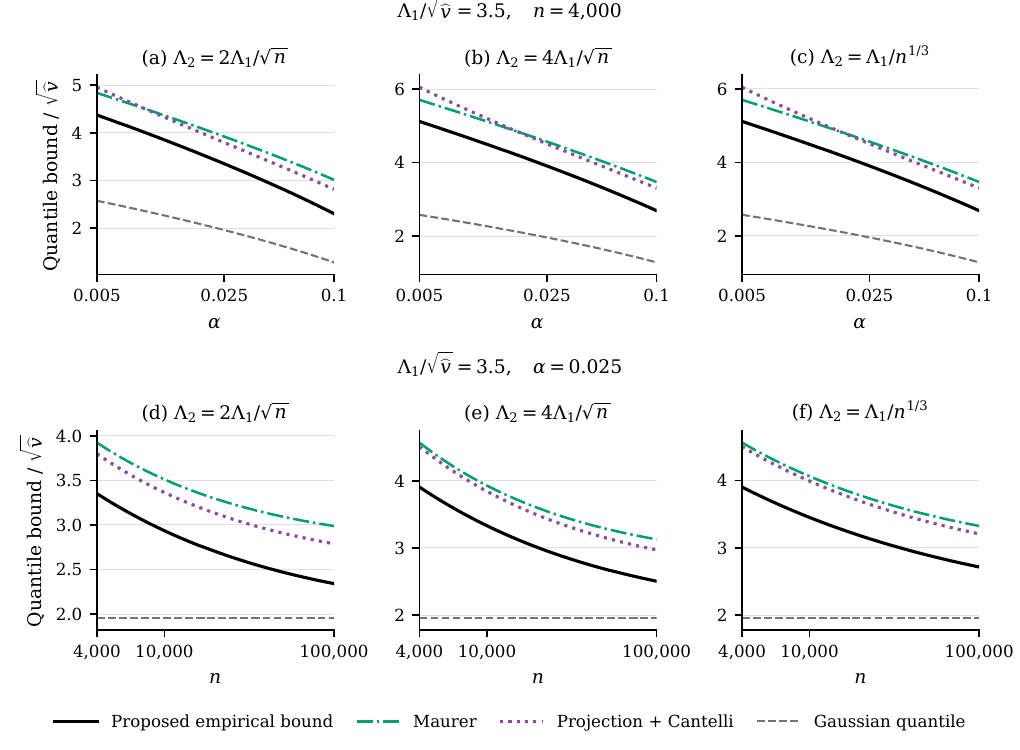}
\caption{Upper quantile bounds with estimated variance, for $\Lambda_1/\sqrt{\widehat v}=3.5$.
Same layout as Figure~\ref{fig:empirical_variance_comparison}.}
\label{fig:empirical_variance_L1_3.5}
\end{figure}

\begin{figure}[tbp]
\centering
\includegraphics[width=0.95\textwidth]
{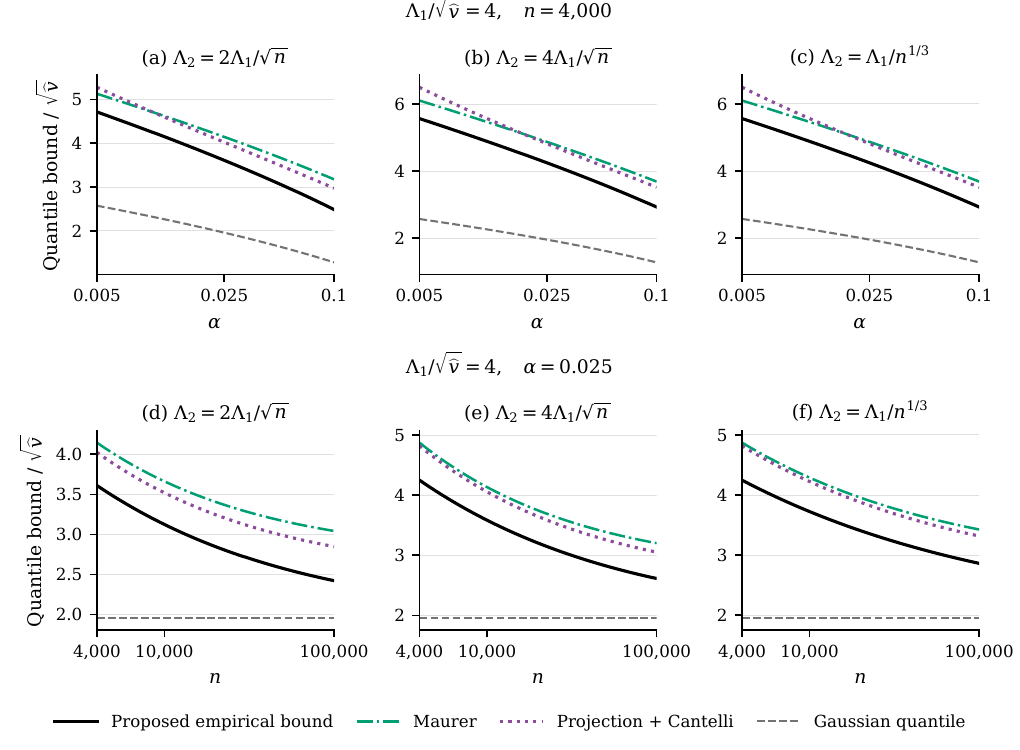}
\caption{Upper quantile bounds with estimated variance, for $\Lambda_1/\sqrt{\widehat v}=4$.
Same layout as Figure~\ref{fig:empirical_variance_comparison}.}
\label{fig:empirical_variance_L1_4}
\end{figure}

\begin{figure}[tbp]
\centering
\includegraphics[width=0.95\textwidth]
{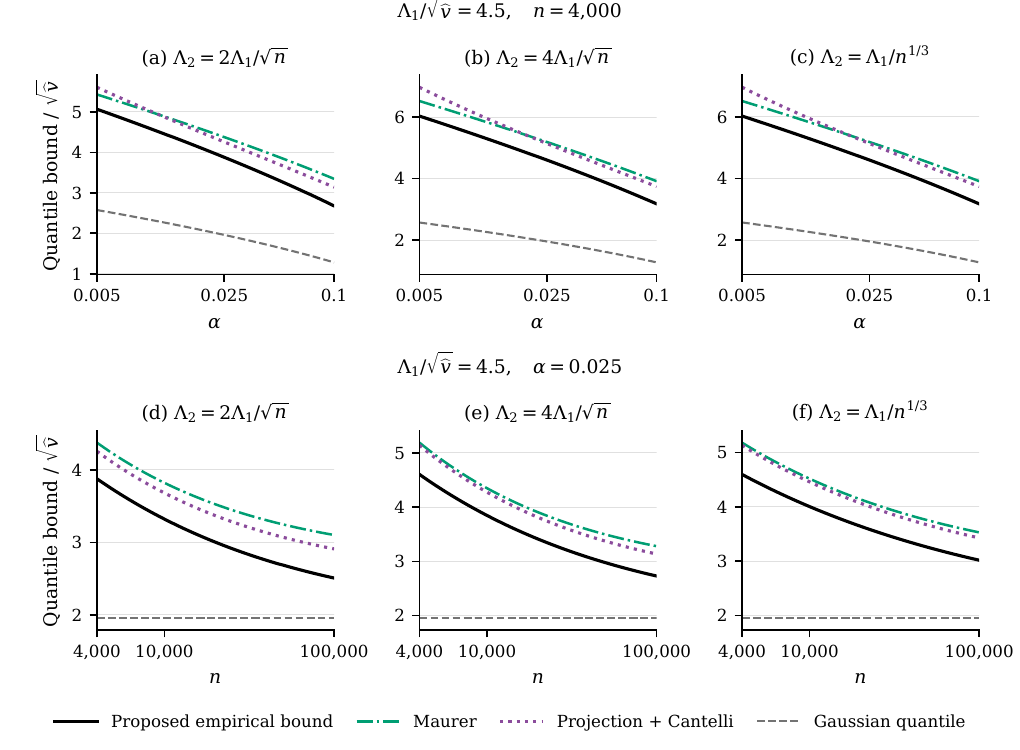}
\caption{Upper quantile bounds with estimated variance, for $\Lambda_1/\sqrt{\widehat v}=4.5$.
Same layout as Figure~\ref{fig:empirical_variance_comparison}.}
\label{fig:empirical_variance_L1_4.5}
\end{figure}

\suppressfloats[t]
Figures~\ref{fig:known_variance_L1_2}--\ref{fig:empirical_variance_L1_4.5}
repeat the comparisons of
Figures~\ref{fig:quantile_comparison}
and~\ref{fig:empirical_variance_comparison},
with $\Lambda_1$ in the known-variance case and
$\Lambda_1/\sqrt{\widehat v}$ in the estimated-variance
case taking values in $\{2,2.5,3.5,4,4.5\}$.
The interaction scales and ranges of $n$ and $\alpha$
are unchanged.
With estimated variance, the proposed bound is smaller
than both comparison bounds throughout, for all five parameter values.
With known variance, the proposed bound is smaller for
$\Lambda_1\le3.5$.
For $\Lambda_1=4$ and $n=4{,}000$, a comparison bound
is smaller when $\alpha$ is below about $0.04$.
For $\Lambda_1=4.5$, a comparison bound is smaller
over most of the range of $\alpha$ at $n=4{,}000$,
and at $\alpha=0.025$ for $n$ up to about $15{,}000$;
for larger $n$ the proposed bound is smaller.

\clearpage
\end{appendix}

\end{document}